\documentclass[reqno,oneside]{amsart}
\usepackage[textwidth=16cm]{geometry}
\usepackage{setspace}
\usepackage{amssymb}
\usepackage{graphicx} 
\usepackage{enumitem}
\setlist[enumerate,1]{label=(\roman*), ref=\it{(\roman*)}}

\usepackage{multirow}

\newtheorem{theorem}{Theorem}[section]
\newtheorem{proposition}[theorem]{Proposition}
\newtheorem{definition}[theorem]{Definition}
\newtheorem{corollary}[theorem]{Corollary}
\newtheorem{remark}[theorem]{Remark}
\newtheorem{lemma}[theorem]{Lemma}

\newcommand{\Imm}{\mathop\mathrm{Im}}
\newcommand{\Ree}{\mathop\mathrm{Re}}
\newcommand{\Sone}{\mathbb{S}^1}
\newcommand{\iinner}[1]{\langle #1 \rangle}
\newcommand{\Mpair}{Moment-pair}
\newcommand{\smin}{_{\rm{min}}}
\newcommand{\scmc}{_{\rm{cmc}}}
\newcommand{\mr}[1]{\mathring{#1}}
\newcommand{\SN}{\mr N}

\newcommand{\torque}{\mathrm{Torque}}
\newcommand{\force}{\mathrm{Force}}

\usepackage[hidelinks]{hyperref} 

\title[Complete CMC Immersions with Vanishing Force and Torque]{Complete Constant Mean Curvature Immersions with Vanishing Force and Torque}
\author{Tim Hoffmann, Andrew O. Sageman-Furnas, Gudrun Szewieczek}

\begin{document}

\maketitle

\begin{abstract}
We introduce the concept of a Moment-pair: a particular pair of nonzero constant mean curvature (CMC-H) and minimal annuli in $\mathbb{R}^3$ with parallel force vectors and vanishing torque. This provides a method to control the force of a CMC-H immersion from the Weierstrass data of its corresponding minimal annulus.
   
Using this theory, we construct the first examples of complete, non-simply connected CMC-H immersions with both force and torque vanishing, i.e., trivial moment classes. These examples have the topology of a cylinder and are foliated by spherical curves.
Their construction relies on finding complete minimal immersions of a periodically punctured cylinder with trivial moment classes that are generalizations of Riemann's minimal surfaces. 

We also prove that our CMC-H examples do not admit a constant mean curvature preserving isometric deformation (associate deformation). Smyth and Tinaglia showed that a CMC-H immersion necessarily has vanishing force and torque in order to admit an associate deformation. They asked whether such immersions exist and if these conditions are also sufficient.  Our results answer these questions, providing a stark contrast between the isometric deformation theories of minimal and CMC-H immersions.

Lastly, we show that a complete CMC-H cylinder with nonvanishing force can be isometric to one with the same mean curvature and trivial moment classes.
\end{abstract}

\section{Introduction}
We study smooth immersions into $\mathbb{R}^3$ of constant mean curvature $H$. We call the immersion \emph{minimal} if $H = 0$ and \emph{CMC-H} if $H \neq 0$.
The breakthrough discovery of Wente tori~\cite{Wente_Torus} was followed by significant developments in the global theory of CMC-H immersions. These include the foundational ideas of balancing conditions and conservation laws encoding the homological invariants of force and torque~\cite{KorevaarKusnerSolomon1989Structure,Kusner1991Bubbles,KorevaarKusner1993} (also called flux invariants~\cite[Section~3]{cmcsurveybook}); gluing methods for the construction of complete, higher genus surfaces~\cite{ kapouleas1990complete, Kapouleas1991CompactCM,Kapouleas1995_fusing}; and the classification of tori into an integrable hierarchy~\cite{PinkallSterling1989, Bobenko1991}. For recent perspectives, see~\cite{BreinerKapouleasKleene2022,PerezICM2026,BurstallCarberryHertrichJerominPedit}.

It is natural to study the space of constant mean curvature immersions (or embeddings) of a given topology to better understand uniqueness~\cite{colding-minicozzi-2011book,cmcsurveybook}. Uniqueness can also fail through isometric deformations. For example, every simply connected CMC-H immersion admits a circle of isometric immersions with the same constant mean curvature $H$~\cite{Bonnet1867, Lawson1970}, called the \emph{associate deformation}. In the non-simply connected case, Smyth and Tinaglia proved that the set of noncongruent isometric immersions with the same nonzero constant mean curvature is either finite (the case for closed CMC-H immersions~\cite{BobUme_monodromy}) or the entire associate deformation circle. Moreover, they showed that for the associate deformation to exist it is necessary that both the force and torque vanish around every cycle~\cite[Theorem 1.1]{SmythTinaglia}. This led them to ask two questions:
\begin{enumerate}[label=(\arabic*), ref=(\arabic*)]
    \item Does there exist a non-simply connected CMC-H immersion with vanishing force and torque around every cycle? \label{question:ZeroForceAndTorque}
    \item If yes, does such a CMC-H immersion admit a constant mean curvature preserving isometric deformation (associate deformation)? \label{question:TopologyPreservingAssociatedFamily}
\end{enumerate}
We answer Question~\ref{question:ZeroForceAndTorque} in the affirmative by constructing explicit examples. We answer Question~\ref{question:TopologyPreservingAssociatedFamily} in the negative by proving the following theorem.

\begin{theorem}
\label{thm:MainTheorem}
    There exists a complete nonzero constant mean curvature cylinder immersed in $\mathbb{R}^3$ with vanishing force and vanishing torque, but which does not admit a constant mean curvature preserving isometric deformation (associate deformation).
\end{theorem}

\begin{figure}
    \centering
    \includegraphics[width=0.32\textwidth]{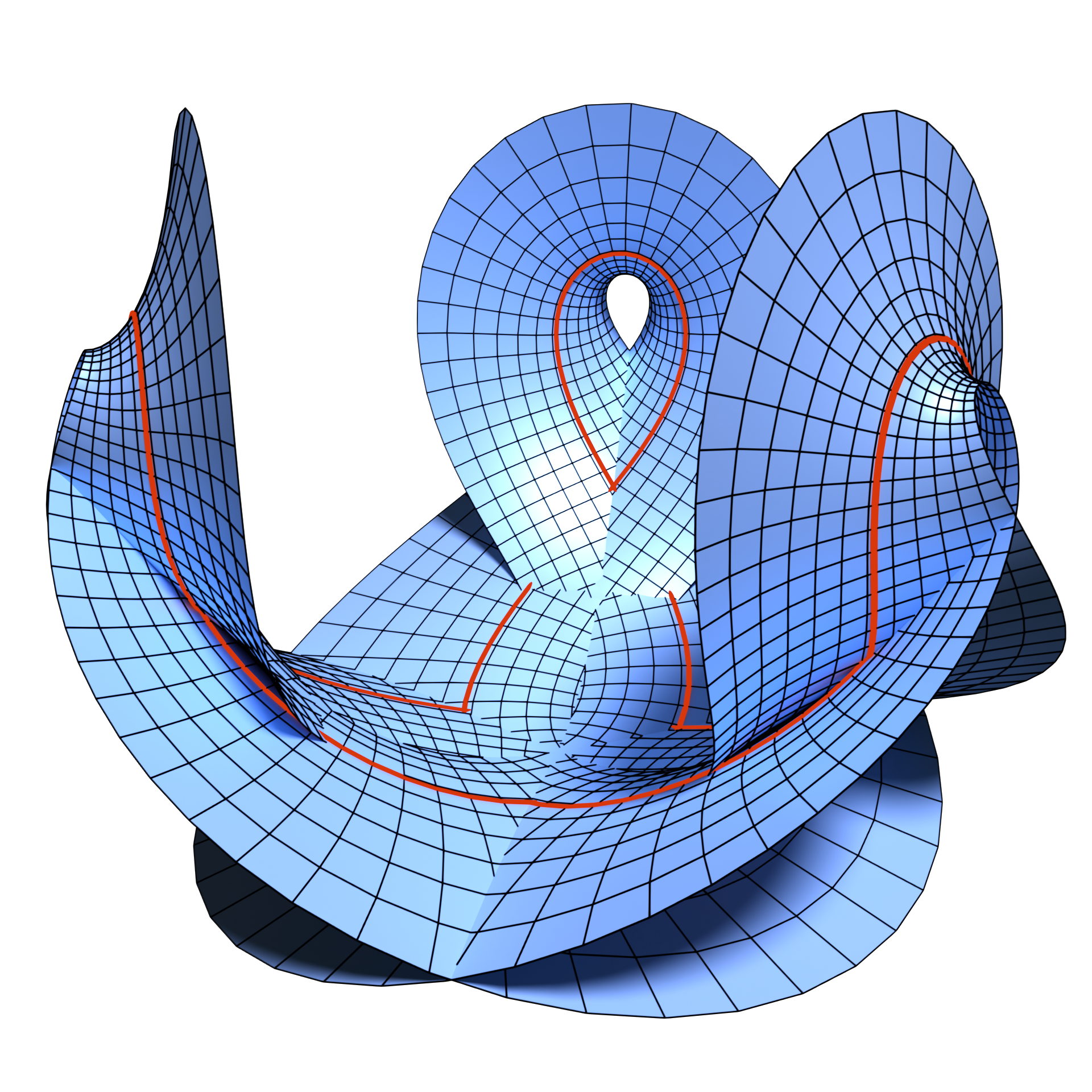}\hfill
    \includegraphics[width=0.32\textwidth]{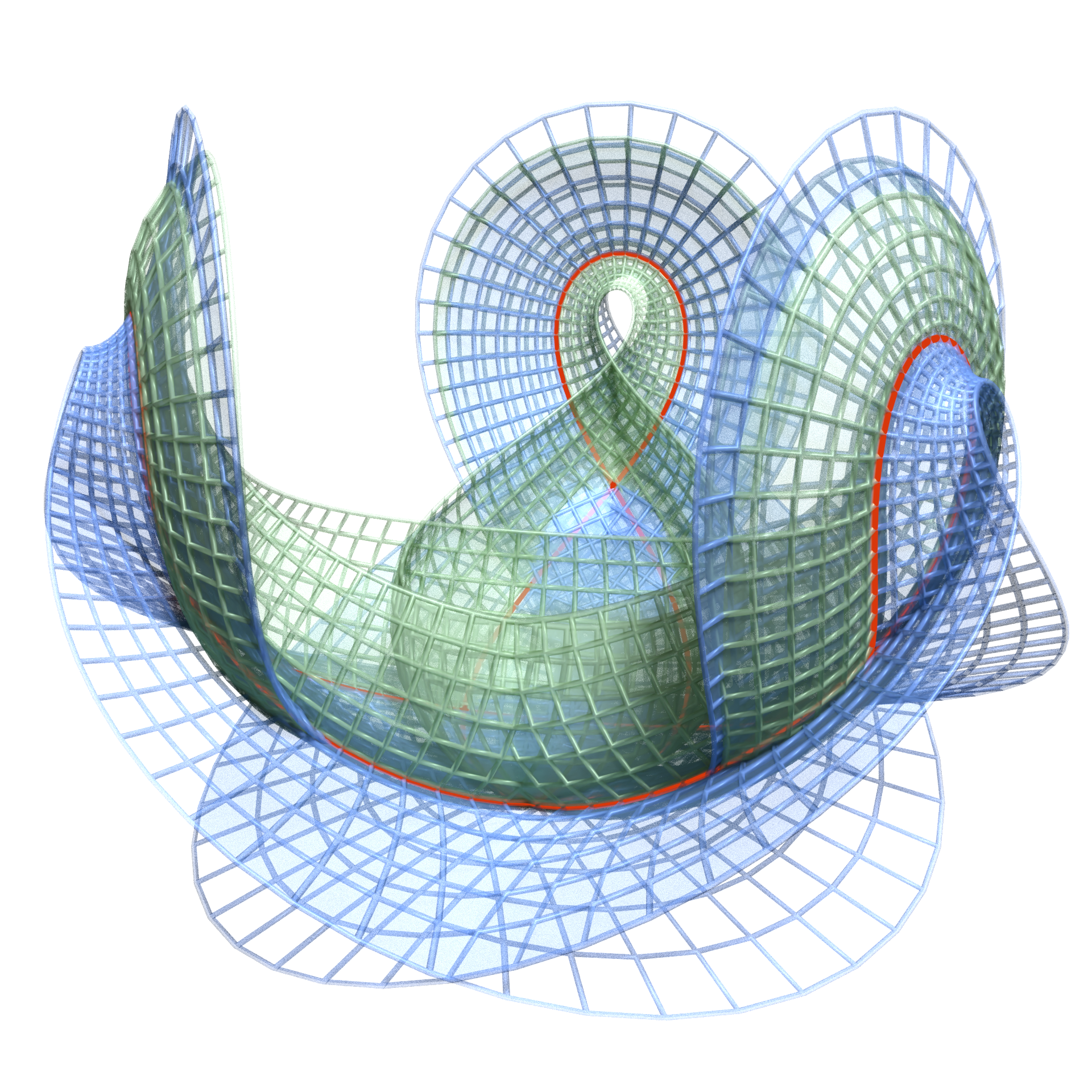}
    \includegraphics[width=0.32\textwidth]{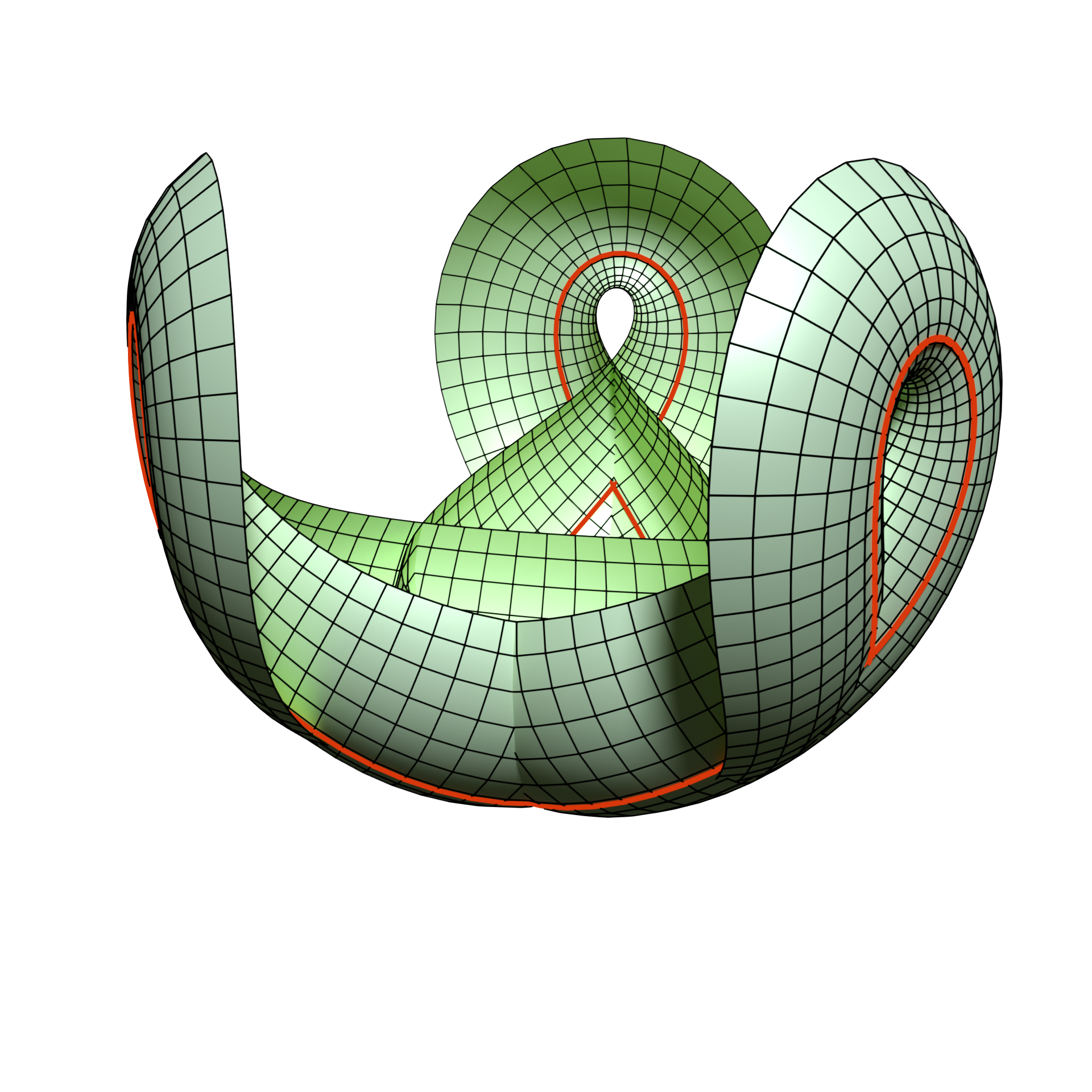}
    \caption{A \Mpair{} consisting of a minimal annulus (left, blue) and an annulus of nonzero constant mean curvature (right, green). The two immersions share a common spherical curvature line (orange) and both have vanishing force and vanishing torque.}
    \label{fig_MomentPair_Intro}
\end{figure}

One of our main contributions is the novel concept of a \emph{\Mpair{}}: a pair of immersed annuli, one minimal and one CMC-H, that coincide along a closed spherical curvature line and have parallel force vectors and vanishing torque around it; see Figure~\ref{fig_MomentPair_Intro}. This approach allows us to use techniques from minimal surface theory (usually different from techniques for CMC-H immersions in $\mathbb{R}^3$) to construct CMC-H annuli with vanishing force and torque. We also prove that these annuli do not extend to topological CMC-H disks, which would be a trivial explanation for their zero force and torque. We introduce the theory of \Mpair s in Section~\ref{sec:MomentPairConstructions}.

The rest of the paper focuses on developing additional theory needed to prove Theorem~\ref{thm:MainTheorem}, which we finally combine in Section~\ref{sec:proofOfMainTheorem}. We construct examples of complete CMC-H cylinders with vanishing force and torque whose associate deformations do not exist. The construction uses \Mpair s from suitable minimal immersions, which we briefly describe.

We prove in Theorem~\ref{thm:MinimalAnnuliWithVanishingForce} that there exist complete minimal immersions foliated by one family of closed spherical curvature lines with infinitely many ends and vanishing force and torque around every nontrivial cycle. The angles of the planar ends can be controlled by a real L\'opez--Ros deformation~\cite{Lopez1991OnEC}, so these complete periodically punctured minimal cylinders with vanishing force and torque come in one-parameter
families. While there are known examples of non-simply connected minimal immersions with vanishing force~\cite{AlarconLopezNullCurves, SmythTinaglia}, vanishing torque has received less attention. To the best of our knowledge, our examples are the first minimal cylinders with infinitely many ends that have both vanishing force and vanishing torque around every cycle. Our examples also appear to be different from the recent free-boundary minimal and CMC-H annuli with one family of spherical curvature lines~\cite{free_boundary,CerezoFernandezMira2025}.

\begin{figure}
    \includegraphics[width=0.45\textwidth]{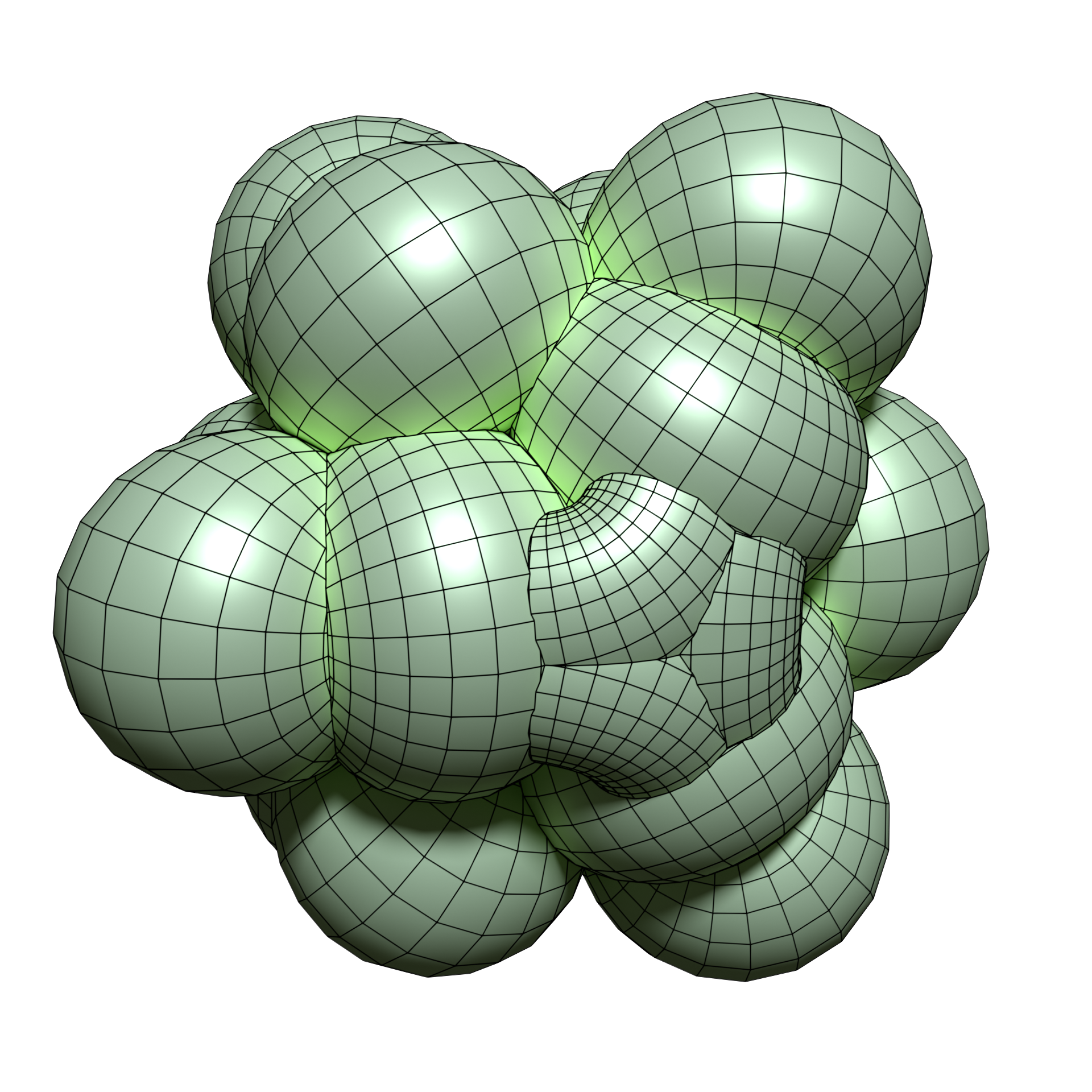}
   \includegraphics[width=0.45\textwidth]{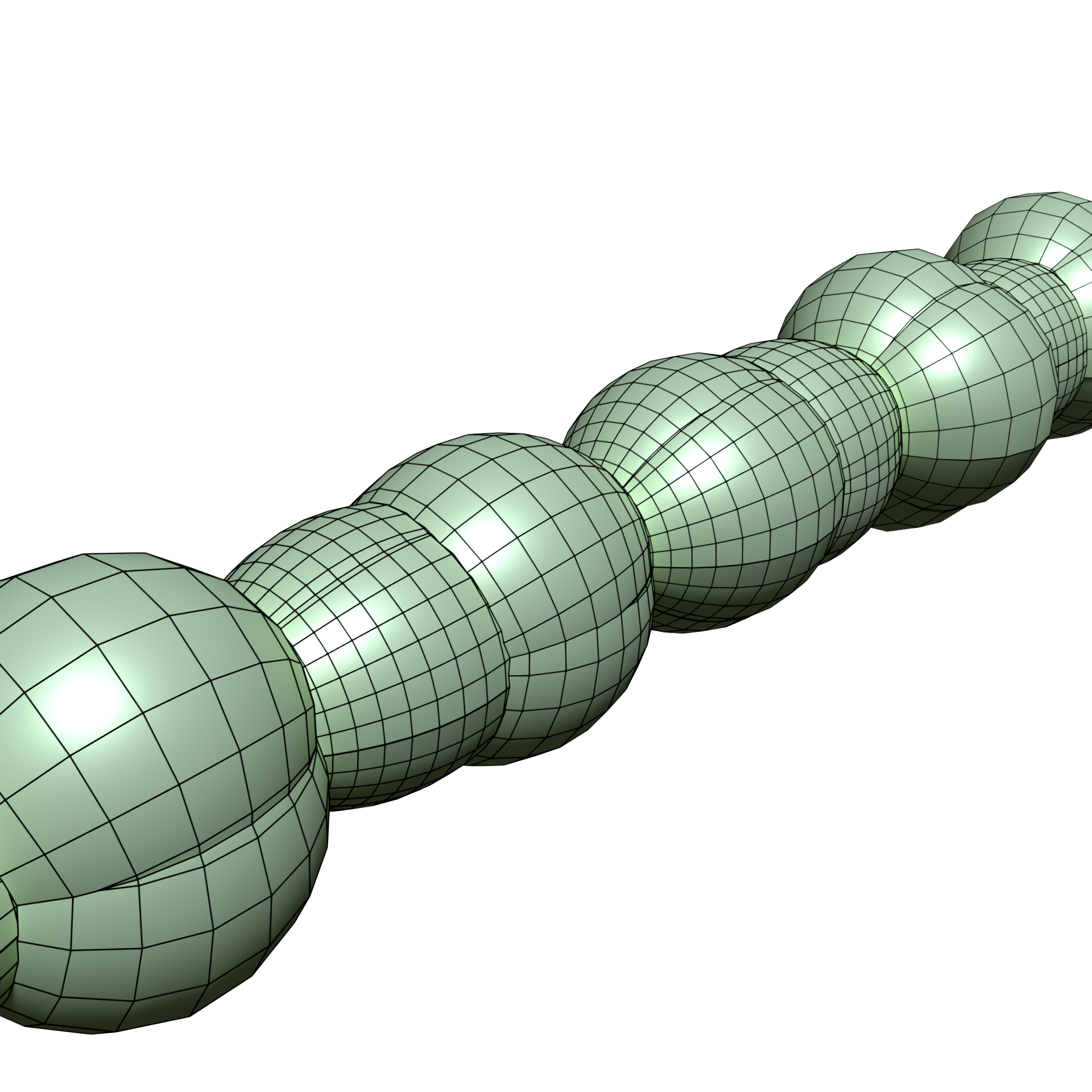}
    \caption{Two complete CMC-H cylinders that are $\pi$-associates of each other. Both have vanishing torque (with respect to a suitable origin), but only the cylinder on the left also has vanishing force. The complete CMC-H cylinder with vanishing force and torque shown on the left was constructed by completing the \Mpair{} CMC-H annulus shown on the right in Figure~\ref{fig_MomentPair_Intro}.}
    \label{fig_completeCMC_Intro}
\end{figure}

For each of these minimal examples with vanishing force and torque, we prove that completeness carries through the construction of \Mpair s. Thus, we construct infinitely many complete CMC-H cylinders with vanishing force and torque. Moreover, we show that when the $\pi$-associate of such a CMC-H cylinder exists, then it also forms a \Mpair{} with a suitable minimal immersion. This allows us to prove that these $\pi$-associate CMC-H cylinders never have vanishing force (see Figure~\ref{fig_completeCMC_Intro}). Hence our examples of complete CMC-H cylinders with vanishing force and torque do not admit an associate deformation, as their $\pi$-associates do not have vanishing force, proving Theorem~\ref{thm:MainTheorem}.

\noindent\hspace{0.385cm}We also prove that such $\pi$-associates exist, showing that trivial moment classes are an extrinsic property.
\begin{theorem}
\label{thm:mainTheorem2}
There exist two complete isometric cylinders in $\mathbb{R}^3$ with the same nonzero constant mean curvature, but one has trivial moment classes while the other has nonvanishing force.
\end{theorem}

\medskip

Taken together, our results reveal unexplored regions of the moduli space of (complete) CMC-H immersions. Some important remaining questions are:
\begin{enumerate}[label=(\roman*), ref=(\roman*)]
\item Do there exist non-simply connected CMC-H immersions with an associate deformation? More generally, are the obstructions (or guaranteed existence) related to new invariants?
\label{openQ:associateDeformation}

\item Do there exist closed (compact, boundary-free), non-simply connected CMC-H immersions with vanishing force and torque around every nontrivial cycle?
\label{openQ:compactExistence}
\end{enumerate}

As a motivation to study Question~\ref{openQ:compactExistence}, it is proven in~\cite{HPSS_momentFree} that every such CMC-H immersion would give rise to Bonnet pairs of the same topological type. This provides a geometric interpretation of CMC-H immersions with vanishing force and torque by connecting them to the global existence theory of immersions sharing the same metric and mean curvature function (Bonnet pairs)~\cite{Bobenko2025Compact}.

\subsection*{Acknowledgements}
We gratefully acknowledge the support (including MATRIX-Simons Travel Grant for ASF) and hospitality of the mathematical research institute MATRIX (Australia) during the Summer 2025 research program \emph{Integrable Geometry: Smooth and Discrete}, where the fundamental ideas of this work were developed. We also thank Franz Pedit and Charles Ouyang for discussions during that stay.

We also thank Rob Kusner for insightful discussions on force and torque, David Brander for conversations on the Bj\"orling problem in the context of the DPW method, Fran Burstall for crucial input on global aspects of spherical curvature lines, and Alec Payne and Tye Lidman for helpful advice on the topology of the minimal immersions.

This work was partially supported by the Simons Foundation Travel Support for Mathematicians (SFI-MPS-TSM-00025143, ASF) and by the Austrian Science Fund (FWF 10.55776/PAT2599325, GS).

%
%
\section{Theory of \Mpair s}
\label{sec:MomentPairConstructions}

The force and torque homological invariants, which together define the moment classes~\cite{Kusner1991Bubbles}, can be computed by integrating closed $\mathbb{R}^3$-valued $1$-forms, as follows.

\begin{theorem}[\mbox{\cite[\S 4]{SmythTinaglia}}]\label{thm_DefForceTorque}
Let $f: M \to \mathbb{R}^3$ be an immersion with constant mean curvature $H \in \mathbb{R}$ and Gauss map $n: M \to S^2$. For each cycle $\Gamma$ in $M$, the force and torque of $f$ around~$\Gamma$ are given by 
\begin{align}
\label{eq:forceComputation}
           \force^f(\Gamma) &= \int_\Gamma (Hf + n) \times df, \\
            \torque^f(\Gamma) &= \int_\Gamma \Big(\frac{2 H}{3} \left ( f \times (f \times df) \right) + f \times (n \times df)\Big).
            \label{eq:torqueComputation}
       \end{align}
In particular, they only depend on the homology class $[\Gamma]\in H_1(M,\mathbb{Z})$ and define homomorphisms
\begin{align*}
\force^f: H_1(M,\mathbb{Z}) \to \mathbb{R}^3 \quad \text{ and } \quad 
\torque^f: H_1(M,\mathbb{Z}) \to \mathbb{R}^3.
\end{align*}
\end{theorem}

\begin{remark}\label{rem_translationInvarianceTorque}
   The force is invariant under translations, whereas the torque changes by $c \times \force^f(\Gamma)$ under the translation $f \mapsto f+c$ by a constant vector~$c \in \mathbb{R}^3$. The torque is therefore independent of the origin only when the force vanishes.
\end{remark}

Our first observation, proven in Lemma~\ref{lem_SphericalvanishingTorque} below, is that a constant mean curvature immersion with a single closed spherical curvature line that lies on a sphere centered at the origin always has zero torque around this curve. This simple fact was one of the starting points of this work, because it reduces vanishing torque to a geometric condition, so that only the force remains to be controlled.

\medskip

\noindent\textbf{Ring Notation.} Throughout the text, we often distinguish a single curvature line $y = y_0$ of a constant mean curvature immersion. A ring above a symbol indicates that the object belongs to this distinguished curve: it is either the restriction of a function to the curve, for example $\mr{f} = f(\cdot, y_0)$, or a constant associated with the curve, for example the radius~$\mr{r}$ of a sphere that contains it. 

We also use the same notation for data prescribed along a curve from which an immersion is then constructed.

\begin{figure}
    \centering
    \includegraphics[width=0.32\textwidth]{figs/MinimalLambdaOneAnulus.png}\hfill
    \includegraphics[width=0.32\textwidth]{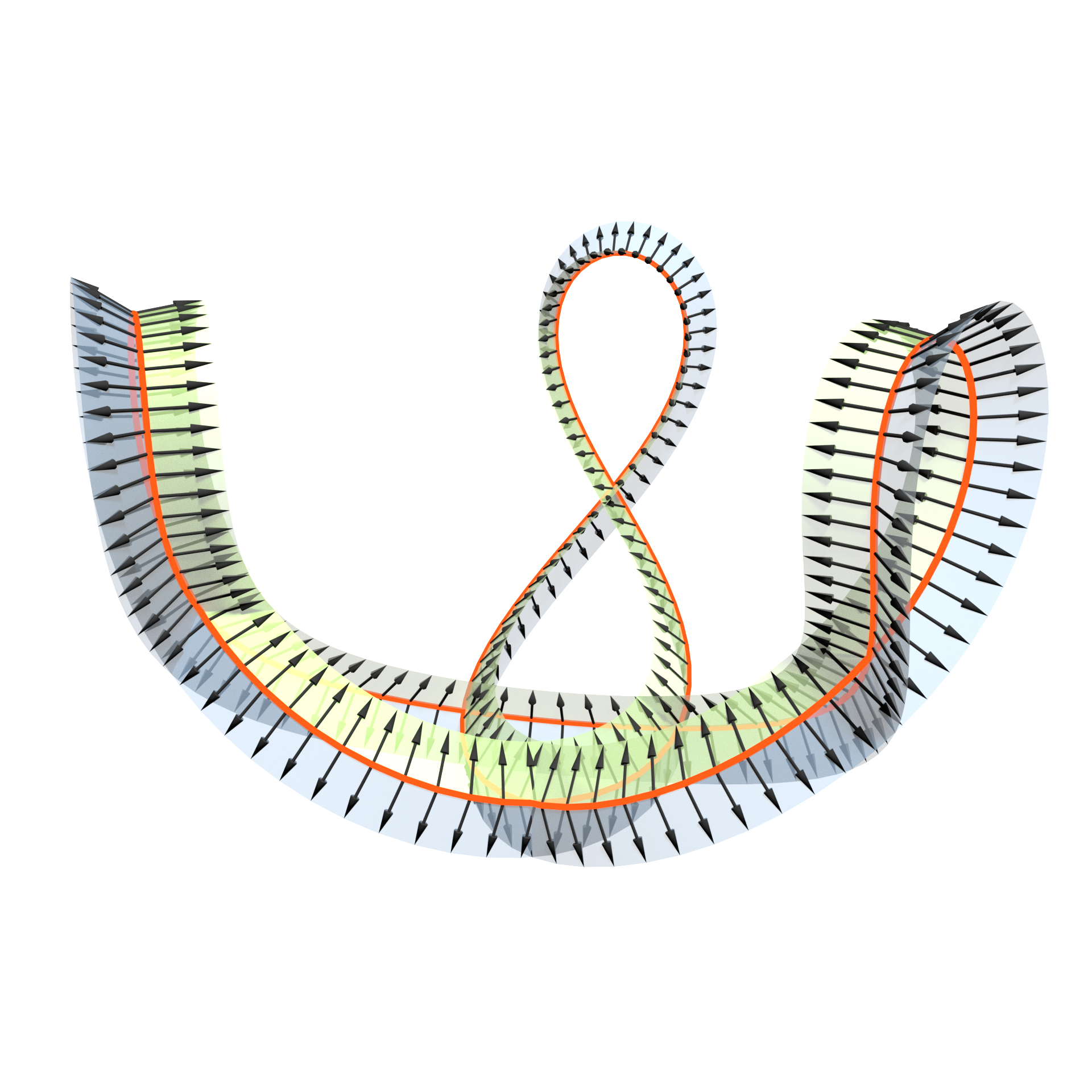}\hfill
    \includegraphics[width=0.32\textwidth]{figs/CMCLambdaOneAnnulus.png}

    \medskip
    \includegraphics[width=0.32\textwidth]{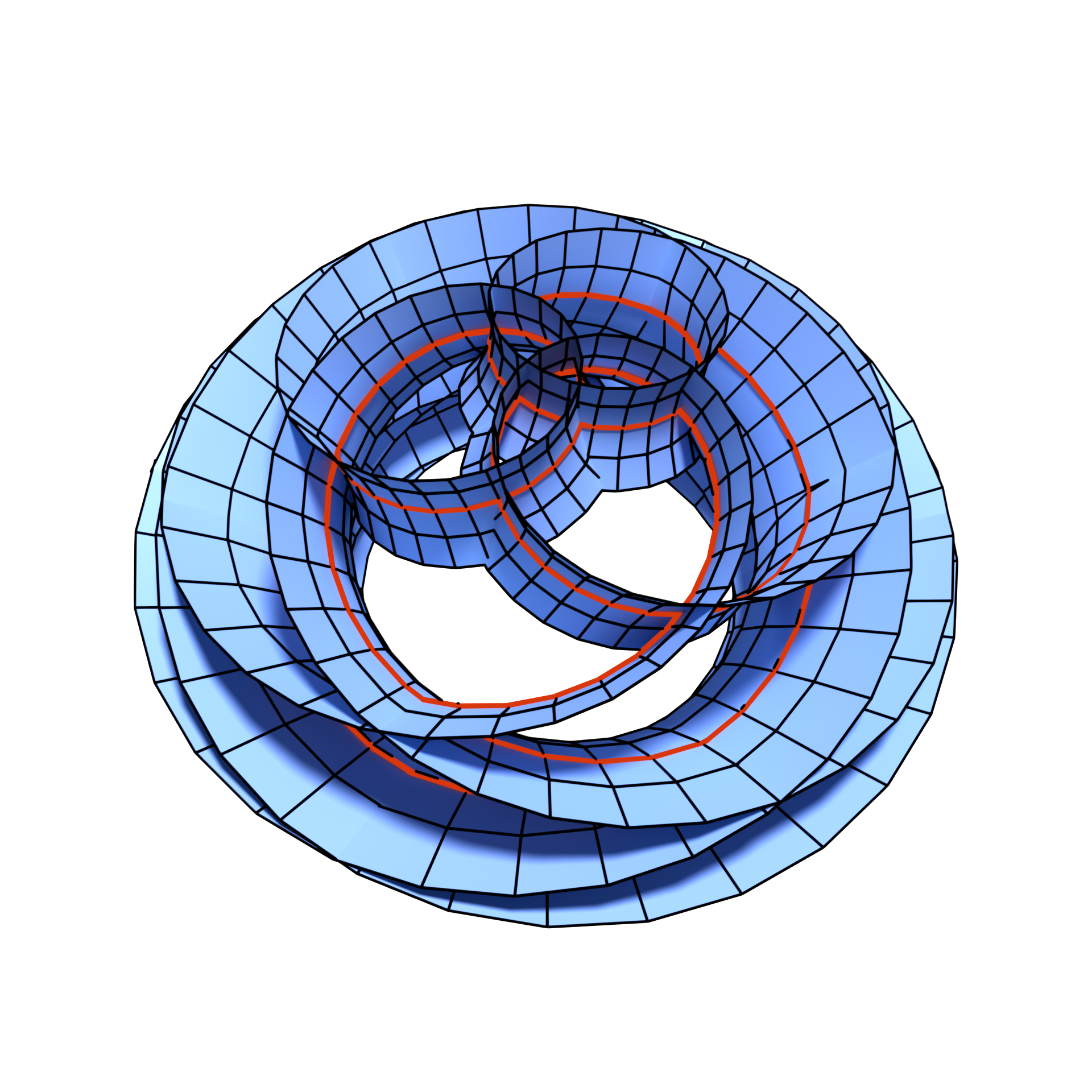}\hfill
    \includegraphics[width=0.32\textwidth]{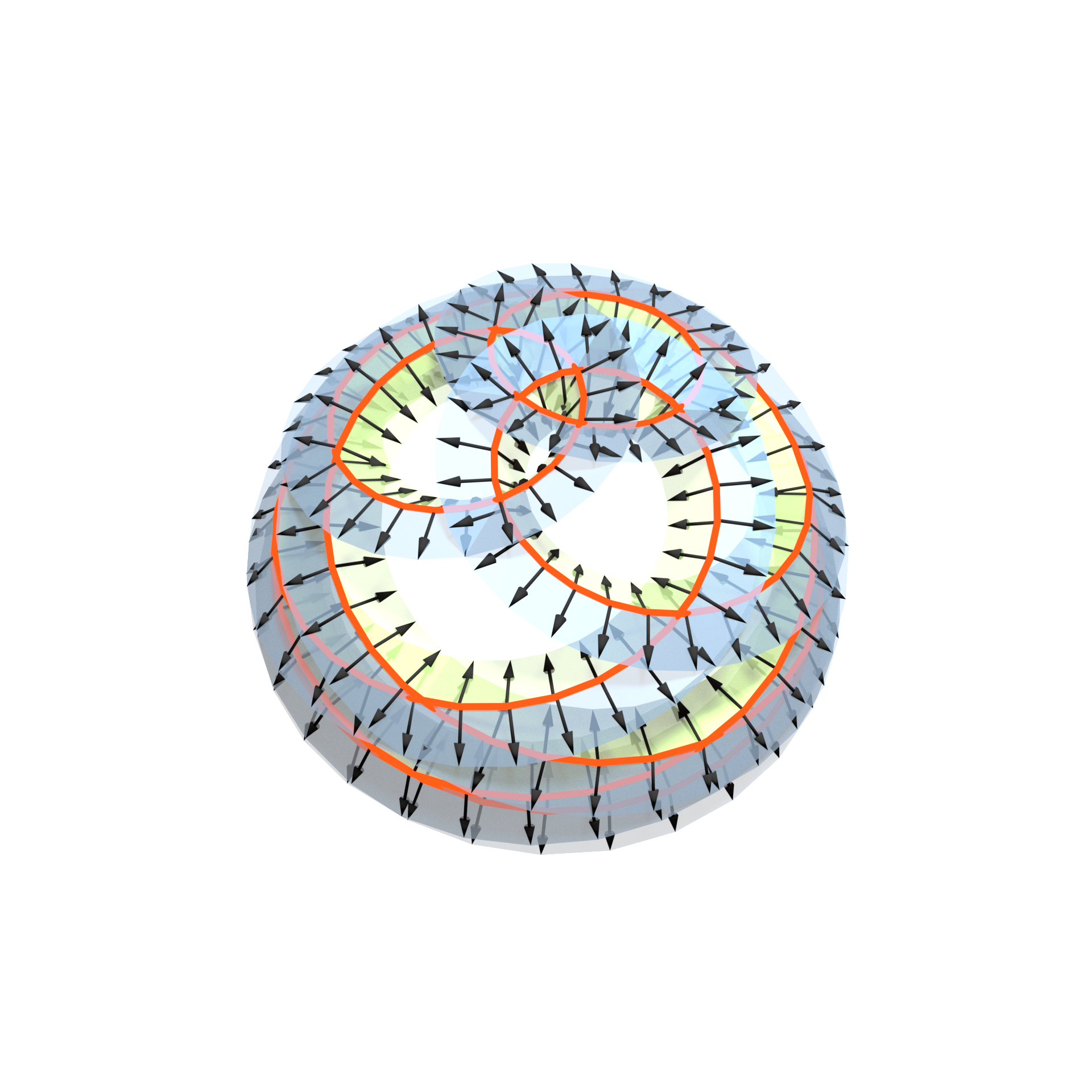}\hfill
    \includegraphics[width=0.32\textwidth]{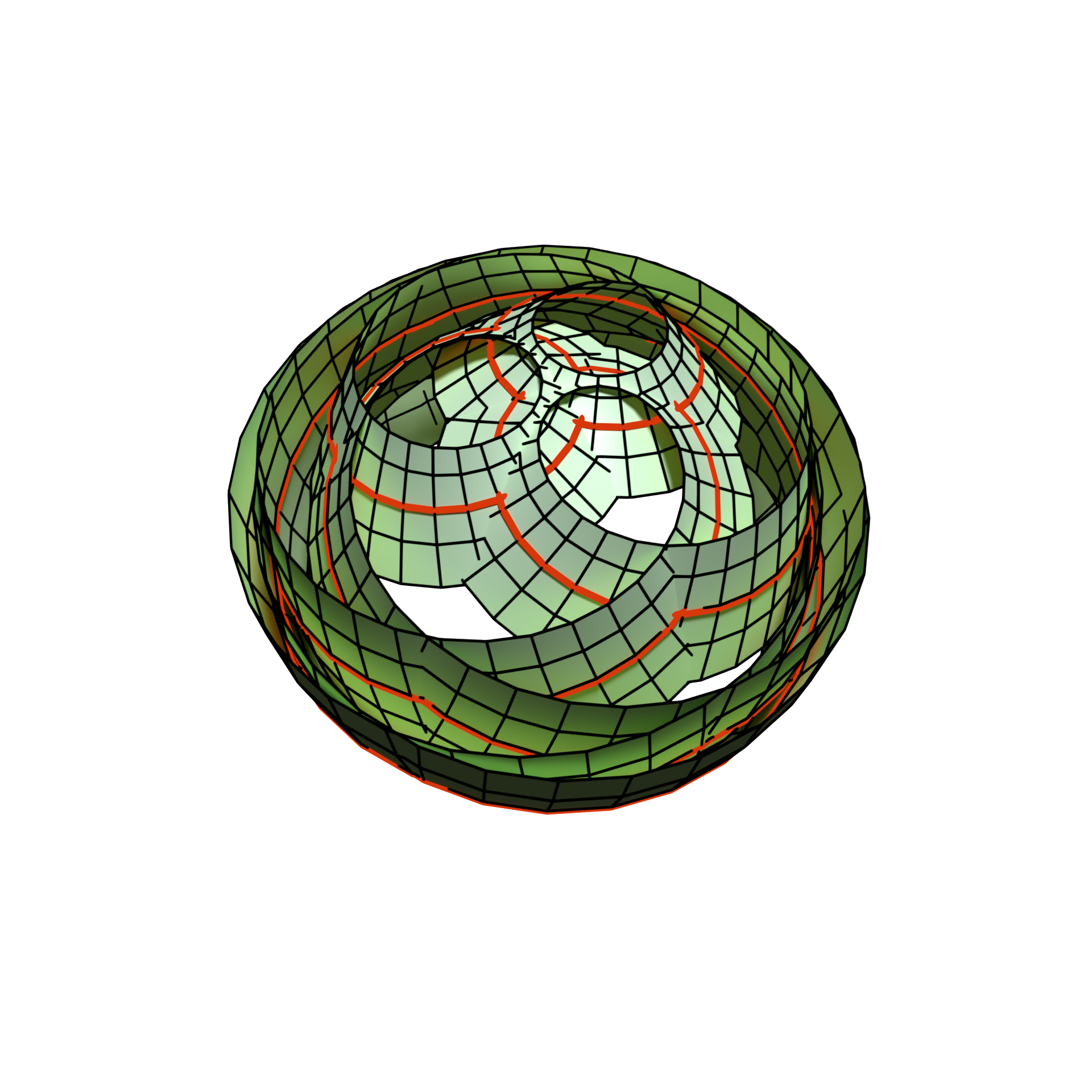}
    \caption{Two \Mpair s whose CMC-H immersions are $\pi$-associates of each other. In each row, a minimal immersion (left, blue) and a CMC-H immersion (right, green) coincide along a closed spherical curvature line (orange); the middle picture shows this shared curve together with the two respective normal fields along it.}
    \label{fig_twoMomentPairs_closed}
\end{figure}

\begin{lemma}\label{lem_SphericalvanishingTorque}
   Let $f: \Sone \times I \to \mathbb{R}^3$ be an immersion with constant mean curvature~$H \in \mathbb{R}$ such that, for some~$y_0 \in I$, the curve $\mr f:= f(\cdot, y_0)$ is a curvature line of~$f$ that lies on a sphere of finite radius centered at the origin. Then the torque of~$f$ around each nontrivial cycle $\Gamma$ vanishes,
    \begin{align*}
    \torque^f (\Gamma) = 0.
    \end{align*}
\end{lemma}
\begin{proof}
Suppose that the curve~$\mr f$ is a curvature line and lies on the sphere $S(0, \mr r)$ with finite radius $0< \mr r < \infty$. We use (\ref{eq:torqueComputation}) to compute the torque around a nontrivial cycle $\Gamma$:
\begin{equation*}
\begin{aligned}
    \torque^f(\Gamma)
    &= \int_\Gamma \Big( \frac{2H}{3} (\mr f \times (\mr f \times d \mr f)) + \mr f \times (\mr n \times d \mr f) \Big) \\
    &= \int_\Gamma \Big( \frac{2H}{3}( \mr f \iinner{\mr f, d \mr f} - d \mr f\iinner{\mr f, \mr f}) + \mr n \iinner{\mr f, d \mr f} - d \mr f\iinner{\mr f, \mr n} \Big).
\end{aligned}
\end{equation*}

The curve~$\mr f$ lies on $S(0, \mr r)$, so $\iinner{\mr f, \mr f} \equiv \mr r^2$ and therefore $d \iinner{\mr f, \mr f} = 2 \iinner{\mr f, d \mr f}=0$. Moreover, since $\mr f$ is a curvature line, it follows from Joachimsthal's theorem that the immersion~$f$ meets the sphere~$S(0, \mr r)$ along $\mr f$ at a constant angle, that is, $\iinner{\mr f, \mr n} \equiv \mr r \cos \mr \theta$ for a constant~$\mr \theta$.

Using these identities and that $\mr f$ is closed, we conclude that
\begin{equation*}
    \torque^f(\Gamma) = - \mr r\left( \frac{2H}{3}\mr r+\cos \mr\theta \right)\int_\Gamma d \mr f = 0. \qedhere
\end{equation*}
\end{proof}
\begin{remark}
The assumption of finite radius is necessary: for example, on Wente
tori, the planar figure-eight curvature lines, which correspond to spheres of infinite radius, have vanishing force but nonvanishing torque~\cite[Remark 3.5]{BreinerKapouleasKleene2022}.
\end{remark}

We now introduce the central notion of this paper, the \Mpair{}: a pair of annuli, one minimal and one CMC-H, that share a common spherical curvature line. Their unit normals along this common curve are related so that the force vectors of the annuli are parallel. In particular, the force of one annulus vanishes if and only if the force of the other does. For examples, see Figures~\ref{fig_MomentPair_Intro} and~\ref{fig_twoMomentPairs_closed}.

\begin{definition}
\label{def:Mpair}
A pair of conformal immersions~$f\smin, f\scmc: \Sone \times I \to \mathbb{R}^3$, one minimal and one CMC-H, is called a \emph{\Mpair{}} if there exists $y_0 \in I$ such that the curves at $y=y_0$ agree,
\begin{align*}
\mr f:= f\smin(\cdot, y_0) = f\scmc(\cdot, y_0): \Sone \to \mathbb{R}^3,
\end{align*}
and the following hold:
\begin{enumerate}
\item $\mr f$ lies on a sphere $S(0,\mr r)$ of radius $0 < \mr r < \infty$ centered at the origin, and is not a circle;
\item $\mr f$ is a curvature line of both immersions and the unit normals $\mr{n}\smin$ and $\mr{n}\scmc$ of $f\smin$ and $f\scmc$  along $\mr f$ are nowhere parallel to $\mr f$, that is, neither immersion is tangent to $S(0,\mr r)$ along $\mr f$;
\item there exists a constant $\mu \in \mathbb{R} \setminus \{0\}$ such that
\begin{align}
\label{eq:momentPairNormalFields}
    \mr{n}\scmc + H \mr{f} = \mu\mr{n}\smin.
\end{align}    
            We refer to the constant $\mu$ as the \emph{ratio} of the \Mpair.
\end{enumerate}
\end{definition}

The geometric relation between the two unit normal fields of a \Mpair{} along the common spherical curvature line is clarified in the following lemma.
\begin{lemma}\label{lem_afterMomentPairDef}
For a \Mpair{} with ratio $\mu$ and common $y_0$-curve $\mr f(\mathbb{S}^1) \subset S(0,\mr r)$, the normal field~$\mr{n}\scmc$ is obtained from $\mr{n}\smin$ by rotating about the common tangent lines of $\mr{f}$ by the constant angle $\varphi \in [0, \pi]$ given by
\begin{equation}
 \cos \varphi = \iinner{\mr n\smin, \mr n\scmc} = \frac{1}{2\mu}(\mu^2-\mr r^2H^2+1).
\end{equation}
\end{lemma}
\begin{proof}
    Since $\mr f$ lies on both immersions $f\smin$ and $f\scmc$, the unit normals $\mr{n}\smin$ and $\mr{n}\scmc$ are both orthogonal to~$\mr f_x$. Therefore, at each point, $\mr{n}\scmc$ is obtained from $\mr{n}\smin$ by a rotation about the tangent line of $\mr f$ by the angle $\varphi \in [0, \pi]$ with $\cos \varphi = \iinner{\mr n\smin, \mr n\scmc}$. It remains to prove that the angle~$\varphi$ is constant.
    
    Using identities obtained from taking the inner product of (\ref{eq:momentPairNormalFields}) with $\mr n\smin$, $\mr f$ and itself, we obtain
    \begin{equation*}
        \cos{\varphi} = \iinner{\mr n\smin, \mr n\scmc} = \mu - H \iinner{\mr f, \mr n\smin} = \frac{1}{2\mu}(\mu^2-\mr r^2 H^2 +1),
    \end{equation*}
    which shows that the rotation angle $\varphi$ is indeed constant.
\end{proof}

Below we show that every \Mpair{} can be constructed from data along the common spherical curvature line by solving the corresponding Bj\"orling problems. We now prove the crucial properties of a \Mpair, which we use to reduce the problem of constructing a non-simply connected CMC-H annulus with vanishing force and torque to finding a suitable minimal annulus.

\begin{lemma}
\label{lem:momentPairProperties}
Let $(f\smin, f\scmc)$ be a \Mpair{} with ratio $\mu$. Then 
\begin{enumerate}
\item \label{item:momentPairEqualForces} for each nontrivial cycle $\Gamma$ we have
\begin{align}
\label{eq:momentPairForceTorque}
\force^{f\scmc}(\Gamma) = \mu \force^{f\smin}(\Gamma) \quad \text{and } \quad \torque^{f\scmc}(\Gamma) = 0 = \torque^{f\smin}(\Gamma),
\end{align}
\item \label{item:momentPairCMCNotADisk} and the annulus $f\scmc$ does not extend to an immersed topological disk of constant mean curvature.
\end{enumerate}
\end{lemma}
\begin{proof} \emph{(i)}
We compute the force using \eqref{eq:forceComputation} around the nontrivial cycle $\Gamma$ of the common curvature line $\mr{f}\scmc = \mr{f}\smin$ on the \Mpair. We use \eqref{eq:momentPairNormalFields} to find
\begin{equation*}
\begin{aligned}
        \force^{f\scmc}(\Gamma) &= \int_\Gamma (H \mr{f}\scmc + \mr{n}\scmc) \times d\mr{f}\scmc \\
        &= \mu \int_\Gamma \mr{n}\smin \times d\mr{f}\smin = \mu\,\force^{f\smin}(\Gamma).
\end{aligned}
\end{equation*}
Moreover, since the common curvature line lies on a sphere centered at the origin, Lemma~\ref{lem_SphericalvanishingTorque} implies that both immersions of a \Mpair{} have vanishing torque around~$\Gamma$.

\medskip

\emph{(ii)} To prove that $f\scmc$ cannot extend to an immersed topological disk, we use the following fact, which is part of the characterization of totally umbilic constant mean curvature disks with regular real analytic boundary given by Brander and L\'opez~\cite[Theorem 1(1)]{BranderLopez2017}:

\emph{If a conformally immersed disk $F: \mathbb{D} \cup \partial \mathbb{D} \to \mathbb{R}^3$ has constant mean curvature $H \neq 0$ and is bounded by a curvature line, then $F$ must be totally umbilic.}

We now use this fact to prove that $f\scmc$ cannot extend to an immersed CMC-H disk $F\scmc: \mathbb{D} \cup \partial \mathbb{D} \to \mathbb{R}^3$ with Gauss map $N\scmc$. If $f\scmc$ extended to an immersed disk, we could restrict to $F\scmc$ bounded by the spherical curvature line $F\scmc \vert_{\partial \mathbb{D}} = \mr{f}\scmc$ with Gauss map  $N\scmc\vert_{\partial \mathbb{D}} = \mr{n}\scmc$, and so $F\scmc$ would be totally umbilic. Thus, $F\scmc$ must be a region on the sphere $S(0,\mr r)$, which is the unique sphere containing its non-circular spherical boundary curve $\mr{f}\scmc$. In particular, the Gauss map of $F\scmc$ is normal to $S(0,\mr r)$ and we obtain 
\begin{equation*}
N\scmc\vert_{\partial \mathbb{D}} = \mr{n}\scmc = \pm \frac{\mr f}{\mr r}.
\end{equation*}
Hence, $\mr{n}\scmc$ is parallel to $\mr f$. This contradicts Definition~\ref{def:Mpair} assumption \emph{(ii)} of a \Mpair{} and we conclude that $f\scmc$ does not extend to a CMC-H disk~$F\scmc$.
\end{proof}

\medskip

We now explain how to construct every \Mpair{} from a candidate for the common spherical curvature line, by solving the corresponding Bj\"orling problems. Note that conformal constant mean curvature immersions are real analytic, so we require this of the initial data.

\begin{definition}
\label{def:genericSphericalCurveWithConstantAngleNormals}
We refer to an immersed curve $\mr{f}: \Sone \to \mathbb{R}^3$ with unit normal field $\mr{n}: \Sone \to S^2$, $\iinner{\mr f', \mr n} =0$, as a \emph{generic spherical curve with constant-angle normals} if 
\begin{enumerate}[label=\textup{(S\arabic*)}, ref=\textup{(S\arabic*)}, leftmargin=*]
\item\label{S1} $\mr{f}$ and $\mr{n}$ are real analytic,
\item\label{S2} the image of $\mr{f}$ is contained in a sphere with radius $0 < \mr r < \infty$ centered at the origin,
\item\label{S3} the image of $\mr{f}$ is not a circle, and
\item\label{S4} the unit normal field $\mr n$ makes a constant angle with $\mr f$ and is nowhere parallel to it, that is, $\iinner{\mr f, \mr n}$ is constant along $\mathbb{S}^1$ and $|\iinner{\mr f, \mr n}| < \mr r$. 
\end{enumerate}
\end{definition}

\bigskip

The solution of the classical Bj\"orling problem shows that every immersed analytic curve with unit normal field extends to a unique immersed minimal annulus. The corresponding CMC-H Bj\"orling problem also has a unique solution, and was solved by Brander and Dorfmeister~\cite{BranderDorfmeister2010}, where Schwarz's explicit formula to solve the minimal problem is also given. We summarize the minimal and CMC-H solutions in one result, focusing on when the domain is $\Sone$, understood, for example, as a periodic reduction of $\mathbb{R}$.

\begin{theorem}[\mbox{\cite{BranderDorfmeister2010}}]
\label{thm:bjoerlingProblem}
Let $\mr{f}: \Sone \to \mathbb{R}^3$ be a real analytic immersed curve and $\mr{n}: \Sone \to S^2$ a real analytic unit normal vector field along $\mr{f}$. Then there exists a unique solution to the constant mean curvature Bj\"orling problem with initial data $\mr{f}$, $\mr{n}$ and $H \in \mathbb{R}$; it is a conformal immersion $f: \Sone \times I \to \mathbb{R}^3$ with constant mean curvature $H$ and Gauss map $n: \Sone \times I \to S^2$ such that for some $y_0 \in I \subset \mathbb{R}$ the restrictions $f(\cdot, y_0)=\mr{f}$ and $n(\cdot, y_0)=\mr n$ agree with the initial data.
\end{theorem}

We now show how to construct every \Mpair.

\begin{lemma}
\label{lem:momentPairBjoerlingDataCharacterization}
Let $\mr{f}: \Sone \to \mathbb{R}^3$ and $\mr{n}: \Sone \to S^2$ be a generic spherical curve with constant-angle normals and fix $\mu \in \mathbb{R}\setminus \{ 0 \}$ and $H \neq 0$ so that $|\mu \mr n - H \mr f|=1$. Then there exist an interval $I \subset \mathbb{R}$ and $y_0 \in I$ such that
\begin{enumerate}
\item the solution $f\smin: \Sone \times I \to \mathbb{R}^3$ of the minimal Bj\"orling problem with initial data 
\begin{align}\label{eq:initialDataMin}
\mr f\smin = \mr{f}, \quad \mr n\smin = \mr{n},
\end{align}
and
\item the solution $f\scmc: \Sone \times I \to \mathbb{R}^3$ of the CMC-H Bj\"orling problem with initial data 
\begin{align}
\label{eq:initialData}
  \mr{f}\scmc = \mr{f}, \quad 
  \mr{n}\scmc = \mu\mr{n} - H \mr{f}
\end{align}
\end{enumerate}
form a \Mpair{} with ratio~$\mu$. Conversely, every \Mpair{} arises this way.
\end{lemma}
\begin{proof}
Since $\mr f$ lies on a sphere~$S(0,\mr r)$, we have $\iinner{\mr f_x, \mr f}=0$ and therefore
\begin{equation*}
    \iinner{\mr n\scmc, \mr f_x} = \mu \iinner{\mr n, \mr f_x} - H\iinner{\mr f, \mr f_x} = 0.
\end{equation*}
Moreover, $|\mr n\scmc| = |\mu\mr n - H \mr f|=1$ by the choice of $\mu$ and $H$. Thus, the prescribed data in \emph{(i)} and \emph{(ii)} are indeed admissible Bj\"orling data.

To prove that the generated pair is a \Mpair, we use the properties of a generic spherical curve (see Definition~\ref{def:genericSphericalCurveWithConstantAngleNormals}), which are designed to match the conditions of a \Mpair. We verify each \Mpair{} property in turn. First note that the annuli $f\smin$ and $f\scmc$ share the spherical curve $\mr{f}$ in~$S(0,\mr r)$. Second, $\mr{f}$ is not a circle and forms a constant angle with its unit normal field $\mr{n} = \mr{n}\smin$, and also with the unit normal field $\mr{n}\scmc$ in \eqref{eq:initialData}, since $\iinner{\mr n\scmc, \mr f} = \mu\iinner{\mr n, \mr f} - H \mr r^2$ is constant. So, by Joachimsthal's theorem $\mr{f}$ is a curvature line of both $f\smin$ and $f\scmc$. Moreover, $f\smin$ is not tangent to the sphere along $\mr f$ by Definition~\ref{def:genericSphericalCurveWithConstantAngleNormals}. Since $\mu \neq 0$ and $\mr n$ is nowhere parallel to $\mr f$, also $\mr n\scmc$ is not parallel to $\mr f$, so $f\scmc$ is not tangent to the sphere either. Third, $\mr{n}\scmc$ in \eqref{eq:initialData} agrees with \eqref{eq:momentPairNormalFields}. Thus, $(f\smin,f\scmc)$ is a \Mpair.
 
Conversely, for a given \Mpair{} with ratio~$\mu$, property~(\ref {eq:momentPairNormalFields}) yields $1=|\mr n\scmc| = |\mu \mr n\smin - H\mr f|$. Moreover, the common spherical curvature line of a \Mpair{} satisfies the properties in Definition~\ref{def:genericSphericalCurveWithConstantAngleNormals} and the Bj\"orling data~\eqref{eq:initialDataMin} and~\eqref{eq:initialData} for the minimal and CMC-H annulus. Since Bj\"orling solutions are unique, we recover the \Mpair.
\end{proof}

\begin{remark}
By properties \ref{S2} and \ref{S4} of a generic spherical curve with constant-angle normals, the condition~$|\mu \mr n - H \mr f|=1$ in Lemma~\ref{lem:momentPairBjoerlingDataCharacterization} does not depend on the point of the curve. For given $H \neq 0$ it is the following quadratic equation for the ratio~$\mu$: 
\begin{equation*}
    \mu^2 - 2\mu H\iinner{\mr f, \mr n} + H^2 \mr r^2 = 1,
\end{equation*}
which has real solutions if and only if $H^2 (\mr r^2 - \iinner{\mr f, \mr n}^2) \leq 1$, and a nonzero one unless $H^2 \mr r^2 = 1$ and $\iinner{\mr f, \mr n} = 0$.
\end{remark}

We reduce the construction of a \Mpair{} with vanishing force and vanishing torque to a condition on the common spherical curvature line.

\begin{theorem}
\label{thm:curveToMomentPair}
Let  $(f\smin, f\scmc)$ be a \Mpair{} generated from Bj\"orling data $\mr{f},\mr{n}$ and $H$ as in Lemma~\ref{lem:momentPairBjoerlingDataCharacterization}. Then the annuli $f\smin, f\scmc: \Sone \times I \to \mathbb{R}^3$ have vanishing force and vanishing torque for each nontrivial cycle~$\Gamma$,
\begin{align}
\force^{f\scmc}(\Gamma) = \force^{f\smin}(\Gamma) = 0 \quad \text { and } \quad 
\torque^{f\scmc}(\Gamma) = \torque^{f\smin}(\Gamma) = 0,
\end{align}
if and only if the curve data satisfy
\begin{align}
\label{eq:momentPairVanishingForceBjoerlingDataCharacterization}
\int_{\Sone} \mr{n} \times d\mr{f} = 0.
\end{align}
Moreover, the annulus $f\scmc$ does not extend to an immersed CMC-H disk.
\end{theorem}
\begin{proof}
By Lemma~\ref{lem:momentPairProperties} we see that the torque vanishes and that the force vectors are parallel. Moreover, we have that $f\scmc$ does not extend to a disk. Thus, it remains to characterize when the force of the minimal immersion around the nontrivial cycle~$\Gamma$ vanishes. The force of $f\smin$ around $\Gamma$ is computed using~\eqref{eq:forceComputation} with $H = 0$, which means this force is zero exactly when condition \eqref{eq:momentPairVanishingForceBjoerlingDataCharacterization} holds.
\end{proof}

This theorem allows us to show that uncountably many spherical curves give rise to a \Mpair{} whose CMC-H annulus~$f\scmc$ has vanishing force and vanishing torque, even though it cannot be extended to a CMC-H disk.

To better understand condition~\eqref{eq:momentPairVanishingForceBjoerlingDataCharacterization}, we can parametrize constant-angle normals along a spherical curve. For simpler formulas, we rescale so that $\mr{f}: \Sone \to S(0,1)$ maps to the unit sphere. Since $\mr{f}$ is its own sphere normal, we can rotate by a fixed angle $\mr{\theta} \in [-\pi, \pi]$ to find the unit normal field $n_{\mr\theta}$ with constant angle $\mr{\theta}$ explicitly: 
\begin{align}\label{eq_forAngle}
n_{\mr\theta}(x) := \cos \mr\theta \mr{f}(x) + \sin \mr\theta \left( \frac{\mr{f}'(x)}{|\mr{f}'(x)|} \times \mr{f}(x)\right).
\end{align}
With $\mr{n} = n_{\mr\theta}$, and using that $\iinner{\mr{f}, d\mr{f}} = 0$, condition \eqref{eq:momentPairVanishingForceBjoerlingDataCharacterization} is equivalent to
\begin{align}
\label{eq:momentPairVanishingForceBjoerlingDataParallelVectorCondition}
\cos \mr{\theta} \int_0^{2\pi} \mr{f}(x) \times \mr{f}'(x)dx = -\sin \mr{\theta} \int_0^{2\pi} \mr{f}(x) |\mr{f}'(x)| dx.
 \end{align}
Therefore, Theorem~\ref{thm:curveToMomentPair} applies with \eqref{eq:momentPairVanishingForceBjoerlingDataCharacterization} satisfied when the vector-valued integrals on the left and the right are parallel (in general they are not) and $|\cos\mr\theta| \neq 1$.

For example, if a closed spherical curve $\mr{f}$ is symmetric under a discrete rotation about a fixed axis $v \in \mathbb{R}^3$ that preserves the orientation of the curve, then the vector-valued integrals must both be parallel to $v$. When both integrals are nonzero, we can then choose $\mr\theta$ so that \eqref{eq:momentPairVanishingForceBjoerlingDataParallelVectorCondition} holds and $|\cos\mr\theta| \neq 1$. This determines $n_{\mr{\theta}}$ and, by Theorem~\ref{thm:curveToMomentPair} with compatible choice of mean curvature $H \neq 0$ and ratio $\mu$, provides a \Mpair{} with vanishing force and torque.

An explicit example where both integrals in \eqref{eq:momentPairVanishingForceBjoerlingDataParallelVectorCondition} are zero is the following tennis ball curve
\begin{align}
\label{eq:tennisball}
\mr{f}(x) = \frac{1}{3 + \sqrt{3}}\left (3 \sin x + \sqrt{3} \sin 3 x, 3 \cos x - \sqrt{3} \cos 3 x, 2\cdot 3^{\frac{3}{4}} \cos 2 x \right).
\end{align}
Thus, $\mr{f}$ in \eqref{eq:tennisball} and each choice of $n_{\mr\theta}$ with $\mr{\theta}$ satisfying $|\cos\mr\theta| \neq 1$, and with compatible choice of mean curvature $H \neq 0$ and ratio $\mu$, gives rise to a \Mpair{} with vanishing force and vanishing torque.

\bigskip

\Mpair s can also be generated from minimal immersions. We use this approach to construct a \Mpair{} with vanishing force and torque in which the CMC-H immersion is a complete cylinder. The following is an immediate consequence of Theorem~\ref{thm:curveToMomentPair}.

\begin{corollary}
\label{cor:CMCFromMinimal}
Let $f\smin: M \to \mathbb{R}^3$ be a minimal immersion with Gauss map $n\smin$ such that there exists a nontrivial cycle $\Gamma$ in $M$ satisfying
\begin{enumerate}
\item $f\smin(\Gamma)$ with the normal field $n\smin|_\Gamma$ is a generic spherical curve with constant-angle normals, and
\item $\force^{f\smin}(\Gamma)=0$.
\end{enumerate}
Then, for every $\mu \in \mathbb{R}\setminus \{ 0 \}$ and $H \neq 0$ with $|\mu n\smin - H f\smin|=1$ along $\Gamma$, the minimal immersion~$f\smin$ gives rise to a \Mpair{} whose CMC-H annulus $f\scmc: \Sone \times I \to \mathbb{R}^3$ has vanishing force and vanishing torque, and does not extend to an immersed CMC-H disk.
\end{corollary}

\subsection{How we prove Theorem~\ref{thm:MainTheorem}}
\label{subsec:howToProveMainTheorem}
The rest of the paper is devoted to proving Theorem~\ref{thm:MainTheorem} by constructing examples of CMC-H immersions with vanishing force and vanishing torque that are \emph{complete}. These examples will be foliated by one family of spherical curvature lines. We further prove that these complete CMC-H cylinders do not admit an associate deformation.

Here is an outline of the construction.
We apply Corollary~\ref{cor:CMCFromMinimal} to a minimal annulus with vanishing force that is foliated by one family of spherical curvature lines. This yields a \Mpair{} whose CMC-H annulus $f\scmc$ has vanishing force and torque. Using Wente's explicit description of constant mean curvature surfaces with one family of spherical curvature lines~\cite{wente_ennepertype}, we prove that the CMC-H annulus $f\scmc$ is also foliated by one family of spherical curvature lines. We then apply the beautiful results of Pinkall and Sterling~\cite{PinkallSterling1989} to conclude that the annulus $f\scmc$ extends to a complete CMC-H cylinder.

In Section~\ref{sec:foliatedBySphericalCurvatureLines} we reduce the construction to finding particular minimal immersions foliated by one family of spherical curvature lines, which we then construct in Section~\ref{sec:minimal}. In Section~\ref{sec:proofOfMainTheorem} we put all the pieces together to conclude Theorem~\ref{thm:MainTheorem}.

%
%
\section{\Mpair s with one family of spherical curvature lines}
\label{sec:foliatedBySphericalCurvatureLines}
We apply the theory of \Mpair s to the class of immersions
with \emph{one family of spherical curvature lines}. By this we mean that each curve in this family lies on a sphere or in a plane. If every curve in the family lies in a plane, we call the family \emph{planar}.

To study their CMC-H associate deformations, we introduce some terminology. A non-simply connected CMC-H immersion $f\scmc: M \to \mathbb{R}^3$ may not admit an associate deformation circle of immersions $f\scmc^\phi$ for all $\phi \in [0, 2\pi]$, but it always admits an associate deformation circle of its universal cover. If there exists a $\phi$ such that the immersion descends from the universal cover to $M$, then we call $f\scmc^\phi: M \to \mathbb{R}^3$ the \emph{$\phi$-associate}. 

In this section, our specific goal is to prove the following.

\begin{theorem}
\label{thm:reduceToMinimal}
Let $(f\smin,f\scmc)$ be a \Mpair. If $f\smin$ has spherical $x$-curvature lines with vanishing force, then 
\begin{enumerate}[ref=\thetheorem\,\textit{(\roman*)}]
\item \label{thm:reduceToMinimal:item:CMCComplete}$ f\scmc$ extends to a complete immersed CMC-H cylinder~$\Sone \times \mathbb{R} \to \mathbb{R}^3$ with vanishing force and vanishing torque around every nontrivial cycle; and
\item \label{thm:reduceToMinimal:item:CMCPiAssociate} if the $\pi$-associate $f\scmc^\pi: \Sone \times \mathbb{R} \to \mathbb{R}^3$ exists (and the constant $m \neq 0$ in Lemma~\ref{lem:bjoerlingForCMCPiAssociateANDMinimal}), it forms a \Mpair{} with a suitable minimal immersion $f^\pi\smin$ that also has spherical $x$-curvature lines.
\end{enumerate}
In particular, $f\scmc$ extends to a complete immersed CMC-H cylinder with vanishing force and vanishing torque, and the force and torque of the $\pi$-associate $f^\pi\scmc$ are controlled by the minimal immersion $f^\pi\smin$.
\end{theorem}
In Section~\ref{sec:minimal} we prove that minimal annuli satisfying the hypotheses of Theorem~\ref{thm:reduceToMinimal} exist. In Section~\ref{sec:proofOfMainTheorem} we additionally prove that $f\smin$ and $f^\pi\smin$ cannot simultaneously have vanishing force. Thus, $f\scmc$ does not have an associate deformation, proving Theorem~\ref{thm:MainTheorem}.

%
%
\subsection{Background on spherical curvature lines}\label{subsec_backgroundConformalCMC}
We begin by fixing our notation and recalling the theory of constant mean curvature immersions with spherical curvature lines; see~\cite{DobrinerMinimal1887,DobrinerCMC1887,wente_ennepertype,PinkallSterling1993}. 

Note that most of the results in this subsection include both minimal and CMC-H immersions.

\medskip

\noindent\textbf{Notation for Conformal Curvature Line Immersions.} We consider a non-totally umbilic constant mean curvature immersion $f: M \to \mathbb{R}^3$ expressed in conformal curvature line coordinates $(x,y)$. Let $n:=\frac{f_x \times f_y}{|f_x \times f_y|}$ be its Gauss map. Then the first and second fundamental forms are given by
\begin{align}
\label{eq:firstAndSecondFF}
    \iinner{df, df} = e^{2\omega} (dx^2 + dy^2), \quad 
    -\iinner{df,dn} = (e^{2\omega} H + Q) dx^2 + (e^{2\omega} H - Q) dy^2,
\end{align}
where $\omega: M \to \mathbb{R}$ is the conformal factor, $H \in \mathbb{R}$ is the constant mean curvature and $Q \in \mathbb{R}\setminus \{ 0 \}$ the constant Hopf function. The conformal factor~$\omega$ satisfies the Gauss equation
\begin{align}
\label{eq:generalSinhGordon}
\omega_{xx} + \omega_{yy} + H^2 e^{2\omega} - Q^2 e^{-2\omega} = 0.
\end{align}

As in Section~\ref{sec:MomentPairConstructions}, a ring denotes restriction to the curvature line $y = y_0$, so that $\mr f = f(\cdot,y_0)$, $\mr n = n(\cdot,y_0)$, $\mr\omega = \omega(\cdot, y_0)$, $\mr\omega_x = \omega_x(\cdot,y_0)$ and $\mr\omega_y = \omega_y(\cdot,y_0)$. Along the curvature line~$\mr f$, we use the orthonormal frame
\begin{equation}\label{eq_frameDef}
    \mr{\tau}:= e^{-\mr\omega} f_x(\cdot, y_0), \quad \mr{\eta}:= e^{-\mr\omega} f_y(\cdot, y_0), \quad \mr{n} = \mr{\tau} \times \mr{\eta},
\end{equation}
and the frame equations
\begin{equation}\label{eq_frame_forSingleCurvLineProof}
\mr \eta_x = \mr \omega_y\,\mr \tau,\qquad
\mr n_x = -\big( H e^{\mr\omega} + Q e^{-\mr\omega} \big) \mr\tau.
\end{equation}

\noindent \textbf{Signed Intersection Angle.} Suppose that the framed curve~$\mr f$ lies on a sphere $ S(\mr c, \mr r)$ with center $\mr c \in \mathbb{R}^3$ and radius $0 < \mr r < \infty$ and let $\SN := \frac{1}{\mr r}(\mr f - \mr c)$ be the outward-pointing unit normal of the sphere~$S(\mr c, \mr r)$ along $\mr f$. By Joachimsthal's theorem, the surface then meets the sphere along the curve at a constant angle, which we consider as an oriented angle in the following way.

Differentiating $|\mr f - \mr c|^2 = \mr r^2$ shows that $\iinner{\SN, \mr\tau} = 0$. Thus, the sphere normal~$\SN$ is a unit vector in the span of $\mr n$ and $\mr \eta$, and there is a unique constant~$\mr\theta$ with values in $(-\pi,\pi]$ such that
\begin{equation}\label{eq_angleNS}
   \SN = \cos \mr{\theta}\,\mr{n} + \sin \mr{\theta}\,\mr \eta .
\end{equation}
We call the constant $\mr\theta \in (-\pi,\pi]$ the \emph{signed intersection angle} along~$\mr f$. Since $\mr\tau \times \SN = \sin\mr\theta\,\mr n - \cos\mr\theta\,\mr\eta$, identity~\eqref{eq_angleNS} is equivalent to
\begin{equation}\label{eq_anglen}
    \mr{n} = \cos \mr{\theta}\, \SN + \sin \mr{\theta}\, \big( \mr\tau \times \SN \big ).
\end{equation}

\medskip

The following lemma characterizes, in terms of the conformal factor~$\omega$, the curvature lines of a constant mean curvature immersion that are generic spherical curves with constant-angle normals. These curves were shown in Lemma~\ref{lem:momentPairBjoerlingDataCharacterization} to be the Bj\"orling data generating \Mpair{}s.

\begin{lemma}\label{lem_genericDataNonzero}
Let $f:\Sone\times I \to \mathbb{R}^3$ be a constant mean curvature immersion in conformal curvature line coordinates. Fix $y_0 \in I$ and let $\mr f := f(\cdot, y_0)$ and $\mr n := n(\cdot,y_0)$. The following are equivalent:
\begin{enumerate}
\item there is $\mr c \in \mathbb{R}^3$ such that $\mr f - \mr c$ and $\mr n$ form a generic spherical curve with constant-angle normals;

\item $\omega_x(\cdot, y_0) \not\equiv 0$ and there are constants $\mr\alpha, \mr\beta \in \mathbb{R}$ with $\mr D := Q\mr\alpha - H\mr\beta \neq 0$ such that
\begin{equation}\label{eq_sphericalityCondSingle}
     2\mr{\omega}_y = \mr{\alpha} e^{\mr{\omega}} + \mr{\beta} e^{-\mr{\omega}} \quad \text{along } \mr f.
\end{equation}
\end{enumerate}
In this case, $\mr f - \mr c$ lies on a sphere $S(0, \mr r)$ with $0 < \mr r < \infty$, the constant signed intersection angle~$\mr \theta$ satisfies $\sin \mr\theta \neq 0$ and the following two identities hold
\begin{equation}\label{eq_sphericalityCondSingle2}
  \mr{\alpha} = 2(\mr r \sin \mr{\theta})^{-1} + 2 H \cot \mr{\theta}, \quad \mr{\beta} = 2 Q \cot \mr{\theta}.
\end{equation}
\end{lemma}

\begin{proof}
We begin by proving the following claim, which we need for both directions of the proof.

\medskip

\emph{Claim.} Suppose that \eqref{eq_sphericalityCondSingle} holds with $\mr D \neq 0$. Then $\mr f$ lies in a plane if and only if $\mr\omega$ is constant.

\emph{Proof of the claim.}
Along the curve~$\mr f$, consider the vector field
\begin{equation}\label{eq_planarityField}
    W := \mr\tau_x \times \mr\tau = \big( He^{\mr\omega} + Qe^{-\mr\omega} \big)\,\mr\eta + \mr\omega_y\,\mr n,
\end{equation}
where we used $\mr\tau_x = -\mr\omega_y\,\mr\eta + (He^{\mr\omega} + Qe^{-\mr\omega})\,\mr n$, which follows from \eqref{eq_frame_forSingleCurvLineProof}. By \eqref{eq_frame_forSingleCurvLineProof} and \eqref{eq_sphericalityCondSingle},
\begin{equation}\label{eq_planarityDerivative}
    W_x = \mr\omega_x\, V \quad \text{with} \quad
    V := \big( H e^{\mr\omega} - Q e^{-\mr\omega} \big)\,\mr\eta + \frac{1}{2} \big( \mr\alpha e^{\mr\omega} - \mr\beta e^{-\mr\omega} \big)\,\mr n ,
\end{equation}
and a direct computation gives $W \times V = \mr D\,\mr\tau$. In particular, $W \neq 0$ and
\begin{equation}\label{eq_planarityCross}
    W \times W_x = \mr D\,\mr\omega_x\,\mr\tau .
\end{equation}
If $\mr\omega$ is constant, then $W \neq 0$ is constant by \eqref{eq_planarityDerivative} and $\iinner{\mr f, W}_x = e^{\mr\omega}\iinner{\mr\tau, W} = 0$. Hence $\mr f$ lies in a plane that has~$W$ as normal direction.

Conversely, let $\mr f$ lie in a plane with unit normal~$P$. Differentiating $\iinner{\mr f, P} = \text{const}.$ twice gives $\iinner{\mr\tau, P} = 0$ and $\iinner{\mr\tau_x, P} = 0$. Hence $W = \mr\tau_x \times \mr\tau = \lambda P$ with a real function $\lambda$. Moreover, since $P$ is constant, we obtain $W \times W_x = 0$. Therefore, by \eqref{eq_planarityCross} and $\mr D \neq 0$, we conclude that $\mr\omega_x \equiv 0$. This proves the claim.

\smallskip

\emph{(i)$\Rightarrow$(ii).} Suppose that $\mr f - \mr c$ and $\mr n$ satisfy Definition~\ref{def:genericSphericalCurveWithConstantAngleNormals}. Then $\mr f$ lies on a sphere $S(\mr c, \mr r)$ and we denote the constant signed intersection angle along~$\mr f$ by~$\mr \theta$. By definition, we have $|\iinner{\mr f - \mr c, \mr n}| < \mr r$, that is, $|\cos\mr\theta| < 1$ by~(\ref{eq_angleNS}), and hence $\sin\mr\theta \neq 0$. 

Moreover, we have
\begin{equation*}
    e^{\mr\omega}\mr\tau = \mr f_x = \mr r\big( -\cos\mr\theta\,(He^{\mr\omega} + Qe^{-\mr\omega}) + \sin\mr\theta\,\mr\omega_y \big)\mr\tau.
\end{equation*}
This identity is obtained by differentiating the expression~(\ref{eq_angleNS}) for $\mr f - \mr c$ and using the frame equations~(\ref{eq_frame_forSingleCurvLineProof}). Consequently, this yields (\ref{eq_sphericalityCondSingle}) with the constants~$\mr\alpha$ and $\mr\beta$ as in~(\ref{eq_sphericalityCondSingle2}). 

Furthermore, $\mr D = Q\mr\alpha - H\mr\beta = 2Q( \mr r\sin\mr\theta)^{-1} \neq 0$.
Now we argue by contradiction: assume that $\mr\omega$ is constant. Then, by the claim, the curve $\mr f$ lies in a plane. In particular, $\mr f - \mr c$ lies in a plane and in $S(0,\mr r)$ and therefore its image is a circle. However, this is excluded by property \ref*{S3} of a generic spherical curve with constant-angle normals. Thus $\omega_x(\cdot, y_0) \not\equiv 0$.

\smallskip

\emph{(ii)$\Rightarrow$(i).} We verify the conditions \ref*{S1}--\ref*{S4} of Definition~\ref{def:genericSphericalCurveWithConstantAngleNormals} step by step. To this end, define $c := \mr f - \frac{2Q}{\mr D}\mr\eta - \frac{\mr\beta}{\mr D}\mr n$ and use \eqref{eq_frame_forSingleCurvLineProof} and \eqref{eq_sphericalityCondSingle} to compute that
\begin{equation*}
    c_x = \Big( e^{\mr \omega} - \frac{2 Q}{\mr D}\mr\omega_y + \frac{\mr \beta}{\mr D}(He^{\mr\omega} + Q e^{-\mr\omega}) \Big) \mr \tau
        = \Big( e^{\mr\omega} - \frac{Q\mr\alpha - H\mr\beta}{\mr D}\, e^{\mr\omega} \Big)\mr\tau = 0.
\end{equation*}
Hence $\mr c:= c$ is constant and we obtain $|\mr f - \mr c|^2 = (4Q^2 + \mr\beta^2)\mr D^{-2} =: \mr r^2$. That is, $\mr f - \mr c$ lies on the sphere~$S(0, \mr r)$, so \ref*{S2} holds. Moreover, $\SN = \frac{\mr\beta}{ \mr r\mr D}\mr n + \frac{2Q}{ \mr r\mr D}\mr\eta$ and comparison with \eqref{eq_angleNS} then gives $\sin \mr \theta = \frac{2Q}{\mr r \mr D} \neq 0$ and we conclude that $\iinner{\mr f - \mr c, \mr n}=\frac{\mr \beta}{\mr D}$ is constant and
\begin{equation*}
    |\iinner{\mr f - \mr c, \mr n}|=|\mr r\cos\mr\theta| < \mr r,
\end{equation*}
which yields \ref*{S4}.

Moreover, since $\mr\omega$ is not constant, by the claim the curve $\mr f$ does not lie in a plane, so its image is not a circle and \ref*{S3} follows. Finally, \ref*{S1} is satisfied, since conformal constant mean curvature immersions are real analytic and hence so are $\mr f - \mr c$ and $\mr n$.

\smallskip

Finally, the comparison with \eqref{eq_angleNS} also gives $\cos\mr\theta = \frac{\mr\beta}{\mr r\mr D}$. Together with $\sin\mr\theta = \frac{2Q}{\mr r\mr D}$, this yields $\mr\beta = 2Q\cot\mr\theta$ and $2(\mr r\sin\mr\theta)^{-1} = \frac{\mr D}{Q} = \mr\alpha - 2H\cot\mr\theta$, which are the identities \eqref{eq_sphericalityCondSingle2}.
\end{proof}

To construct constant mean curvature immersions we will work locally on an annular domain (or horizontal strip) containing a curvature line that is a generic spherical curve with constant-angle normals. If one family of curvature lines is spherical, these then extend to complete CMC-H or minimal immersions, as formulated below.

\begin{theorem}[\mbox{\cite[Theorem 2.2]{wente_ennepertype}}]
\label{thm:conformalCurvatureLineCMCImmersion} Let $f: \mathbb{R} \times I \to \mathbb{R}^3$ be a constant mean curvature immersion in conformal curvature line coordinates such that $\omega_x(\cdot, y) \not\equiv 0$ for all $y \in I$. The curvature lines $x \mapsto f(x,y)$, $y \in I$, all lie on spheres or planes if and only if there exist real-valued functions $\alpha, \beta: I \to \mathbb{R}$ that only depend on $y$, such that
    \begin{align}
    \label{eq:sphericality}
        2 \omega_y(x,y) = \alpha(y) e^{\omega(x,y)} + \beta(y) e^{-\omega(x,y)}.
\end{align}
\end{theorem}

\begin{remark}\label{rem_findGenericCurve}
Let $f$ be a constant mean curvature immersion as in Theorem~\ref{thm:conformalCurvatureLineCMCImmersion} that has spherical $x$-curvature lines and is periodic in~$x$. By Lemma~\ref{lem_genericDataNonzero}, a curvature line $y = y_0$ is, up to translation, a generic spherical curve with constant-angle normals if and only if $Q\alpha(y_0) - H\beta(y_0) \neq 0$. Unless all curvature lines in this family are planar, this condition holds for generic~$y_0$. Constant mean curvature immersions foliated by one family of planar curvature lines are characterized by $Q\alpha(y) - H\beta(y) = 0$ for all $y \in I$; see also~\cite{wente_ennepertype}. 
\end{remark}

An immersion is determined up to Euclidean motion by its fundamental forms. Thus, constant mean curvature immersions with one family of spherical curvature lines are characterized by solutions of \eqref{eq:generalSinhGordon} and \eqref{eq:sphericality} with constants $H$ and $Q$, which can be found by the following initial value problem.

\begin{theorem}[\mbox{\cite[Section II]{wente_ennepertype}}]
\label{thm:sphericalCMCWenteMetric}
Let $H \in \mathbb{R}$ and $0 \neq Q \in \mathbb{R}$. Let $\omega$ be a solution of \eqref{eq:generalSinhGordon} and \eqref{eq:sphericality} defined on $\mathbb{R} \times I$, as in Theorem~\ref{thm:conformalCurvatureLineCMCImmersion}. Then there exists a constant $a \in \mathbb{R}$ such that the $y$-dependent functions $\alpha, \beta$ solve the completely integrable Hamiltonian system
\begin{align}
\begin{aligned}
\label{eq:HamiltonianSystem}
    \alpha''(y) &= a \alpha(y) - 2 \alpha(y)^2 \beta(y) - 2 H^2 \beta(y), \\
    \beta''(y) &= a \beta(y) - 2 \alpha(y) \beta(y)^2 - 2 Q^2 \alpha(y),
\end{aligned}
\end{align}
and for each point $(x,y)$ we have 
\begin{align}
\label{eq:ellipticCurve}
    4 \omega_x^2 = -(4 H^2 + \alpha^2)e^{2\omega} - 4 \alpha'e^{\omega} + (6 \alpha \beta - 4a) + 4 \beta' e^{-\omega} - (4 Q^2 + \beta^2)e^{-2\omega},
\end{align}
which defines an elliptic curve with a fixed lattice that is independent of $y$.\footnote{Multiplying \eqref{eq:ellipticCurve} by $e^{2\omega}$ we recognize the structure of an elliptic curve \begin{align*}
       4\left(\frac{\partial}{\partial x}e^\omega\right)^2 = -(4 H^2 + \alpha^2)e^{4\omega} - 4 \alpha'e^{3\omega} + (6 \alpha \beta - 4a)e^{2 \omega} + 4 \beta' e^{\omega} - (4 Q^2 + \beta^2).
\end{align*}
The coefficients are functions of $y$, but, as Wente shows, the conserved quantities of the Hamiltonian system \eqref{eq:HamiltonianSystem} imply that the lattice invariants are independent of $y$.}

Conversely, suppose that real parameters $\mr \alpha, \mr \alpha', \mr \beta, \mr \beta', \omega_0$ and $a$ are chosen such that
\begin{equation}
\label{eq:initialRHSElliptcCurve}
    -(4 H^2 + \mr\alpha^2)e^{2\omega_0} - 4 \mr\alpha'e^{\omega_0} + (6 \mr\alpha \mr\beta - 4a) + 4 \mr\beta' e^{-\omega_0} - (4 Q^2 + \mr\beta^2)e^{-2\omega_0} > 0.
\end{equation}
Define the initial conditions $\omega(x_0, y_0) = \omega_0$, $\alpha(y_0)=\mr \alpha$, $\alpha'(y_0)=\mr \alpha'$, $\beta(y_0)=\mr \beta$, $\beta'(y_0)=\mr \beta'$, and choose $\omega_x(x_0, y_0)$ as half the positive square root of the left-hand side of~\eqref{eq:initialRHSElliptcCurve}. Then, on some domain $\mathbb{R} \times I$ with $y_0 \in I$, the unique function $\omega$ that solves \eqref{eq:generalSinhGordon} and \eqref{eq:sphericality} is constructed by: i) using \eqref{eq:ellipticCurve} to find $\omega(x, y_0)$ for each $x$; ii)~solving~\eqref{eq:HamiltonianSystem} for the functions $\alpha$ and $\beta$; and then iii) using \eqref{eq:sphericality} to solve for $\omega(x,y)$ for all $(x,y) \in \mathbb{R} \times I$.
\end{theorem}

The geometric condition that one family of curvature lines must be spherical has important global consequences. For CMC-H immersions, completeness follows from the work of Pinkall and Sterling. We discuss completeness for the minimal case in Section~\ref{sec:minimal}.

\begin{theorem}[\mbox{\cite{PinkallSterling1989, PinkallSterling1993}}]
\label{thm:completeCMCPinkallSterling}
Every nonzero constant mean curvature immersion with one family of spherical curvature lines extends to an immersion that is complete and cylindrically bounded.
\end{theorem}
\begin{proof}
By~\cite[Theorem 6.3]{PinkallSterling1989}, every solution $\omega$ of the Gauss equation~\eqref{eq:generalSinhGordon} with $H \neq 0$ that is of finite type is complete on $\mathbb{R}^2$ and corresponds to a nonzero constant mean curvature immersion that is complete and cylindrically bounded.

Locally, we can differentiate the sphericality condition \eqref{eq:sphericality} $2 \omega_y = \alpha e^\omega + \beta e^{-\omega}$ with respect to~$x$ to get
\begin{align*}
    2 \omega_{xy} = \omega_x (\alpha e^\omega - \beta e^{-\omega}).
\end{align*}
Differentiating again with respect to~$x$ we find 
\begin{align*}
    2 \omega_{xyx} = \omega_{xx} (\alpha e^\omega - \beta e^{-\omega}) + 2 \omega_y \omega_x^2.
\end{align*}
Thus, we conclude that, locally, $\omega$ satisfies
\begin{align}
\label{eq:higherOrderSphericality}
        \omega_{xyx} \omega_x = \omega_{xx} \omega_{xy} + \omega_y \omega_x^3.
\end{align}
Using \eqref{eq:higherOrderSphericality} for $\omega$, Pinkall and Sterling show in~\cite[Proposition 3.1]{PinkallSterling1993} that nonzero constant mean curvature immersions with one family of spherical curvature lines have $\omega$ that is of finite type. By the first paragraph, we conclude that every nonzero constant mean curvature immersion with one family of spherical curvature lines extends to an immersion that is complete.
\end{proof}

%
%
\subsection{\Mpair s, Bj\"orling data, and spherical curvature lines}
By solving Bj\"orling problems, we study when both immersions of a \Mpair{} are foliated by spherical $x$-curvature lines.

We encode the Bj\"orling data by an $\mathrm{SU}(2)$ conformal frame, which allows us to prescribe and compare geometric properties of the resulting immersions. Conformal frames were used to solve the CMC-H Bj\"orling problem, and we mostly follow the conventions from Sections 2.1 and 3 of~\cite{BranderDorfmeister2010}, except that our metric is $e^{2\omega} (dx^2 + dy^2)$. To each conformal immersion $f: M \to \mathbb{R}^3$ with $\iinner{df, df} = e^{2\omega}(dx^2 + dy^2)$ and unit normal field $n := e^{- 2\omega} f_x \times f_y$ there is a \emph{conformal frame} $\mathcal{F}$ with values in $\mathrm{SU}(2)$, defined on the universal cover of~$M$ and unique up to sign, determined by
    \begin{align}
    \label{eq:conformalFrameToImmersionFrame}
        \mathcal{F}(x,y) \mathbf{e}_1 \mathcal{F}(x,y)^{-1} = e^{-\omega(x,y)} f_x(x,y) \quad \text{and} \quad 
        \mathcal{F}(x,y) \mathbf{e}_3 \mathcal{F}(x,y)^{-1} = n(x,y),
    \end{align}
and then $f_y = n \times f_x = e^{\omega} \left( \mathcal{F} \mathbf{e}_2 \mathcal{F}^{-1} \right)$.
Here, we identify Euclidean $\mathbb{R}^3$ with the Lie algebra $\mathfrak{su}(2)$ with basis elements
\begin{align*}
    \mathbf{e}_1 = 
    \begin{pmatrix}
        0 & -i \\
        -i & 0 \\
    \end{pmatrix}, \quad 
    \mathbf{e}_2 = 
    \begin{pmatrix}
        0 & 1 \\
        -1 & 0 \\
    \end{pmatrix}, \quad 
    \mathbf{e}_3 = 
    \begin{pmatrix}
        i & 0 \\
        0 & -i \\
    \end{pmatrix},
\end{align*}
so that we have $\mathbf{e}_1^2 = \mathbf{e}_2^2 = \mathbf{e}_3^2 = -\mathbf{I}$, $\mathbf{e}_1 \mathbf{e}_2 = \mathbf{e}_3$, $\mathbf{e}_2 \mathbf{e}_3 = \mathbf{e}_1$ and $\mathbf{e}_3 \mathbf{e}_1 = \mathbf{e}_2$.
The logarithmic derivative of the conformal frame with respect to $x$ satisfies 
\begin{align}
\label{eq:conformalFrameLogarithmicDerivative}
    \mathcal{F}^{-1} \mathcal{F}_x &= -\frac{1}{2} \omega_y \mathbf{e}_3 -\frac{1}{2} (H e^{\omega} + \Ree Q e^{-\omega}) \mathbf{e}_2 - \frac{1}{2} \Imm Q e^{-\omega} \mathbf{e}_1,
\end{align}
where $H$ is the (not necessarily constant) mean curvature function and $Q = \frac12 \langle f_{xx} - f_{yy}, n \rangle - i \langle f_{xy}, n \rangle$ is the (not necessarily real or constant) Hopf function. Conversely, conformal immersions arise from conformal frames; see, for example,~\cite{Bobenko1994}.

Let $f$ be a constant mean curvature immersion foliated by spherical $x$-curvature lines as in Theorem~\ref{thm:conformalCurvatureLineCMCImmersion} such that, for some fixed $y=y_0$, the curvature line $\mr f=f(\cdot, y_0)$ with normal $\mr n = n(\cdot, y_0)$ forms a generic spherical curve with constant-angle normals. Then, by~(\ref{eq:conformalFrameLogarithmicDerivative}) and the sphericality condition~(\ref{eq_sphericalityCondSingle}) at $y=y_0$, its conformal frame $\mr{\mathcal{F}}:=\mathcal{F}(\cdot, y_0)$ satisfies
\begin{align}
\mr{\mathcal{F}}^{-1} \mr{\mathcal{F}}_x &= -\frac{1}{2} (\frac{\mr\alpha}{2} e^{\mr\omega} + \frac{\mr\beta}{2}e^{-\mr\omega}) \mathbf{e}_3 -\frac{1}{2} (H e^{\mr\omega} + Q e^{-\mr\omega}) \mathbf{e}_2
\label{eq:frameLogDSphericalRealQConstantH}
\end{align}
with $\mr \omega := \omega(\cdot, y_0)$, $\mr \alpha := \alpha(y_0)$ and $\mr \beta := \beta(y_0)$. Thus, the frame $\mr{\mathcal{F}}$ is determined, up to a rotation of $\mathbb{R}^3$, by the single-variable function $\mr\omega: \mathbb{R} \to \mathbb{R}$ and the real constants $H, Q, \mr\alpha, \mr\beta$. Moreover, by Theorem~\ref{thm:sphericalCMCWenteMetric}, $\mr\omega$ satisfies the elliptic curve equation~\eqref{eq:ellipticCurve} with these constants together with $\mr\alpha' := \alpha'(y_0)$, $\mr\beta' := \beta'(y_0)$ and $a$. 

Conversely, consider a frame $\mr{\mathcal{F}}$ of the form~\eqref{eq:frameLogDSphericalRealQConstantH} with real constants $Q \neq 0$, $H$, $\mr\alpha$, $\mr\beta$, whose nonconstant function~$\mr\omega$ satisfies the elliptic curve equation~(\ref{eq:ellipticCurve}) with these constants and some further real constants $\mr\alpha'$, $\mr\beta'$ and $a$. Its Bj\"orling data (the curve with tangent $e^{\mr\omega} \mr{\mathcal{F}} \mathbf{e}_1 \mr{\mathcal{F}}^{-1}$, the normal $\mr{\mathcal{F}} \mathbf{e}_3 \mr{\mathcal{F}}^{-1}$ and the mean curvature $H$) determine a unique constant mean curvature immersion. By the converse part of Theorem~\ref{thm:sphericalCMCWenteMetric}, this immersion coincides, up to a Euclidean motion, with the one obtained from Wente's construction, whose conformal frame along $y=y_0$ satisfies the same equation~(\ref{eq:frameLogDSphericalRealQConstantH}),  and is therefore foliated by spherical $x$-curvature lines. This observation will be key to the next Lemma~\ref{lem:sphericalFoliationPreservationRotation}.

To generate \Mpair s, we apply this observation to a second initial frame $\mr{\mathcal{G}}$ that shares the same immersed curve $\mr g = \mr f$, but whose normal field $\mr n_{\mathcal{G}}$ is rotated by a constant angle with respect to the original normal field~$\mr n$. 
Our main technical tool, Lemma~\ref{lem:sphericalFoliationPreservationRotation}, shows that the immersion obtained from such rotated Bj\"orling data is again foliated by spherical $x$-curvature lines, and computes the data of the new immersion. The reason is that the rotated frame is again of the form~(\ref{eq:frameLogDSphericalRealQConstantH}), with the same function~$\mr \omega$ and with new constants so that $\mr\omega$ still satisfies~\eqref{eq:ellipticCurve}.

\begin{lemma}\label{lem:sphericalFoliationPreservationRotation} Let $f:\Sone \times I \to \mathbb{R}^3$ be a conformal constant mean curvature immersion with spherical $x$-curvature lines as in Theorem~\ref{thm:conformalCurvatureLineCMCImmersion}. Suppose that, for some $y_0 \in I$, the curvature line~$\mr f=f(\cdot,y_0)$ with normal~$\mr n=n(\cdot, y_0)$ forms a generic spherical curve with constant-angle normals and denote by $\mr \alpha, \mr \beta, \mr \alpha', \mr \beta'$ and~$a$ the parameters in the elliptic curve equation~(\ref{eq:ellipticCurve}) along $y=y_0$.
Let $\mr{\mathcal{F}}=\mathcal{F}(\cdot, y_0)$ be the conformal frame along $y=y_0$ satisfying~\eqref{eq:frameLogDSphericalRealQConstantH}. 

For $\varphi \in \mathbb{R}$, define $\mr{\mathcal{G}}:= \mr{\mathcal{F}} R$ with
\begin{equation}\label{eq_rotation}
    R = \cos \frac{\varphi}{2} \, \mathbf{I} + \sin \frac{\varphi}{2} \, \mathbf{e}_1 \in \mathrm{SU}(2).
\end{equation}
Then:
\begin{enumerate}[ref=\thetheorem\,\textit{(\roman*)}]
\item \label{thm:lem:sphericalFoliationPreservationRotation:item:1} The logarithmic derivative of $\mr{\mathcal{G}}$ is given by
\begin{align}
\label{eq:frameLogDAfterRotation}
\mr{\mathcal{G}}^{-1} \mr{\mathcal{G}}_x &= -\frac{1}{2} (\frac{\mr\alpha_{\mathcal{G}}}{2} e^{\mr\omega} + \frac{\mr\beta_{\mathcal{G}}}{2}e^{-\mr\omega}) \mathbf{e}_3 -\frac{1}{2} (H_{\mathcal{G}} e^{\mr\omega} + Q_{\mathcal{G}} e^{-\mr\omega}) \mathbf{e}_2
\end{align}
with the same single-variable function $\mr \omega$ and the constants given by
\begin{equation}
\begin{aligned}
H_{\mathcal{G}} &= H \cos \varphi + \frac{\mr\alpha}{2} \sin \varphi, &
Q_{\mathcal{G}} &= Q \cos \varphi + \frac{\mr\beta}{2} \sin \varphi,  \\
\mr\alpha_{\mathcal{G}} &= \mr\alpha \cos \varphi - 2 H \sin \varphi, &
\mr\beta_{\mathcal{G}} &= \mr\beta \cos \varphi - 2 Q \sin \varphi.
\label{eq:constantsForFrameLogDAfterRotation}
\end{aligned}
\end{equation}

\item\label{thm:lem:sphericalFoliationPreservationRotation:item:2} The rotated normal field~$\mr n_{\mathcal{G}}:= \mr{\mathcal{G}} \mathbf{e}_3 \mr{\mathcal{G}}^{-1}$ satisfies
\begin{equation}\label{eq_relationNormalsPsiLemma}
(\mr n_{\mathcal{G}}
    + H_{\mathcal{G}} \mr f) = \frac{Q_{\mathcal{G}}}{Q} (\mr n + H \mr f).
\end{equation}

\item\label{thm:lem:sphericalFoliationPreservationRotation:item:3} The solution~$g$ of the Bj\"orling problem with spherical curvature line $\mr g :=\mr f$, unit normal field $\mr n_{\mathcal{G}}$, and constant mean curvature $H_{\mathcal{G}}$ has real constant Hopf function 
$Q_{\mathcal{G}}$
and its conformal factor $\omega_{\mathcal{G}}$ satisfies $\omega_{\mathcal{G}} (\cdot, y_0) = \mr \omega$.
\item\label{thm:lem:sphericalFoliationPreservationRotation:item:4} If $Q_{\mathcal{G}} \neq 0$, the immersion~$g$ is foliated by spherical $x$-curvature lines and the conformal factor~$\omega_{\mathcal{G}}$ satisfies the elliptic curve equation~(\ref{eq:ellipticCurve}) along $y=y_0$ with the parameters in~(\ref{eq:constantsForFrameLogDAfterRotation}),
\begin{equation}\label{eq_choiceOtherCoeff}
  \mr\alpha'_{\mathcal{G}} := \mr\alpha', \quad \mr\beta'_{\mathcal{G}} :=  \mr\beta' \quad \text{and} \quad  4a_{\mathcal{G}} := 4a - 6(\mr\alpha \mr\beta - \mr\alpha_{\mathcal{G}} \mr\beta_{\mathcal{G}}).  
\end{equation}
\end{enumerate}
\end{lemma}
\begin{proof}
\emph{(i)} If $\mr{\mathcal{G}} = \mr{\mathcal{F}} R$ we show that $\mr{\mathcal{G}}^{-1} \mr{\mathcal{G}}_x = \mr{\mathcal{F}}^{-1} \mr{\mathcal{F}}_x R^2$. Indeed, note that $\mr{\mathcal{F}}^{-1} \mr{\mathcal{F}}_x$ is in the span of $\mathbf{e}_2$ and $\mathbf{e}_3$ because we assume that $H, Q$ are both real constants and so $R^{-1} \mr{\mathcal{F}}^{-1} \mr{\mathcal{F}}_x = \mr{\mathcal{F}}^{-1} \mr{\mathcal{F}}_x R$. So, we compute that $\mr{\mathcal{G}}^{-1} \mr{\mathcal{G}}_x$ satisfies~\eqref{eq:frameLogDAfterRotation} with the same single-variable function $\mr \omega$ but constants given by \eqref{eq:constantsForFrameLogDAfterRotation}.
\\\\\emph{(ii)} 
Note that
\begin{equation*}
\mr{\mathcal{G}} \mathbf{e}_1 \mr{\mathcal{G}}^{-1} = \mr{\mathcal{F}} R \mathbf{e}_1 R^{-1} \mr{\mathcal{F}}^{-1} = \mr{\mathcal{F}} \mathbf{e}_1 \mr{\mathcal{F}}^{-1} = e^{-\mr \omega}\mr f_x =: \mr \tau,
\end{equation*}
and, because of $R\mathbf{e}_3 R^{-1} = \cos\varphi\,\mathbf{e}_3 - \sin\varphi\,\mathbf{e}_2$ and
$\mr{\mathcal{F}} \mathbf{e}_2\mr{\mathcal{F}}^{-1} = e^{-\mr\omega}\mr f_y = \mr n \times \mr\tau$, we have
\begin{equation*}
    \mr n_{\mathcal{G}} = \mr{\mathcal{G}} \mathbf{e}_3 \mr{\mathcal{G}}^{-1} = \cos \varphi \, \mr{n} + \sin \varphi \, (\mr \tau \times \mr n).
\end{equation*}
Hence, the unit normal field $\mr n_{\mathcal{G}}$ is obtained from $\mr n$ by rotation about $\mr\tau$ by the angle~$\varphi$.

Since $\mr f$ and $\mr n$ form a generic spherical curve with constant-angle normals, $\mr f$ lies on a sphere~$S(0, \mr r)$ and, by Lemma~\ref{lem_genericDataNonzero}, its signed intersection angle $\mr\theta$ satisfies $\sin \mr\theta \neq0$. Moreover, due to~(\ref{eq_sphericalityCondSingle2}), the new quantities $H_{\mathcal{G}}$ and $Q_{\mathcal{G}}$ given by~(\ref{eq:constantsForFrameLogDAfterRotation}) satisfy 
\begin{equation}\label{eq_formulaNewQ}
    H_{\mathcal{G}} \mr r \sin \mr \theta = H \mr r \sin(\mr \theta + \varphi) + \sin \varphi \quad \text{and} \quad Q_{\mathcal{G}} \sin \mr\theta = Q \sin (\mr \theta + \varphi).
\end{equation}
By using the identity~(\ref{eq_angleNS}), which gives $\mr f = \mr r \cos \mr \theta\,\mr n - \mr r \sin \mr \theta(\mr \tau \times \mr n)$, we therefore compute
\begin{equation*}
\begin{aligned}
    \mr n_{\mathcal{G}} + H_{\mathcal{G}} \mr f &= (\cos \varphi + H_{\mathcal{G}} \mr r \cos \mr \theta) \mr n + (\sin \varphi - H_{\mathcal{G}} \mr r \sin \mr \theta) (\mr \tau \times \mr n) \\
        &= \frac{\sin (\mr\theta + \varphi)}{\sin \mr \theta} \Big( (1 + H \mr r\cos\mr\theta)\mr n - H \mr r \sin \mr\theta (\mr \tau \times \mr n) \Big) = \frac{Q_{\mathcal{G}}}{Q}  (\mr n + H \mr f).     
\end{aligned}
\end{equation*}
\\[6pt] \emph{(iii)} The Bj\"orling data are the curve $\mr g = \mr f$, the unit normal field $\mr n_{\mathcal{G}}$, and the constant mean curvature~$H_{\mathcal{G}}$. The unique solution~$g$ of the Bj\"orling problem is then given by Theorem~\ref{thm:bjoerlingProblem}. 
Since the holomorphic Hopf function $Q_{\mathcal{G}}$ is constant along $\mr{g}$, it is constant everywhere, and so $g$ is parametrized by conformal, curvature line coordinates.

The Hopf function of~$g$ must therefore be the real constant $Q_{\mathcal{G}}$ everywhere because it is holomorphic and equal to this real constant along the rotated curve of Bj\"orling data \eqref{eq:frameLogDAfterRotation}. This shows that the Bj\"orling solution~$g$ is parametrized by conformal curvature line coordinates with $\omega_{\mathcal{G}} (\cdot, y_0) = \mr \omega$.
\\[6pt] \emph{(iv)} It remains to show that $g$ is foliated by spherical $x$-curvature lines. Since $f$ has spherical curvature lines, along $y=y_0$, the conformal factor~$\mr \omega$ satisfies the elliptic curve equation~\eqref{eq:ellipticCurve} with its unique coefficients determined by $H, Q$ and the real parameters~$\mr\alpha, \mr\beta, \mr\alpha', \mr\beta'$ and $a$. The key insight is that \eqref{eq:ellipticCurve} can also hold with different values for the mean curvature, the real Hopf function and the parameters, as long as the coefficients remain the same. This is the case here: using \eqref{eq:constantsForFrameLogDAfterRotation}, one directly computes
\begin{equation*}
    \mr\alpha_{\mathcal{G}}^2 + 4H_{\mathcal{G}}^2 = \mr\alpha^2 + 4H^2, \quad
 \mr\beta_{\mathcal{G}}^2 + 4Q_{\mathcal{G}}^2 = \mr\beta^2 + 4Q^2
\end{equation*}
and \eqref{eq_choiceOtherCoeff} gives $6\mr\alpha_{\mathcal{G}}\mr\beta_{\mathcal{G}} - 4a_{\mathcal{G}} = 6\mr\alpha\mr\beta - 4a$. Hence $\mr\omega$ also satisfies~\eqref{eq:ellipticCurve} with $H_{\mathcal{G}}, Q_{\mathcal{G}}$ and the parameters $\mr\alpha_{\mathcal{G}}, \mr\beta_{\mathcal{G}}, \mr\alpha'_{\mathcal{G}}, \mr\beta'_{\mathcal{G}}, a_{\mathcal{G}}$.

Since $Q_{\mathcal{G}} \neq 0$, the converse part of Theorem~\ref{thm:sphericalCMCWenteMetric}, with $x_0$ chosen such that $\mr\omega_x(x_0) > 0$, yields an immersion with mean curvature~$H_{\mathcal{G}}$, Hopf function~$Q_{\mathcal{G}}$ and spherical $x$-curvature lines. Along $y = y_0$, its conformal factor is~$\mr\omega$ and its conformal frame satisfies~\eqref{eq:frameLogDAfterRotation}. Therefore it has the same Bj\"orling data as~$g$ up to a Euclidean motion, and the two immersions coincide by Theorem~\ref{thm:bjoerlingProblem}. In particular, $g$ is foliated by spherical $x$-curvature lines and $\omega_{\mathcal{G}}$ satisfies the elliptic curve equation with the stated parameters.
\end{proof}

We now prove that the \Mpair{} construction transfers the property of being foliated by spherical $x$-curvature lines from the minimal immersion to the CMC-H immersion and vice versa. By Theorem~\ref{thm:completeCMCPinkallSterling} the resulting CMC-H immersion is then complete.

\begin{lemma}\label{lem:completeCMCFromCompleteMinimal}
Let $f\smin:\Sone \times I \to \mathbb{R}^3$ be a minimal immersion with spherical $x$-curvature lines such that, for fixed $y=y_0$, the curve~$\mr f\smin:= f\smin(\cdot,y_0)$ and $\mr n\smin:= n\smin(\cdot,y_0)$ form a generic spherical curve with constant-angle normals and signed intersection angle~$\mr\theta\smin$. Let $\varphi \in \mathbb{R}$ with $\sin \varphi \neq 0$ be such that
\begin{equation}
\mu := \frac{\sin (\varphi + \mr\theta\smin)}{\sin\mr\theta\smin}  \in \mathbb{R}\setminus \{ 0 \}
\end{equation}
and let $f\scmc$ denote the immersion generated by Lemma~\ref{lem:sphericalFoliationPreservationRotation} with rotation angle~$\varphi$. Then $(f\smin, f\scmc)$ is a \Mpair{} with ratio $\mu$ for which $f\scmc$ extends to a complete CMC-H cylinder foliated by spherical $x$-curvature lines.

Conversely, every \Mpair{} $(f\smin, f\scmc)$ whose minimal immersion $f\smin$ has spherical $x$-curvature lines as in Theorem~\ref{thm:conformalCurvatureLineCMCImmersion} arises in this way.
\end{lemma}

\begin{proof}
Since $\mr f\smin$ and $\mr n\smin$ form a generic spherical curve with constant-angle normals, Lemma~\ref{lem_genericDataNonzero} gives $\sin \mr \theta\smin \neq 0$. Moreover, $\mr D\smin = Q\smin \mr\alpha\smin \neq 0$, hence $\mr\alpha\smin \neq 0$. 

We apply Lemma~\ref{lem:sphericalFoliationPreservationRotation} to $f\smin$ with rotation angle~$\varphi$ and denote the resulting immersion by~$f\scmc$. By~(\ref{eq:constantsForFrameLogDAfterRotation}) and (\ref{eq_formulaNewQ}), its mean curvature~$H\scmc$ and its Hopf function~$Q\scmc$ are given by
\begin{equation*}
    H\scmc = \frac{1}{2}\mr\alpha\smin \sin\varphi \neq 0 \quad \text{and} \quad Q\scmc = \mu Q\smin \neq 0.
\end{equation*}
Along the common curvature line $\mr f = \mr f\smin = \mr f\scmc$, the identity~\eqref{eq_relationNormalsPsiLemma} reads
\begin{equation*}
    \mr n\scmc + H\scmc \mr f= \mu \mr n\smin,
\end{equation*}
and, in particular, $|\mu \mr n\smin - H\scmc \mr f\smin| = 1$. Hence $f\smin$ and $f\scmc$ are the solutions of the Bj\"orling problems~(\ref{eq:initialDataMin}) and (\ref{eq:initialData}) for the generic spherical curve~$\mr f$ with constant-angle normals $\mr n\smin$. Therefore, Lemma~\ref{lem:momentPairBjoerlingDataCharacterization} shows that $(f\smin, f\scmc)$ is a \Mpair{} with ratio~$\mu$.

Moreover, since $Q\scmc \neq 0$, by Lemma~\ref{thm:lem:sphericalFoliationPreservationRotation:item:4} and Theorem~\ref{thm:completeCMCPinkallSterling}, $f\scmc$ extends to a complete CMC-H cylinder having spherical $x$-curvature lines; by real analyticity, the extension remains periodic in~$x$.

\medskip

Conversely, let $(f\smin, f\scmc)$ be a \Mpair{} with ratio $\mu$ and common curve~$y = y_0$ on $S(0, \mr r)$ and let $H\scmc \neq 0$ be the mean curvature of $f\scmc$. Since $\iinner{\mr f, \mr n\smin} = \mr r \cos\mr\theta\smin$ by~\eqref{eq_angleNS}, taking the norm of~(\ref{eq:momentPairNormalFields}) gives
\begin{equation*}
    1 = |\mu \mr n\smin - H\scmc \mr f|^2 = (\mu - H\scmc \mr r \cos\mr\theta\smin)^2 + (H\scmc \mr r \sin\mr\theta\smin)^2 .
\end{equation*}
Hence there is an angle $\varphi$ with
\begin{equation*}
    \cos\varphi = \mu - H\scmc \mr r \cos\mr\theta\smin \quad \text{and} \quad \sin\varphi = H\scmc \mr r \sin\mr\theta\smin \neq 0 .
\end{equation*}
Since $\mr\alpha\smin = 2 (\mr r \sin\mr\theta\smin)^{-1}$ by~(\ref{eq_sphericalityCondSingle2}), this angle satisfies
\begin{equation*}
    \frac{1}{2}\mr\alpha\smin \sin\varphi = H\scmc \quad   \text{and} \quad \frac{\sin (\varphi + \mr\theta\smin)}{\sin\mr\theta\smin} = \cos\varphi + \cot \mr\theta\smin \sin\varphi =\mu.
\end{equation*}
Therefore, by the first part of the proof, the immersion constructed by Lemma~\ref{lem:sphericalFoliationPreservationRotation} with rotation angle~$\varphi$ as above has mean curvature~$H\scmc$ and unit normal $\mu \mr n\smin - H\scmc \mr f = \mr n\scmc$ along $\mr f$. Thus, it solves the same Bj\"orling problem as $f\scmc$ and the two immersions coincide.
\end{proof}

For later reference, we collect the data of a \Mpair{} with spherical $x$-curvature lines as constructed above.

\begin{corollary}\label{cor_table_dataPair} Each \Mpair{} $(f\smin, f\scmc)$ with ratio~$\mu$ and common curvature line $y=y_0$ as constructed in Lemma~\ref{lem:completeCMCFromCompleteMinimal} has the following data.
\begin{align*}
     \renewcommand{\arraystretch}{1.3}
   \setlength{\arraycolsep}{5pt}
    \begin{array}{c|c|c|c|c|c}
                 & Q & H & \alpha(y_0) & \beta(y_0) & a \\
    \hline
    f\smin        & Q\smin
                  & 0
                  & \mr\alpha\smin
                  & \mr\beta\smin
                  & a\smin \\
    f\scmc        & \mu Q\smin
                  & \frac{1}{2}\mr\alpha\smin\sin\varphi
                  & \mr\alpha\smin\cos\varphi
                  & \mr\beta\smin\cos\varphi - 2Q\smin\sin\varphi
                  & a\smin - 3\mu Q\smin\mr\alpha\smin\sin\varphi
    \end{array}
\end{align*}
\end{corollary}

\bigskip

\noindent We summarize this subsection by proving the first part of Theorem~\ref{thm:reduceToMinimal}.
\begin{proof}[Proof of Theorem~\ref{thm:reduceToMinimal:item:CMCComplete}] Let $(f\smin, f\scmc)$ be a \Mpair{} and assume that $f\smin$ has spherical $x$-curvature lines and vanishing force.

By the converse part of Lemma~\ref{lem:completeCMCFromCompleteMinimal}, the \Mpair{} arises from the construction of that lemma, and hence $f\scmc$ extends to a complete CMC-H cylinder. Moreover, by the key property of \Mpair{}s (see Lemma~\ref{lem:momentPairProperties}), the CMC-H cylinder has vanishing force and torque, since the force of the minimal immersion~$f\smin$ vanishes.
\end{proof}

\noindent We now turn our attention to proving Theorem~\ref{thm:reduceToMinimal:item:CMCPiAssociate}.
%
%
\subsection{Controlling the geometry of the $\pi$-associate}\label{subsec_GeometryPiAssociate}
\begin{figure}
    \centering
    \includegraphics[width=0.32\textwidth]{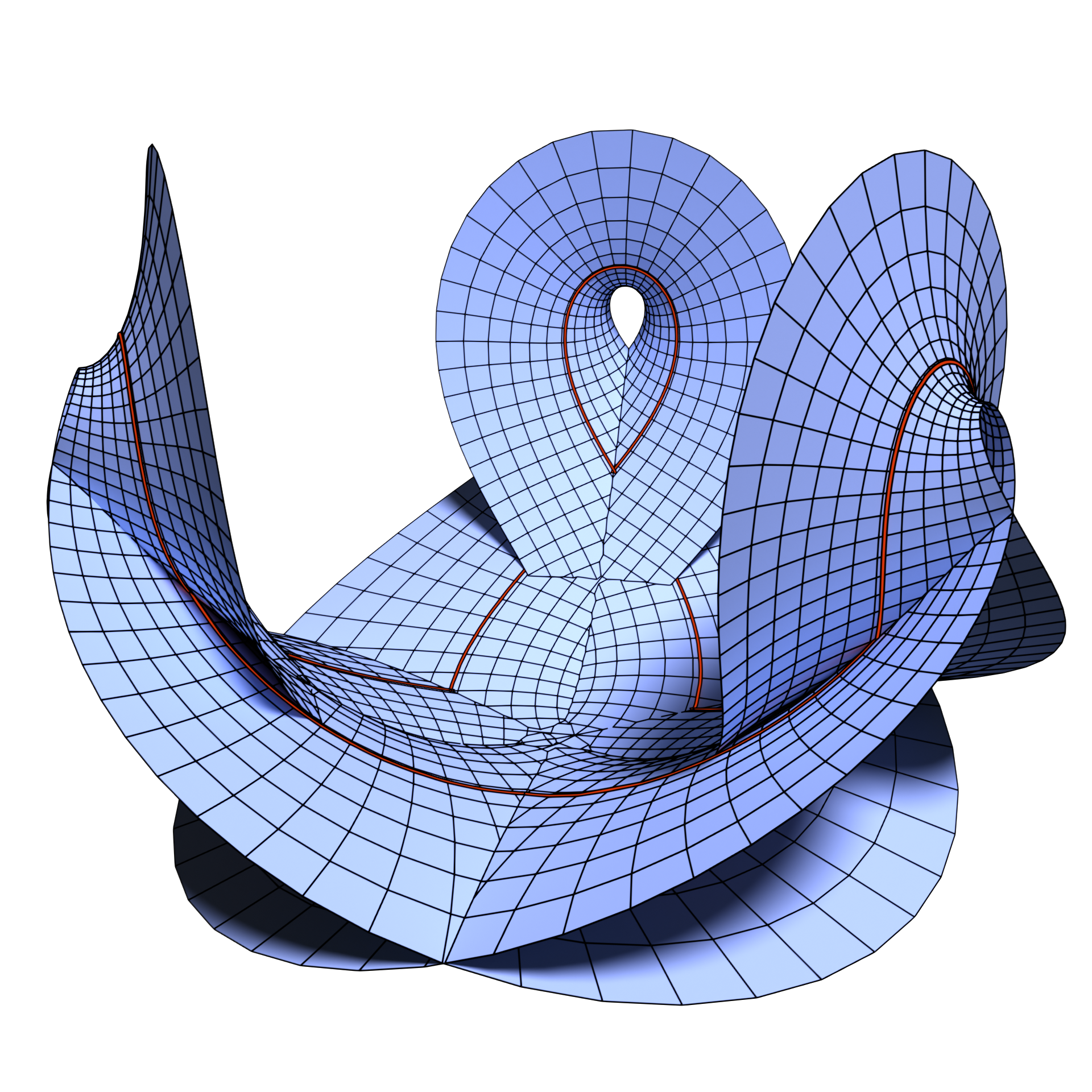}\hfill
     \includegraphics[width=0.32\textwidth]{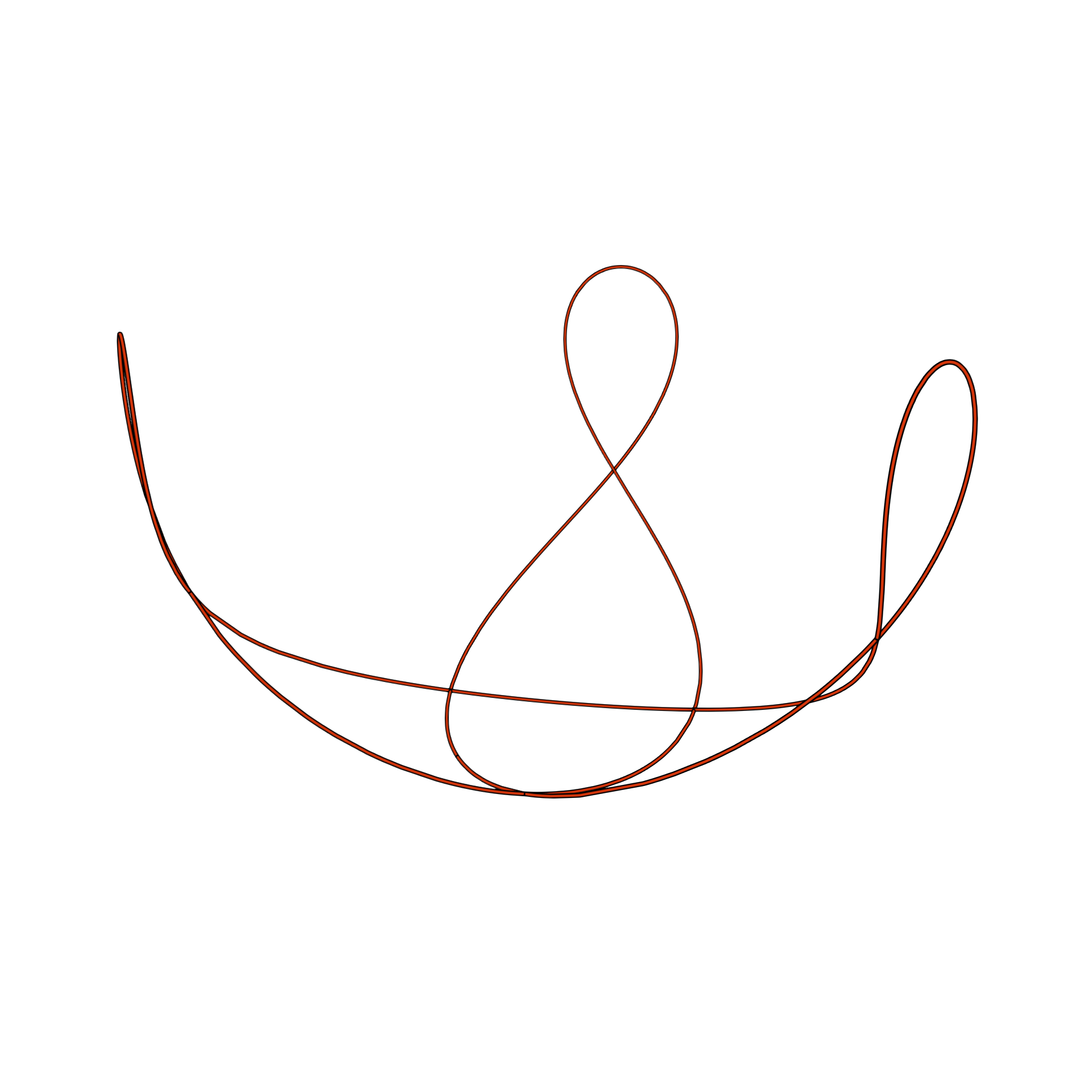}\hfill
    \includegraphics[width=0.32\textwidth]{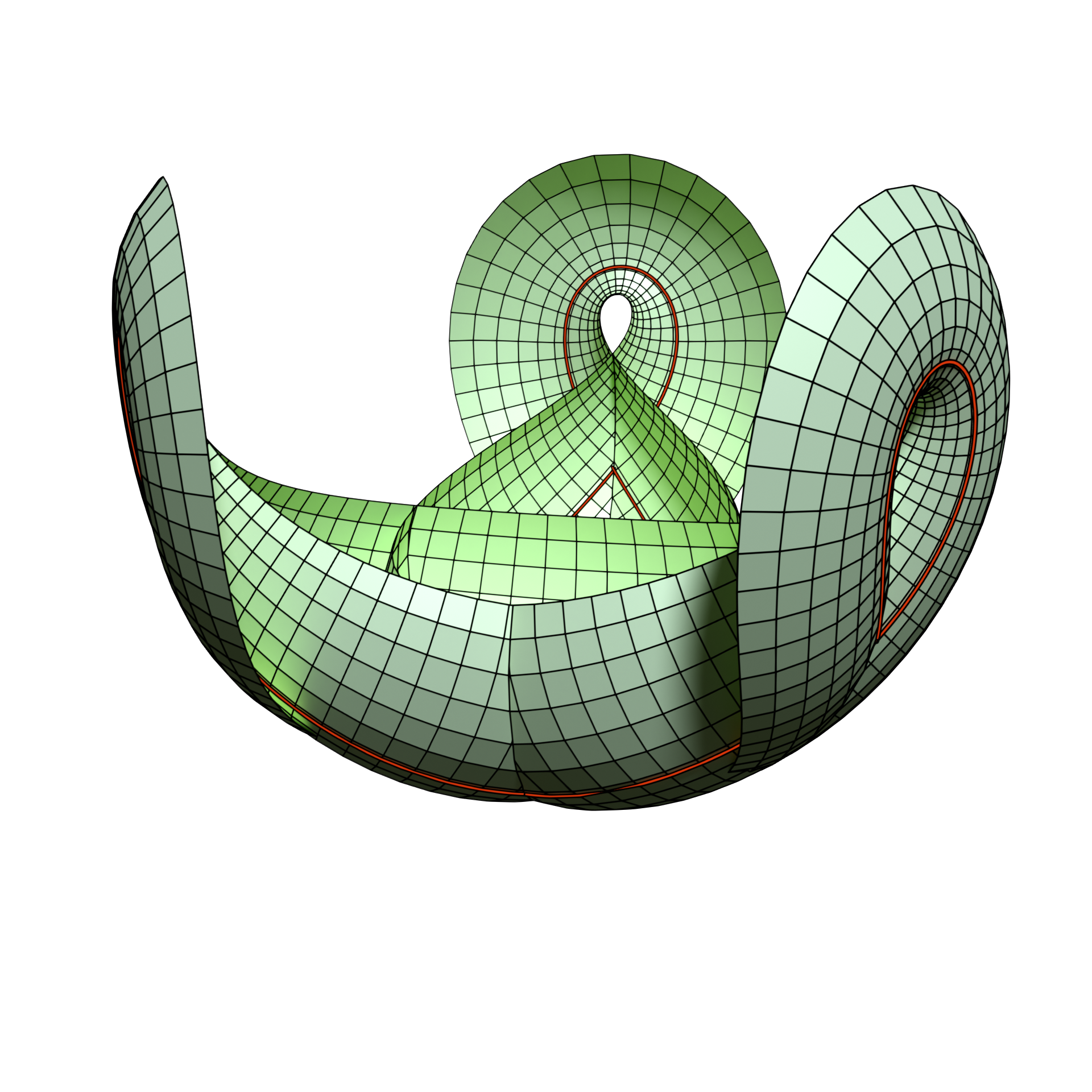}\hfill

    \includegraphics[trim={0cm 3cm 0cm 5cm}, clip,width=0.32\textwidth]{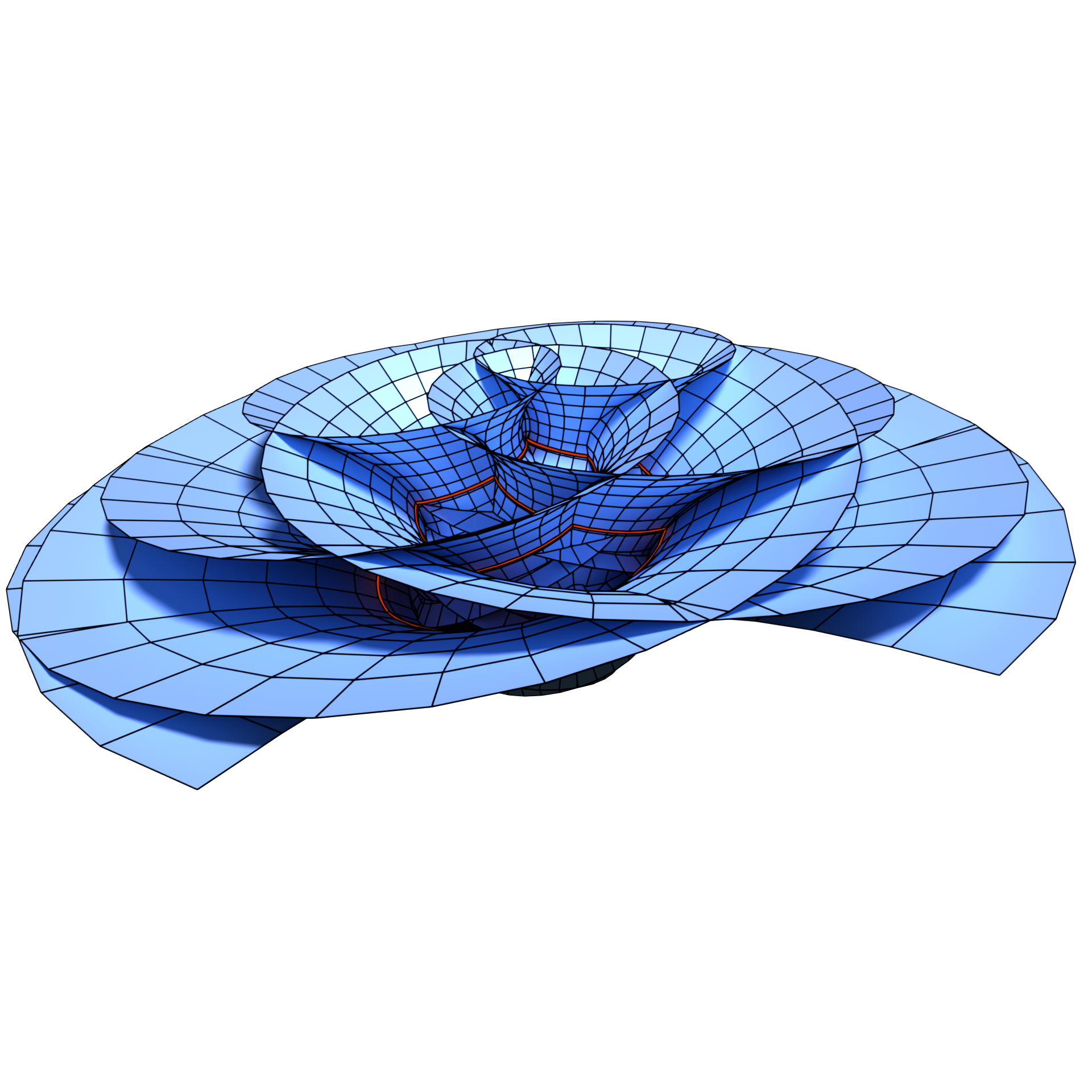}\hfill
     \includegraphics[trim={0cm 3cm 0cm 5cm}, clip,width=0.32\textwidth]{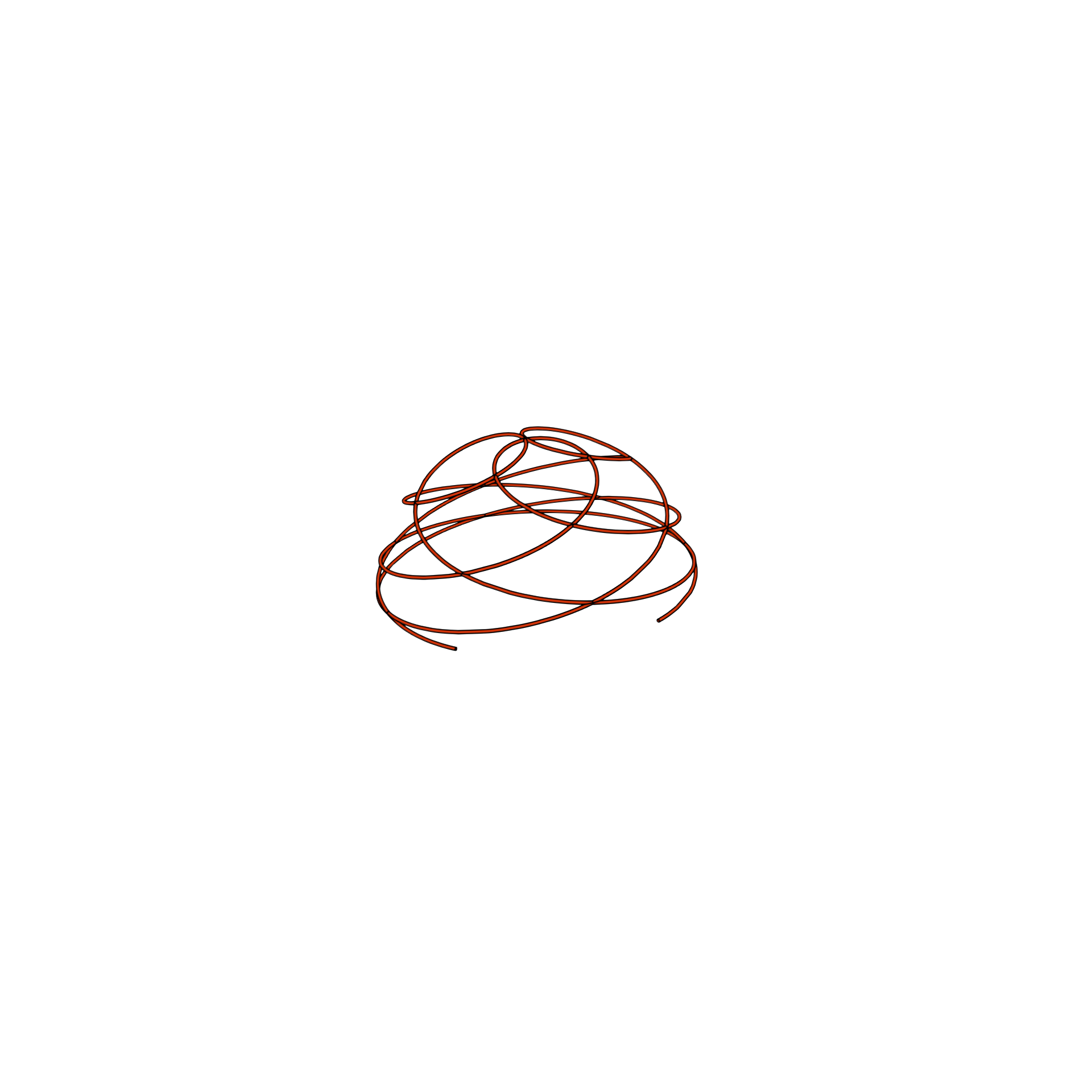}\hfill
    \includegraphics[trim={0cm 3cm 0cm 5cm}, clip,width=0.32\textwidth]{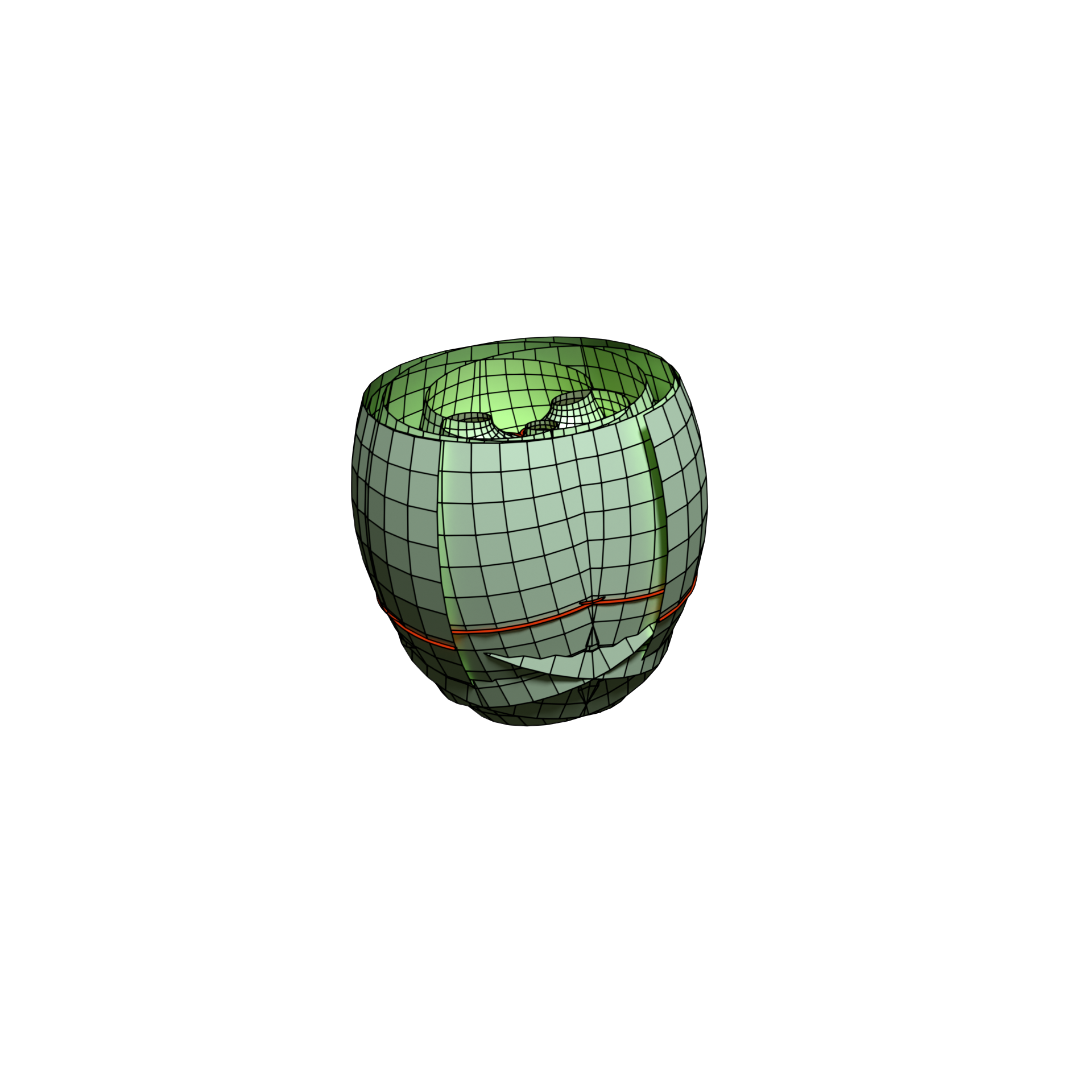}\hfill
  
    \caption{\emph{Top.} A \Mpair{} with its common closed spherical curvature line (orange). \emph{Bottom.} The $\pi$-associate of the CMC-H immersion (right, green) defined on the universal cover. This does not descend to an annulus on the same domain, but one can still construct a minimal immersion (left, blue) that coincides along a spherical curvature line (orange) and its normals satisfy the \Mpair{} condition~(\ref{eq:momentPairNormalFields}).}
    \label{fig_twoMomentPairs_nonclosed}
\end{figure}

A CMC-H cylinder always has a $\pi$-associate defined on its universal cover, but may not admit a $\pi$-associate defined on the cylinder. To study periodicity properties, and then compute the 
corresponding force and torque, we construct a suitable minimal immersion $f\smin^\pi$ such that $(f\smin^\pi, f\scmc^\pi)$ forms a \Mpair, whenever $f\smin^\pi$ is periodic; see Figures~\ref{fig_twoMomentPairs_closed} and~\ref{fig_twoMomentPairs_nonclosed} for a periodic and a nonperiodic example. 

\begin{lemma}\label{lem:bjoerlingForCMCPiAssociateANDMinimal}
Let $(f\smin, f\scmc)$ be a \Mpair{} with ratio $\mu$, constructed as in Lemma~\ref{lem:completeCMCFromCompleteMinimal} with rotation angle~$\varphi$. If the $\pi$-associate $f\scmc^\pi$ is defined on the cylinder and
\begin{equation}\label{eq_sigmaConstant}
     m := \frac{\sin(\mr \theta\smin + 2\varphi)}{\sin \mr\theta\smin} \neq 0,  
\end{equation}
then there exists a minimal immersion $f\smin^\pi$ such that both $f^\pi\scmc$ and $f^\pi\smin$ are foliated by spherical $x$-curvature lines. After a suitable translation, they form a \Mpair{} with ratio $\frac{\mu}{m}$ and common curvature line~$y=y_0$.

\end{lemma}
\begin{proof}
Let $\varphi$ be the rotation angle from Lemma~\ref{lem:completeCMCFromCompleteMinimal} for the \Mpair{} $(f\smin, f\scmc)$ that, for $y=y_0$, share a common spherical curvature line. In particular, by Lemma~\ref{lem_genericDataNonzero}, we then have $\sin \mr \theta\smin \neq 0$ and $\mr \alpha\smin \neq 0$, because of $\mr D\smin = Q\smin \mr\alpha\smin \neq 0$.

Suppose that $f\scmc^\pi$ is the $\pi$-associate of $f\scmc$ defined on the cylinder. Note that $f\scmc^\pi$ has the same metric and mean curvature as $f\scmc$ and opposite real constant Hopf function $Q\scmc^\pi = - Q\scmc$. Thus, $f^\pi\scmc$ is also foliated by spherical $x$-curvature lines, since the Gauss equation \eqref{eq:generalSinhGordon} and the sphericality condition~\eqref{eq:sphericality} only depend on $Q^2$. In particular, the coefficients of the elliptic curve equation \eqref{eq:ellipticCurve} associated to $f\scmc$ and $f^\pi\scmc$ are the same.

Next we show that the curve $\mr f^\pi\scmc:= f^\pi\scmc(\cdot, y_0)$ and normal field $\mr n^\pi\scmc:= n^\pi\scmc(\cdot, y_0)$ form, after a translation, a generic spherical curve with constant-angle normals. This is equivalent to verifying Lemma~\ref{lem_genericDataNonzero}~\emph{(ii)} for $f^\pi\scmc$. Since $f^\pi\scmc$ has the same metric as $f\scmc$, we have $\mr\omega_x \not\equiv 0$ and (\ref{eq_sphericalityCondSingle}) holds with the constants $\mr\alpha\scmc, \mr\beta\scmc$ of $f\scmc$. It remains to show that $\mr D^\pi\scmc = Q\scmc^\pi \mr\alpha\scmc - H\scmc \mr\beta\scmc$ is nonzero. By Corollary~\ref{cor_table_dataPair} and $m \neq 0$,
\begin{align*}
    \mr D^\pi\scmc &= - Q\smin \mr\alpha\smin ( \mu\cos\varphi + \cot \mr\theta\smin \cos\varphi \sin\varphi - \sin^2 \varphi ) = - m Q\smin \mr\alpha\smin \neq 0.
\end{align*}

Thus, we construct $f^\pi\smin$ by applying Lemma~\ref{lem:sphericalFoliationPreservationRotation} to $f^\pi\scmc$ with rotation angle $\varphi^\pi:=-\varphi$.
Together with Corollary~\ref{cor_table_dataPair}, we obtain that the value of the mean curvature vanishes,
\begin{align*}
    H\smin^\pi &= H\scmc \cos \varphi^\pi + \frac{\mr\alpha\scmc}{2} \sin \varphi^\pi 
    = \frac{\mr\alpha\smin}{2} \sin \varphi \cos \varphi - \frac{\mr\alpha\smin}{2} \cos\varphi \sin \varphi  
    = 0,
\end{align*}
while the Hopf function of $f^\pi\smin$ is nonzero:
\begin{align*}
Q^\pi\smin = Q^\pi\scmc \cos \varphi^\pi + \frac{\mr\beta\scmc}{2} \sin \varphi^\pi
= - (Q\smin \cos 2\varphi + \frac{\mr\beta\smin}{2} \sin 2\varphi)
= -m Q\smin \neq 0.
\end{align*}
Hence, as a consequence of Lemma~\ref{thm:lem:sphericalFoliationPreservationRotation:item:4}, we have constructed a minimal immersion $f^\pi\smin$ foliated by spherical $x$-curvature lines. 

Finally, (\ref{eq_relationNormalsPsiLemma}) gives
\begin{equation*}
    \mr n^\pi\scmc + H\scmc \mr f^\pi\scmc = \frac{Q^\pi\scmc}{Q^\pi\smin} \mr n^\pi\smin = \frac{\mu}{m} \mr n^\pi\smin.
\end{equation*}
In particular, $\mr n^\pi\smin$ is periodic and nowhere parallel to $\mr f^\pi\scmc$, so $f^\pi\smin$ is defined on $\Sone \times I$ and $(f^\pi\smin, f^\pi\scmc)$ is a \Mpair{} with ratio $\frac{\mu}{m}$.
\end{proof}

\medskip

Theorem~\ref{thm:reduceToMinimal:item:CMCPiAssociate} is now an immediate consequence of Lemma~\ref{lem:bjoerlingForCMCPiAssociateANDMinimal}: if the $\pi$-associate~$f^\pi\scmc: \mathbb{S}^1 \times \mathbb{R} \to \mathbb{R}^3$ exists and $m\neq 0$, it forms a \Mpair{} with a suitable minimal immersion~$f^\pi\smin$ that again has closed spherical $x$-curvature lines.

For later use, we record the following relationships between the parameters in the elliptic curve equations of the two \Mpair s.

\begin{corollary}\label{cor_TableParametersBothMomentPairs}
Let $(f\smin, f\scmc)$ and $(f\smin^\pi, f\scmc^\pi)$ be the two \Mpair s of Lemma~\ref{lem:bjoerlingForCMCPiAssociateANDMinimal}, with common curves $\mr f\smin = \mr f\scmc$ and $\mr f\scmc^\pi = \mr f\smin^\pi$ along $y = y_0$. Then all four immersions have the same conformal factor~$\mr\omega$ along $y = y_0$.

For each of them, $\mr\omega$ satisfies the elliptic curve equation~\eqref{eq:ellipticCurve} with the same values $\alpha\smin'(y_0)$ and $\beta\smin'(y_0)$ and with different parameters given in the following table:
\begin{align*}
   \renewcommand{\arraystretch}{1.3}
   \setlength{\arraycolsep}{5pt}
   \begin{array}{c|c|c|c|c|c}
               & Q                 & H                                                  & \alpha(y_0)                                       & \beta(y_0)                                                       & a \\\hline
   f\smin      & Q\smin            & 0                                                  & \mr\alpha\smin                                  & \mr\beta\smin                                                  & a\smin \\\hline
   f\scmc      & \phantom{-}\mu Q\smin        & \multirow{2}{*}{$\frac{1}{2}\mr\alpha\smin\sin\varphi$}   & \multirow{2}{*}{$\mr\alpha\smin\cos\varphi$}       & \multirow{2}{*}{$\mr\beta\smin\cos\varphi - 2Q\smin\sin\varphi$}     & \multirow{2}{*}{$a\smin - 3\mu Q\smin\mr\alpha\smin\sin\varphi$} \\
   f\scmc^\pi  & -\mu Q\smin       &                                                    &                                              &                                                             & \\\hline
   f\smin^\pi  & -m Q\smin & 0                                                  & \mr\alpha\smin                                  & \mr\beta\smin\cos 2\varphi - 2Q\smin\sin 2\varphi                    & a\smin - 6\mu Q\smin\mr\alpha\smin\sin\varphi
   \end{array}
\end{align*}
\end{corollary}

\bigskip

It will turn out that the forces of the minimal immersions~$f\smin$ and~$f^\pi\smin$ are controlled by their respective values of the parameter~$a$. Since these parameters differ for the two immersions, their forces cannot vanish simultaneously. We have thus reduced the proof of Theorem~\ref{thm:MainTheorem} to the construction of suitable minimal immersions foliated by spherical $x$-curvature lines. 

We construct and study these minimal immersions in the next section.

\section{Complete periodically punctured minimal cylinders with vanishing force and torque}\label{sec:minimal}
The main goal of this section is to establish the existence of complete minimal cylinders with infinitely many ends that are foliated by one family of spherical curvature lines and for which both force and torque vanish on every nontrivial cycle. To this end, we use the explicit elliptic-function formulas of Dobriner~\cite{DobrinerMinimal1887} and Wente~\cite{wente_ennepertype} for the Weierstrass data of the minimal immersions foliated by one family of spherical curvature lines. The key to our existence proof is then to show that appropriate parameter choices within this family lead to minimal immersions with vanishing force and torque.

\subsection{Minimal immersions with one family of spherical curvature lines}
We begin by fixing our conventions for the Weierstrass representation, including the real Hopf function~$Q$. This is needed to study the \Mpair{} that contains the $\pi$-associate CMC-H immersion, as described in Subsection~\ref{subsec_GeometryPiAssociate}.

Let $\gamma$ be a nonconstant meromorphic function on $\mathbb{C}$ and $Q \in \mathbb{R}\setminus \{0 \}$. Define the meromorphic $\mathbb{C}^3$-valued 1-form 
\begin{equation}\label{eqn:weierstrassPhi}
    \Phi :=-\frac{Q}{2\gamma'}\big (1-\gamma^2,  i(1+\gamma^2), 2\gamma\big) dz.
\end{equation}
We refer to a $\mathbb{C}^3$-valued map $\Psi$ satisfying $d\Psi=\Phi$ as a holomorphic null curve. Away from the zeros and poles of~$\Phi$, the map 
\begin{equation}
    f(x,y):=\Ree{\Psi(x+iy)}
\end{equation}
is a minimal immersion in conformal curvature line coordinates $(x,y)$ as in the convention of Subsection~\ref{subsec_backgroundConformalCMC} with~$H=0$ and real constant Hopf function~$Q$. The metric factor of $f$ is given in terms of the Weierstrass data~$\gamma$ by
\begin{equation}\label{equ:metricFactor}
    e^{\omega} 
    = \frac{|Q|}{2|\gamma'|}(1+|\gamma|^2) 
\end{equation}
and its Gauss map $n$ is the stereographic projection of~$\gamma$ to~$S^2$:
\begin{align*}
    n = \frac{1}{1+|\gamma|^2} \Big( 2 \Ree \gamma, 2 \Imm \gamma, |\gamma|^2-1 \Big).
\end{align*}

\bigskip

We construct minimal immersions foliated by one family of spherical curvature lines from distinguished Weierstrass data expressed in terms of elliptic functions. Throughout, we use the standard framework for Weierstrass elliptic functions; see, for example, \cite{lawden_elliptic, Whittaker_Watson}. 

For given real invariants~$g_2, g_3 \in \mathbb{R}$, let $\wp(z)=\wp(z; g_2,g_3)$ denote the Weierstrass $\wp$-function with these invariants, which satisfies
\begin{equation}\label{equ_P3}
  \wp'(z)^2 = P_3(\wp(z)),  
\end{equation}
where $P_3(s):= 4s^3 - g_2 s - g_3$. It is doubly periodic with respect to its period lattice~$\Lambda \subset \mathbb{C}$, has poles of order~2 at the points of~$\Lambda$, and is holomorphic in~$\mathbb{C} \setminus \Lambda$. 

For real invariants, the sign of the modular discriminant $\Delta:=g_2^3 -27g_3^2$ determines the type of lattice: it is rectangular for $\Delta > 0$ and rhombic for $\Delta < 0$. We write $\Lambda = \{ 2\omega_1 m + 2 \omega_2 n \ | \ m, n \in \mathbb{Z} \}$ with half-periods $\omega_1, \omega_2$. For a rhombic lattice, $\omega_1$ denotes the smallest positive real half-period and $\omega_2=\frac{\omega_1}{2}+it$, where $t\in \mathbb{R}^+$ is the smallest value with this property. 

We write $\eta_1:=\zeta(\omega_1)$ for the corresponding quasi-period of the Weierstrass $\zeta$-function.

\begin{figure}
\centering
\includegraphics[trim={1cm 0 1cm 0}, clip, width=0.32\textwidth]{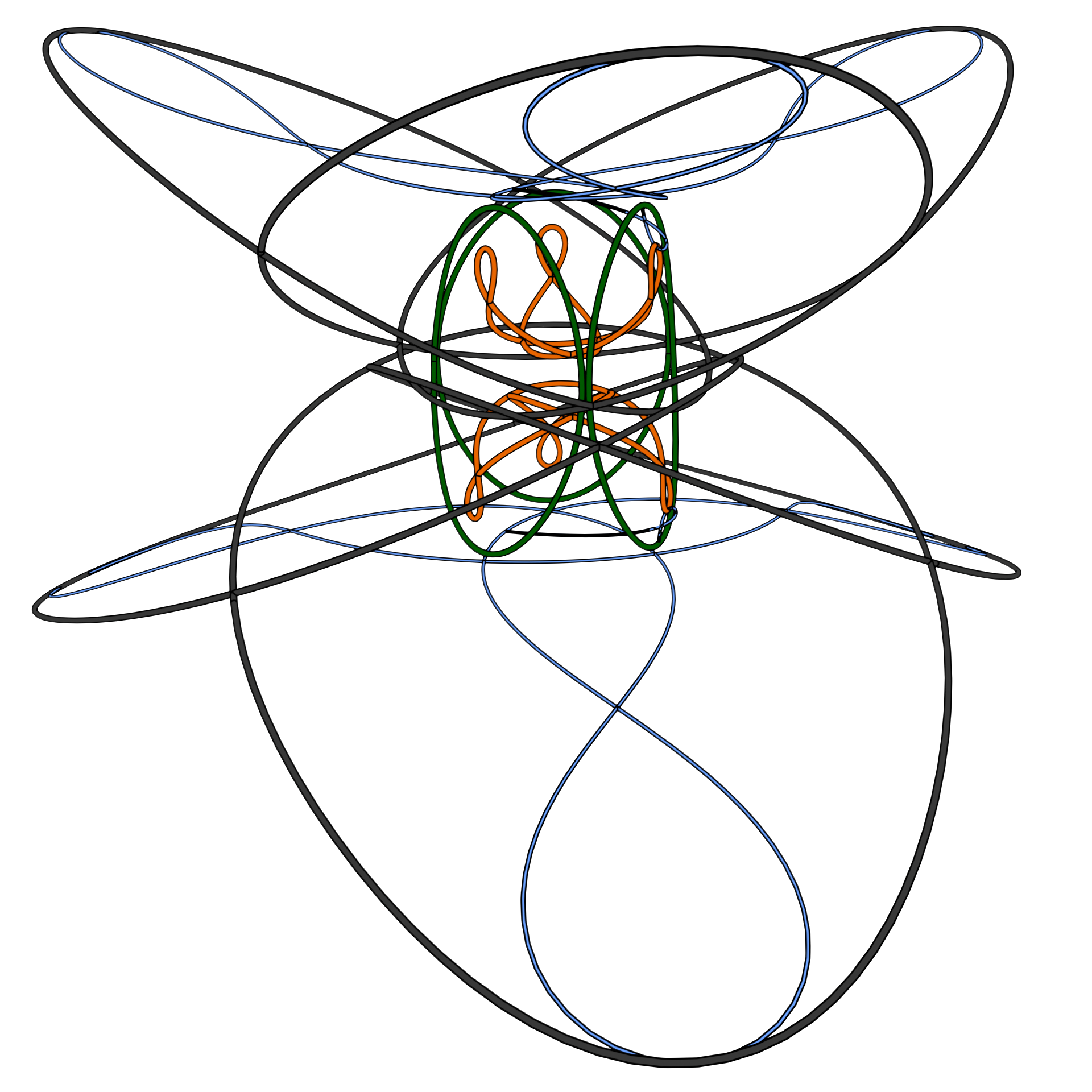}\hfill
\includegraphics[trim={1cm 0 1cm 0}, clip, width=0.32\textwidth]{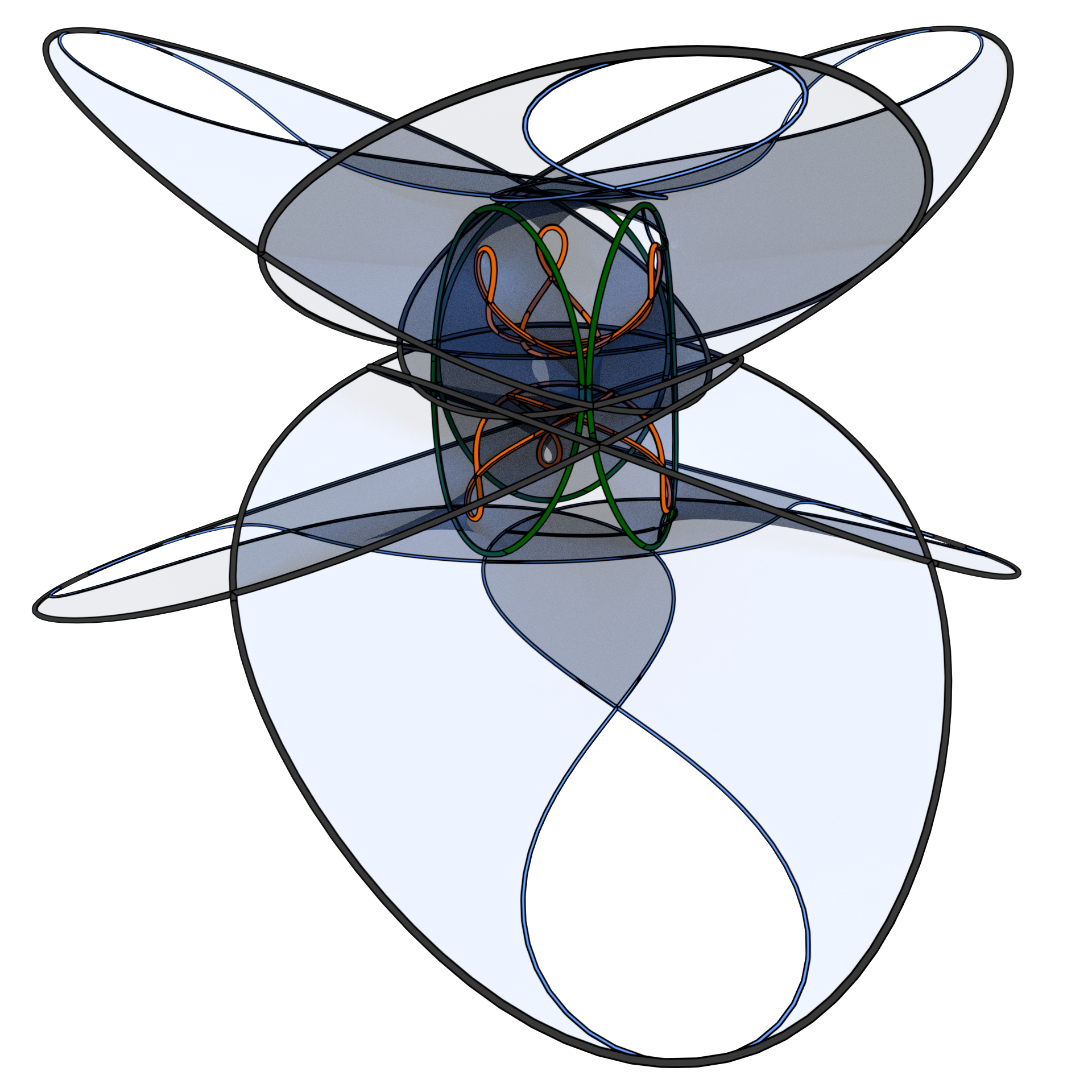}\hfill
\includegraphics[trim={1cm 0 1cm 0}, clip, width=0.32\textwidth]{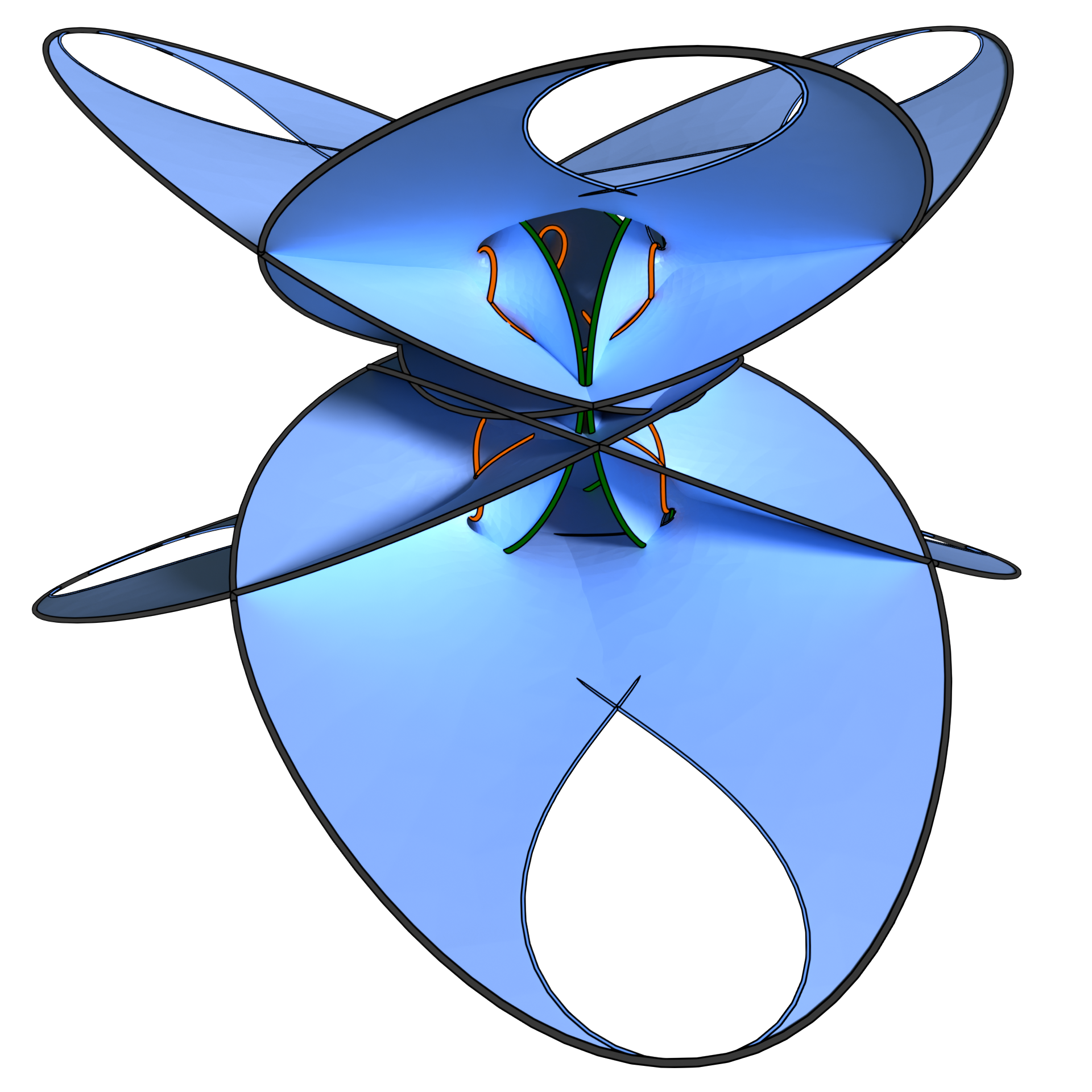}
\includegraphics[width=0.34\textwidth]{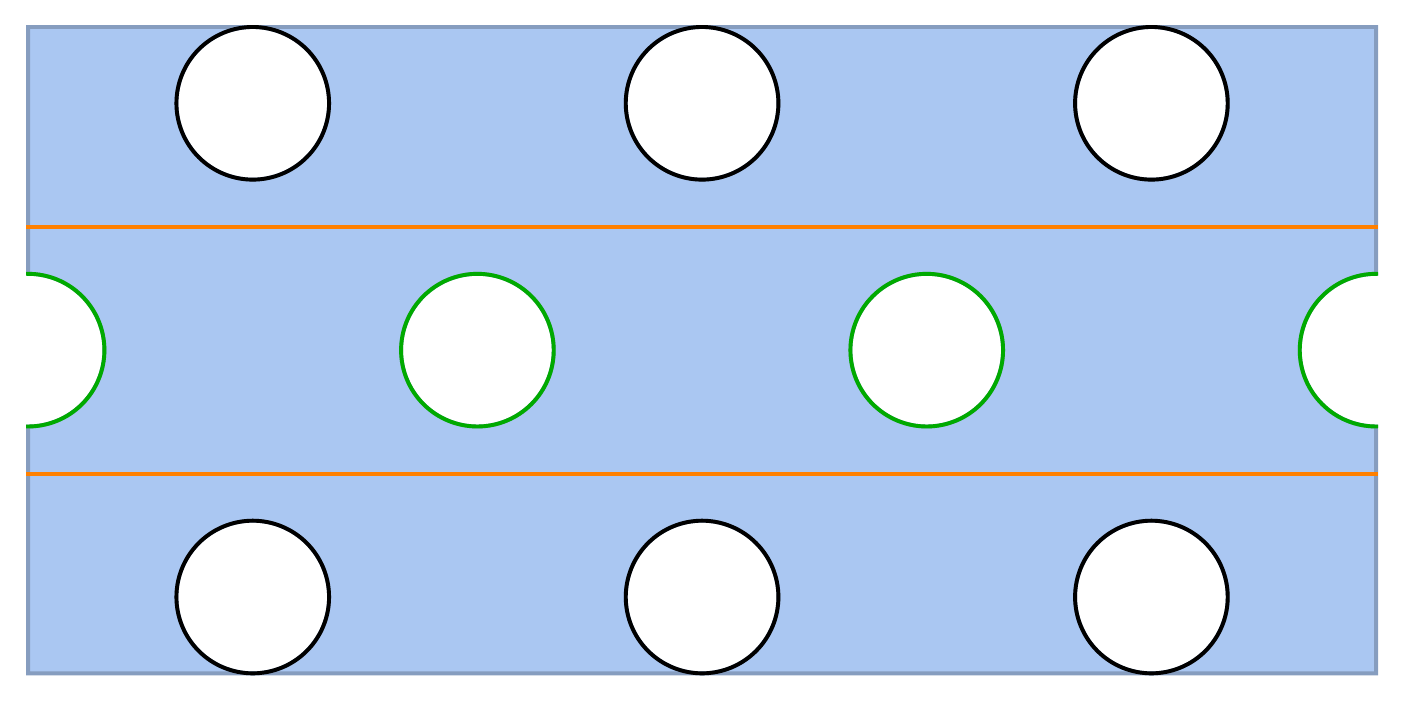}\hfill
\caption{\textit{Top.} Three views of part of a complete periodically punctured minimal cylinder with vanishing force and torque around every nontrivial cycle. On the left we show the images of the cycles highlighted in the domain below, while in the middle and right we include the interior. \textit{Bottom.} The domain with boundary and cycles colored. Note that the representatives that generate the first homology are nontrivial cycles around every puncture and a single nontrivial cylindrical cycle. For example, a combination of one of the cylindrical cycles shown in orange and the cycles around the punctures shown in green gives the other cylindrical cycle shown in orange.
}\label{fig_minimal_generators}
\end{figure}

\bigskip

Central to the classification of minimal immersions foliated by one family of spherical curvature lines is the identification of an underlying elliptic curve—possibly degenerate~\cite[Section~IV, Examples 1--3]{wente_ennepertype}—that governs the Weierstrass data. Here we restrict to the nondegenerate case of a rhombic lattice, and prove the existence of minimal immersions with vanishing force and torque.  

\begin{lemma}\label{lem:expl_minimal}
Consider $g_2, g_3 \in \mathbb{R}$ with $\Delta < 0$ and let $\Lambda$ be the corresponding rhombic lattice. For parameters~$\rho \in i\mathbb{R}\setminus \frac{1}{2}\Lambda$ and $\lambda \in \mathbb{R}\setminus\{0\}$, let $\gamma$ be the meromorphic function on $\mathbb{C}$ given by
\begin{align}
\label{eq:sphericalGaussMap}
    \gamma (z) &:= \lambda\frac{\sigma(z-\rho)}{\sigma(z+\rho)}e^{2\zeta(\rho)z}.
\end{align}
Then, for each $Q \in \mathbb{R}\setminus\{0\}$, the holomorphic null curve~$\Psi$, defined by~(\ref{eqn:weierstrassPhi}) up to an additive constant, is explicitly given by 
\begin{align*}
    \Psi=-\frac{Q}{2}\big( A_1 + A_2, \ i (A_1 - A_2), \ 2 B \big),
\end{align*}
where
\begin{align*}
    A_1(z):= \frac{\sigma(z+2\rho)}{\lambda\wp'(\rho) \sigma(2 \rho)\sigma(z)} e^{-2\zeta(\rho)z}, \quad A_2(z):= \frac{\lambda \sigma(z-2\rho)}{\wp'(\rho) \sigma(2 \rho)\sigma(z)} e^{2\zeta(\rho)z} \quad \text{and} \quad B(z) := -\frac{\zeta(z)+z\wp(\rho)}{\wp'(\rho)}.
\end{align*}
The minimal immersion $f=\Ree \Psi$ is foliated by one family of spherical $x$-curvature lines, and it is unbranched and complete on $\mathbb{C} \setminus \Lambda$. Moreover, its $x$-curvature lines are not all planar.

Conversely, the Weierstrass data of every minimal immersion with one family of spherical $x$-curvature lines defines an elliptic curve. If this curve is nondegenerate with a rhombic lattice, then the Gauss map of the minimal immersion has the form of the stereographic projection of~(\ref{eq:sphericalGaussMap}).
\end{lemma}
\begin{proof}
    The explicit expression for $\Psi$ can be verified by direct computation (see \hyperref[details_1]{Appendix}).
    Moreover, the minimal immersion $f = \Ree \Psi$ is unbranched and complete on~$\mathbb{C} \setminus \Lambda$ and foliated by spherical curvature lines which are not all planar; see~\cite{DobrinerMinimal1887,wente_ennepertype,free_boundary}. The converse is proven in~\cite[Section~IV]{wente_ennepertype}.
\end{proof}

As shown by Wente~\cite{wente_ennepertype}, the minimal immersions of Lemma~\ref{lem:expl_minimal} have planar ends at the lattice points of~$\Lambda$, and the real parameter~$\lambda$ induces a L\'opez--Ros deformation~\cite{Lopez1991OnEC} that controls the angles of the asymptotic planes.

\medskip

For each fixed $y_0 \in \mathbb{R}\setminus 2\Imm(\omega_2)\mathbb{Z}$, the coordinate curve~$\gamma(\cdot, y_0)$ of the Weierstrass data is regular and constrained elastic in a suitable 2-dimensional space form. That is, each of these curves is a critical point of the bending energy under the constraint of fixed length and fixed enclosed oriented area. This follows directly from the explicit description of constrained elastic curves in~\cite[Theorem~2]{Heller_elastic}.  
    
Moreover, by~\cite{chopembszew}, the corresponding spherical curvature lines on the minimal surface $f=\Ree \Psi$ are, up to M\"obius transformations, constrained elastic curves in 2-dimensional space forms as well. 

Constrained elastic curves are quasi-periodic and close up for suitable parameters. In the next subsection, we exploit this to close periodically punctured minimal cylinders.

%
%
\subsection{Complete, periodically punctured, minimal cylinders with vanishing force and torque}\label{subsect_force_punctures}
Minimal immersions foliated by one family of spherical curvature lines are defined on the periodically punctured plane $ \mathbb{C} \setminus \Lambda$. We are interested in the case when the immersion descends to a periodically punctured cylinder defined on $ (\mathbb{C} \setminus \Lambda) / (2 \ell \omega_1 \mathbb{Z})$ for some $\ell \in \mathbb{N}$. So, in this subsection we use $M$ to denote either domain.

We are interested in the force and torque around every nontrivial cycle, so we fix notation for a set of generators of the first homology. We let $\Gamma_p$ be a nontrivial cycle enclosing exactly one lattice point $p \in \Lambda$, and $\Gamma_c$ be a nontrivial cycle around the cylinder. Taken together, $\{ [\Gamma_p] \}_{p \in \Lambda}$ and $[\Gamma_c]$ generate the first homology $H_1\left( (\mathbb{C} \setminus \Lambda) / (2\ell \omega_1 \mathbb{Z}), \mathbb{Z}\right)$. A piece of the periodically punctured cylindrical domain, and its corresponding minimal immersion, is shown in Figure~\ref{fig_minimal_generators}.

Following~\cite{Perez1998Riemann}, we can rewrite Theorem~\ref{thm_DefForceTorque} to express  force and torque on a minimal immersion in terms of its holomorphic null curve~$\Psi$. Let $\Gamma$ be a nontrivial cycle in $M$. With~$n$ the Gauss map of the minimal immersion~$f$, and since in conformal coordinates $n \times df = f_y dx - f_x dy$ and $\Phi= 2f_z dz = (f_x - if_y)(dx+ idy)$, we have 
\begin{equation}\label{equ_formulaForceMinimal}
    \force^f(\Gamma) = \int_\Gamma n \times df = -\Imm \int_\Gamma \Phi
\end{equation} 
and
\begin{equation}\label{equ_formulaTorqueMinimal}
    \torque^f(\Gamma) = \int_\Gamma f \times (n \times df) 
    = -\frac{1}{2} \Imm \int_\Gamma (\Psi + \overline{\Psi}) \times \Phi.
\end{equation}

Here we use the cross product on $\mathbb{C}^3$ defined  for all $v_1, v_2, w_1, w_2 \in \mathbb{R}^3$ by 
\begin{align*}
(v_1 + i w_1)\times (v_2 + i w_2) = (v_1 \times v_2 - w_1 \times w_2) + i (v_1 \times w_2 + w_1 \times v_2).
\end{align*}

\medskip

We first study the force and torque around the poles of the minimal immersions foliated by one family of spherical curvature lines.
    
\begin{lemma}\label{lem_ForceTorquePoles}
    Let $f: M \to \mathbb{R}^3$ be a minimal immersion foliated by one family of spherical curvature lines as in Lemma~\ref{lem:expl_minimal}. If $\Gamma_p \subset M$ is a nontrivial cycle enclosing exactly one lattice point~$p \in \Lambda$, then
    \begin{equation*}
        \force^f(\Gamma_p) = \torque^f(\Gamma_p) = 0.
    \end{equation*}
\end{lemma}
\begin{proof}
Let $U \subset \mathbb{C}$ be an open disk containing exactly one lattice point $p = 2m \omega_1 + 2n \omega_2 \in \Lambda$, $m,n \in \mathbb{Z}$. It is sufficient to consider a nontrivial cycle $\Gamma_p$ in $U \setminus \{ p \}$. For the proof we use the explicit holomorphic null curve~$\Psi$ from Lemma~\ref{lem:expl_minimal} and $\Phi=d\Psi$.  
   Since, by Lemma~\ref{lem:expl_minimal}, $\Psi$ is single-valued on $U \setminus \{ p \}$, we have
\begin{align*}
    \int_{\Gamma_p} \Phi = \int_{\Gamma_p} d \Psi = 0
\end{align*}
and so the force around~$\Gamma_p$ vanishes by~(\ref{equ_formulaForceMinimal}).

To compute the torque, we use~(\ref{equ_formulaTorqueMinimal}). Since $ d(\overline{\Psi} \times \Psi) = 2i\Imm(\overline{\Psi} \times d\Psi)=2i\Imm(\overline{\Psi} \times \Phi)$ is exact on~$U \setminus \{p\}$, we obtain
\begin{equation*}
    \torque^f(\Gamma_p) = -\frac{1}{2} \Imm \int_{\Gamma_p} \Psi \times \Phi.
\end{equation*}
This allows us to compute the torque by computing a residue in each component. Indeed, using that $\Phi = \Psi'dz$, we set 
\begin{equation*}
    \mu_p := e^{4m(\zeta(\omega_1)\rho - \omega_1\zeta(\rho)) + 4n(\zeta(\omega_2) \rho - \omega_2\zeta(\rho))}
\end{equation*}
and expand around $p$ to find that
\begin{equation*}
    \text{Res}_{z = p}(\Psi \times \Psi')
    = \frac{Q^2 E}{2\wp'(\rho)^2} \Big(-i\Big(\frac{\lambda}{\mu_p}+\frac{\mu_p}{\lambda}\Big), \ \frac{\mu_p}{\lambda}-\frac{\lambda}{\mu_p}, \ 0\Big),
\end{equation*}
where $E := 2\wp(\rho)+\wp(2\rho)-( \zeta(2\rho)-2\zeta(\rho))^2$.

In fact, we have $E=0$. This follows from the addition identity for $u+v+w=0$,
\begin{equation*}
\zeta'(u)+\zeta'(v)+\zeta'(w)+(\zeta(u)+\zeta(v)+\zeta(w))^2=0,
\end{equation*}
applied with $u=v=\rho$ and $w=-2\rho$.

Therefore, we conclude that the torque around $\Gamma_p$ vanishes:
\begin{equation*}
\torque^f(\Gamma_p) = - \frac{1}{2} \Imm \int_{\Gamma_p} \Psi \times \Phi = -\frac{1}{2} \Imm\big( 2\pi i \text{Res}_{z=p} (\Psi \times \Psi') \big) = 0.\qedhere
\end{equation*}
\end{proof}

For minimal immersions foliated by one family of spherical curvature lines, the spherical curvature lines close if and only if the Weierstrass data satisfy a rationality condition like~\cite[Proposition~4]{Heller_elastic}. In particular, we now specify when the minimal immersion defined on $\mathbb{C} \setminus \Lambda$ descends to the periodically punctured cylinder $(\mathbb{C} \setminus \Lambda) / (2\ell \omega_1 \mathbb{Z})$. The explicit monodromy of the holomorphic null curve then determines the force around each nontrivial cycle around the resulting periodically punctured minimal cylinder.

\begin{proposition}\label{prop:PeriodicNullCurve}
Let $\Psi$ be the holomorphic null curve of Lemma \ref{lem:expl_minimal} with lattice $\Lambda$, parameters $\rho, \lambda$ and $Q$ and let $\ell \in \mathbb{N}$. The following are equivalent:
\begin{itemize}
           \item[(i)] $\Psi$ satisfies $\Psi(z+2\ell\omega_1)=\Psi(z)$ for all $z \in \mathbb{C}\setminus \Lambda$;
           \item[(ii)] the minimal immersion $f=\Ree \Psi$ satisfies $f(x+2\ell\omega_1, y) = f(x,y)$, that is, it descends to a periodically punctured cylinder, and its force around each cylindrical cycle vanishes;
           \item[(iii)] there is $k \in \mathbb{Z}$ such that    
           \begin{equation}\label{eq:closing_and_force}
           \eta_1 \rho - \omega_1\zeta(\rho)  = \frac{k}{2\ell} i \pi \quad \text{and} \quad \eta_1 + \omega_1 \wp(\rho)=0.
           \end{equation}
           \end{itemize}
\end{proposition}

\begin{proof}
     With $\Theta:= \eta_1\rho - \omega_1 \zeta(\rho)$, the monodromy $\mathcal{M}(z):= \Psi(z+2\ell\omega_1) - \Psi(z)$ of the holomorphic null curve is computed from the quasi-periodicity of the Weierstrass $\sigma$ and $\zeta$ functions (details are provided in the \hyperref[details_2]{Appendix}): 
     \begin{equation}
     \begin{aligned}
     \label{eq_monodromy}
      \mathcal{M}(z) &= \frac{Q}{2}\Big( \chi_1A_1(z) + \chi_2A_2(z), \ i(\chi_1A_1(z) - \chi_2A_2(z)), \ \chi_3  \Big), 
    \end{aligned}
    \end{equation}
    with the constants
    \begin{equation*}
        \chi_1:=1-e^{4\ell\Theta}, \quad \chi_2:=1-e^{-4\ell\Theta} \quad \text{and} \quad \chi_3:= \frac{4\ell(\eta_1 + \omega_1 \wp(\rho))}{\wp'(\rho)}.
    \end{equation*}
    \emph{(i) $\Leftrightarrow$ (iii).} By (\ref{eq_monodromy}), $\mathcal{M} \equiv 0$ if and only if \begin{equation}\label{eq_proofMonodromy}
    \chi_1A_1 + \chi_2A_2 \equiv 0, \quad \chi_1A_1 - \chi_2 A_2\equiv 0 \quad \text{and} \quad \chi_3 =0.
    \end{equation}
    
    Adding and subtracting the first two identities gives $\chi_1 A_1 \equiv 0$ and $\chi_2 A_2 \equiv 0$. Since $A_1$ and $A_2$ are not identically zero, this is equivalent to $\chi_1=\chi_2 = 0$. Hence, the first two components of~$\mathcal{M}$ vanish if and only if $e^{4\ell\Theta}=1$, that is, $4\ell\Theta \in 2\pi i \mathbb{Z}$, or equivalently $\Theta=\frac{k}{2\ell}i\pi$ for some $k \in \mathbb{Z}$. 
    Moreover, $\chi_3=0$ if and only if $\eta_1 + \omega_1 \wp(\rho)=0$. Consequently, the conditions~(\ref{eq_proofMonodromy}) for vanishing monodromy are equivalent to~(\ref{eq:closing_and_force}).
    \\[6pt]\emph{(i) $\Leftrightarrow$ (ii).} 
    The minimal immersion $f = \Ree \Psi$ satisfies $f(x+2\ell\omega_1, y) = f(x,y)$ if and only if $\Ree \mathcal{M} \equiv 0$.
    According to~(\ref{equ_formulaForceMinimal}), for each nontrivial cycle~$\Gamma_c$ around the cylinder, we have
\begin{equation}\label{equ_forceMinimal}
    \force^f(\Gamma_c) = -\Imm \int_{\Gamma_c} \Phi = - \Imm (\Psi(z_0+2\ell\omega_1) - \Psi(z_0))= - \Imm \mathcal{M}(z_0),
\end{equation} 
where $z_0 \in \mathbb{C}\setminus\Lambda$ is chosen so that the segment from $z_0$ to $z_0+2\ell\omega_1$ contains no lattice point. Thus, the force around~$\Gamma_c$ vanishes if and only if $\Imm \mathcal{M}(z_0) = 0$. Since $\Ree \mathcal{M} \equiv 0$ implies that the holomorphic map~$\mathcal{M}$ is constant, this shows that (ii) is equivalent to (i).
\end{proof}

\begin{remark}\label{rem:LopezRosParameter}
The conditions~(\ref{eq:closing_and_force}) involve only the lattice~$\Lambda$ and the parameter~$\rho$. In particular, they are independent of the nonzero real L\'opez--Ros parameter~$\lambda$~\cite{Lopez1991OnEC}, which controls the angles of the planar ends. Thus, our examples of complete, periodically punctured minimal cylinders with vanishing force and torque come in one-parameter families.
\end{remark}

Before we prove the existence of periodically punctured minimal cylinders with vanishing force and torque, we show that the constant parameter~$a$ in the elliptic curve equation~(\ref{eq:ellipticCurve}) governing their family of spherical curvature lines is directly related to the force around a cylindrical generator. 

\begin{lemma}\label{lem:ellipticCurveMinimal}
    Consider a minimal immersion $f=\Ree \Psi: M \to \mathbb{R}^3$ as in Lemma~\ref{lem:expl_minimal}, such that there exists an $\ell \in \mathbb{N}$ with $f(z+2\ell\omega_1)=f(z)$. Let $a$ be the constant parameter of its elliptic curve equation~(\ref{eq:ellipticCurve}) along a generic spherical curvature line~$y=y_0$. Then the periodically punctured minimal cylinder~$f$ has vanishing force around each cylindrical cycle~$\Gamma_c$ if and only if $a = 12 \frac{\eta_1}{\omega_1}$.
\end{lemma}

\begin{proof}
Computing the constant~$a$ directly from the elliptic curve equation~\eqref{eq:ellipticCurve} is cumbersome. The key idea is to evaluate at points of~$M$ on the real line $y = 0$, where the formulas simplify; see also~\cite[Proof of Theorem 4.1]{wente_ennepertype}. We therefore extend from a subset of a strip to all of~$M$ using the identity theorem for real-analytic functions, and then evaluate at a point with $y = 0$.

By Lemma~\ref{lem:expl_minimal}, the conformal factor $\omega$ is real-analytic on~$M$ and we may define the following real-analytic function on $M$,
\begin{equation}
    \mathcal{A}:=(3\omega_y^2 - \omega_x^2 + 3Q^2e^{-2\omega})\omega_x + 2 \omega_{xxx}.
\end{equation}
Let $a$ be the constant in the elliptic curve equation defined on a connected open horizontal strip~$\Omega \subset M$ that contains the curve~$y=y_0$, on which the elliptic curve equation~(\ref{eq:ellipticCurve}) and the sphericality condition~(\ref{eq:sphericality}) hold. We prove that 
\begin{equation}\label{eq_Aa}
\mathcal{A}=a \omega_x \quad \text{on} \ M.
\end{equation}

Since $\omega_x \not\equiv 0$ on~$\Omega$, the open set $\Omega_0 := \{z \in \Omega : \omega_x(z) \neq 0\}$ is not empty. Hence, on $\Omega_0$, differentiating the elliptic curve equation with respect to~$x$, dividing by $\omega_x$ and differentiating again gives
\begin{equation*}
2 \omega_{xxx} = \big( -\alpha^2e^{2\omega} - \alpha'e^{\omega} + \beta'e^{-\omega} - (4Q^2+\beta^2)e^{-2\omega}\big) \omega_x .
\end{equation*}
A direct computation using this identity, the elliptic curve equation and the sphericality condition, then yields $\mathcal{A} = a \omega_x$ on~$\Omega_0$. 

Consequently, the function $\mathcal{A} - a \omega_x$ is a real-analytic function defined on the connected set~$M$, which vanishes on the nonempty open set~$\Omega_0$. By the identity theorem for real-analytic functions, we therefore conclude that the function $\mathcal{A} - a \omega_x$ vanishes everywhere on $M$, which proves~(\ref{eq_Aa}).

\medskip

Next, we show that the constant~$a$ satisfies
\begin{equation}\label{eq_explicitConstanta}
a= -12 \wp(\rho)
\end{equation}
by evaluating the function $\mathcal{A}$ along the real line $y=0$. We define $C(z)$ by (see \hyperref[details_3]{Appendix} for details)
\begin{equation*}
\frac{\gamma(z)}{\gamma'(z)} = \frac{\wp(z)-\wp(\rho)}{\wp'(\rho)} =: C(z),
\end{equation*}
so that the metric factor~(\ref{equ:metricFactor}) reads
\begin{equation}\label{eq_metricFactorC}
    e^{\omega} = \frac{|Q|}{2} |C| (|\gamma|^{-1}+|\gamma|) \quad \text{on } M.
\end{equation}
Let~$x \in \mathbb{R} \setminus \Lambda$, so that $(x,0) \in M$. Then, along the real axis, we have $|\gamma(x)| = |\lambda|$ and $C(x)$ is purely imaginary. Using these two facts and the elliptic curve~(\ref{equ_P3}), a direct computation shows that along $y=0$ we have
\begin{align}
    \omega_x &= \frac{C'}{C} = \frac{\wp'(x)}{\wp(x)-\wp(\rho)}, \label{eq_omegaxReal}\\
    2\omega_{xxx} - \omega_x^3 &= \big( 3C^{-2} - 12\wp(\rho) \big) \omega_x, \label{eq_xDerivativesReal}\\
    3\omega_y^2 + 3Q^2 e^{-2\omega} &= -3 C^{-2} \label{eq_yDerivativeReal}.
\end{align}
Inserting (\ref{eq_xDerivativesReal}) and (\ref{eq_yDerivativeReal}) into the definition of~$\mathcal{A}$ then gives
\begin{equation*}
    \mathcal{A} = -12\wp(\rho)\, \omega_x \quad \text{along } y=0 \text{ and } x \in \mathbb{R} \setminus \Lambda.
\end{equation*}
Hence, from comparison with~(\ref{eq_Aa}) and $\omega_x(\cdot,0) \not\equiv 0$ by (\ref{eq_omegaxReal}), we conclude that $a = -12\wp(\rho)$.

By Proposition~\ref{prop:PeriodicNullCurve}, the force of the periodically punctured minimal cylinder $f=\Ree \Psi$ with period $2 \ell \omega_1$ vanishes around each nontrivial cylindrical cycle if and only if $\eta_1 + \omega_1 \wp(\rho)=0$ holds. By the above, this is equivalent to $a=12\frac{\eta_1}{\omega_1}$, which proves the claim.
\end{proof}

To prove the main result of this section, the existence of periodically punctured minimal cylinders foliated by spherical curvature lines with vanishing force and torque, it remains to prove existence of parameters satisfying the two conditions~(\ref{eq:closing_and_force}). Figure~\ref{fig_minimal_generators} shows an example of such a minimal immersion.

\begin{theorem}
\label{thm:MinimalAnnuliWithVanishingForce}
In the class of minimal surfaces foliated by one family of closed spherical curvature lines there exist complete, periodically punctured minimal cylinders that have vanishing force and torque around every nontrivial cycle.
\end{theorem}

\begin{proof}
Let $f=\Ree \Psi: M \to \mathbb{R}^3$ be a minimal immersion foliated by spherical curvature lines. As above, nontrivial cycles encircling exactly one lattice point~$p \in \Lambda$ will be denoted by~$\Gamma_p$, while $\Gamma_c$ denotes a nontrivial cylindrical cycle. An example is shown in\,Figure~\ref{fig_minimal_generators}. 

For each cycle~$\Gamma_p$, we have already proven in Lemma~\ref{lem_ForceTorquePoles} that the force and torque both vanish. It therefore remains to consider a cycle~$\Gamma_c$ and here it suffices to control the force. Indeed, suppose that the parameters are chosen such that the minimal immersion descends to a periodically punctured cylinder and its force around each~$\Gamma_c$ vanishes. Then, by Remark~\ref{rem_translationInvarianceTorque}, the torque around~$\Gamma_c$ is invariant under translations, so we may assume that one of the closed
spherical curvature lines lies on a sphere with finite radius centered at the origin. For such a curve, Lemma~\ref{lem_SphericalvanishingTorque} shows that the torque around~$\Gamma_c$ vanishes as well. We note that if $\tilde \Gamma_c$ is another cylindrical cycle with $[\tilde \Gamma_c] \neq [\Gamma_c]$, then $[\tilde \Gamma_c]$ is a combination of $[\Gamma_c]$ and some finite collection of $[\Gamma_p]$ cycles all of which have vanishing torque. Since, after fixing an origin, $\mathrm{Torque}: H_1 \to \mathbb{R}^3$ is a homomorphism we conclude that $\tilde \Gamma_c$ also has vanishing torque. We note that a similar argument shows that, because the force around each lattice point vanishes, we have that the forces of every cylindrical cycle $\Gamma_c$ are equal.

\medskip

Our goal is therefore to find parameters for which the minimal immersion descends to a periodically punctured cylinder with vanishing force around some~$\Gamma_c$. To this end, we consider the one-parameter family of rhombic lattices 
\begin{equation*}
    \mathbb{R}^+ \ni t \mapsto \Lambda(t)=2\omega_1\mathbb{Z} + 2\omega_2(t)\mathbb{Z}
\end{equation*}
with half-periods $\omega_1 =1$ and $\omega_2(t)=\frac{1}{2}+it$. We write
\begin{equation*}
    \eta_1(t)=\zeta(1;\Lambda(t))  \quad \text{and} \quad   e_1(t)=\wp(1; \Lambda(t))
\end{equation*}
and omit the lattice argument when it is clear from context.

By Proposition~\ref{prop:PeriodicNullCurve}\emph{(iii)}, it suffices to find parameters $t^\star>0$ and $\rho^\star\in i\mathbb{R}\setminus\frac12\Lambda(t^\star)$ satisfying both conditions
\begin{equation}\label{eq_conditionsParametersVanishingForce}
    \eta_1(t^\star)+ \wp(\rho^\star; \Lambda(t^\star))=0
\end{equation}
and
\begin{equation}\label{eq_conditionsParametersClosing}
    \wp(\rho^\star;\Lambda(t^\star))\rho^\star +\zeta(\rho^\star; \Lambda(t^\star))
    =-\frac{k}{2\ell} i\pi
\end{equation}
for some $k\in\mathbb{Z}$ and $\ell\in\mathbb{N}$.

\medskip

Since $\Lambda(t)$ is invariant under complex conjugation, the functions $\eta_1(t)$, $e_1(t)$ and $\wp(iy)$ are real, while $\zeta(iy)$ is purely imaginary for all $y \in \mathbb{R}$ with $iy \notin \Lambda(t)$.

To first solve the condition~(\ref{eq_conditionsParametersVanishingForce}), we define, for $0<y\leq 2t$, the smooth real-valued function
\begin{equation*}
    F(t,y)=\eta_1(t)+\wp(iy).
\end{equation*}
For fixed $t>0$, the function~$F(t,\cdot)$ is strictly increasing from $-\infty$ to $A(t):=\eta_1(t)+e_1(t)$. Indeed, $\lim_{y \to 0} F(t,y) = -\infty$, because $\wp$ has a double pole at the origin. Moreover, since $2it=2\omega_2(t)-\omega_1$, we obtain from the periodicity of $\wp$,
\begin{equation*}
    F(t,2t) = \eta_1(t) + \wp(2it) =  \eta_1(t) + \wp(-\omega_1) = A(t).
\end{equation*}
Furthermore, the derivative $\partial_y F(t,y)=i\wp'(iy)$ does not vanish for $0<y<2t$, because the zeros of~$\wp'$ along the imaginary axis are the odd multiples of~$2it$. Thus $F(t,\cdot)$ has a unique zero $y^\star(t)\in(0,2t)$ precisely
when $A(t)>0$.

An explicit lattice with $A(t)> 0$ is given by the pseudo-lemniscatic lattice $\Lambda(\frac{1}{2})$, where we have $\eta_1(\frac{1}{2})=\frac\pi2$ and $e_1(\frac{1}{2})=0$, hence $A(\frac{1}{2})>0$. 

On the other hand, by~\cite[Theorem~3.10]{VeselovLameOperator}, there exists a rhombic lattice with half-period $\omega_1$ such that $\eta_1+\omega_1e_1=0$. Since this condition is invariant under scaling of the lattice by positive real numbers, and every rhombic lattice can be scaled to exactly one lattice of our family, there exists $t>0$ with $A(t)=0$. Hence, by continuity of~$A$, the largest interval~$J$ containing~$\frac{1}{2}$ on which $A$ is positive has an endpoint $a_0 \in (0, \infty)$ with $A(a_0)=0$.

Finally, $y^\star$ as a function of $t$ is continuous on~$J$. Indeed, by construction, $F(t_0, y^\star(t_0)) = 0$ and $\partial_y F(t_0, y^\star(t_0)) \neq 0$, so we can apply the implicit function theorem.

\medskip

Thus, it remains to satisfy~(\ref{eq_conditionsParametersClosing}) for some $t \in J$. In view
of~(\ref{eq_conditionsParametersVanishingForce}), for $t \in J$, we define
\begin{equation*}
    \Omega(t)=\zeta(i y^\star(t)) - i\eta_1(t) y^\star(t),
\end{equation*}
which is continuous and purely imaginary. To show that it is
nonconstant, we furthermore introduce the real-valued function
\begin{equation*}
    G(t,y)= \eta_1(t) y+i\zeta(iy)
\end{equation*}
which satisfies
\begin{equation*}
    \partial_y G = F \quad \text{and} \quad \Omega(t) = -iG(t,y^\star(t)).
\end{equation*}
With $\eta_2(t):= \zeta(\omega_2(t))$, from Legendre's relation $\eta_1\omega_2-\eta_2\omega_1=\frac{i\pi}{2}$ and the quasi-periodicity $\zeta(2it)=2\eta_2-\eta_1$,
we obtain 
\begin{equation*}
    G(t,2t)= 2t\eta_1+i(2\eta_2-\eta_1) = - 2i(\eta_1 \omega_2 -\eta_2\omega_1) = \pi.
\end{equation*}
Since $0<F(t,y)<A(t)$ for $y^\star(t)<y<2t$, we then integrate to obtain
\begin{equation}\label{eq_OmegaBound}
    0<\pi+\Imm\Omega(t) = \int_{y^\star(t) }^{2t} F(t,y) dy < 2tA(t).
\end{equation}
For the limit $t \to a_0$ in $J$, the right-hand side of~(\ref{eq_OmegaBound}) goes to $2a_0 A(a_0) = 0$. Thus, $\Imm\Omega(t) \to -\pi$, but on the other hand $\Imm \Omega(t) > -\pi$ in $J$. Consequently, $\Omega$ is nonconstant on $J$.

In summary, we have proven that $\Omega$ is a nonconstant continuous function with image on the imaginary axis. Therefore, $\Omega(J)$ is a nondegenerate interval of the imaginary axis and hence there exist $t^\star\in J$, $k\in\mathbb{Z}$ and $\ell\in\mathbb{N}$ with $\Omega(t^\star)=-\frac{k}{2\ell} i\pi$. If we define $\rho^\star:= i y^\star (t^\star)$, then, by construction, both conditions~(\ref{eq_conditionsParametersVanishingForce}) and~(\ref{eq_conditionsParametersClosing}) hold. Thus, we have proven the existence of a periodically punctured minimal cylinder with vanishing force and torque. 
\end{proof}

%
%
\section{Complete CMC-H cylinders with vanishing force and torque}
\subsection{Proof of Theorem~\ref{thm:MainTheorem}}

\label{sec:proofOfMainTheorem}
We combine results from the previous sections to prove Theorem~\ref{thm:MainTheorem}. The proof consists of two parts. In the first part, we apply our theory of \Mpair{}s to construct a complete, nonzero constant mean curvature cylinder~$f\scmc$ immersed in~$\mathbb{R}^3$ with vanishing force and vanishing torque. In the second part, we then show that~$f\scmc$ does not admit an associate deformation. This relies on an analysis of the force vector of the \Mpair{} that contains the $\pi$-associate of~$f\scmc$.

\medskip

For the first part, let $f\smin$ be a periodically punctured minimal cylinder with vanishing force and vanishing torque that is foliated by closed spherical $x$-curvature lines, as in Theorem~\ref{thm:MinimalAnnuliWithVanishingForce}. Since the $x$-curvature lines of~$f\smin$ are not all planar, Remark~\ref{rem_findGenericCurve} shows that, for generic $y_0 \in \mathbb{R}$ and a suitable translation, the curve $\mr{f}\smin := f\smin(\cdot, y_0)$ with normals $\mr{n}\smin := n\smin(\cdot, y_0)$ is a generic spherical curve with constant-angle normals as in Definition~\ref{def:genericSphericalCurveWithConstantAngleNormals}. 

We fix such a~$y_0$, restrict $f\smin$ to a regular annulus $\mathbb{S}^1 \times I$ around $y=y_0$ and translate $f\smin$ so that the sphere containing $f\smin(\cdot, y_0)$ is centered at the origin. By Remark~\ref{rem_translationInvarianceTorque}, this translation does not change the vanishing force and torque of $f\smin$. We use this spherical curve to construct a \Mpair.

Note that, by Lemma~\ref{lem_genericDataNonzero}, the signed intersection angle~$\mr \theta\smin$ along this curve satisfies 
\begin{equation}\label{eq_nonzero_Sinus}
\sin \mr\theta\smin \neq 0.
\end{equation}
Moreover, we have $\mr\alpha\smin \neq 0$, which follows for a minimal immersion from~(\ref{eq_sphericalityCondSingle2}).

To construct the \Mpair{} containing the CMC-H immersion and, if it exists, the \Mpair{} of the $\pi$-associate (see\,Figure~\ref{fig_twoMomentPairs_closed}), let $\varphi \in \mathbb{R}$ be a rotation angle so that the conditions of Lemma~\ref{lem:completeCMCFromCompleteMinimal} and Lemma~\ref{lem:bjoerlingForCMCPiAssociateANDMinimal} are satisfied, that is, 
\begin{equation}\label{eq_nonzero_mu_m}
\sin \varphi \neq 0, \quad \sin(\mr \theta\smin + \varphi) \neq 0, \quad \text{and} \quad \sin(\mr \theta\smin + 2 \varphi) \neq 0.
\end{equation}
Construct a \Mpair{} $(f \smin, f \scmc)$ with ratio~$\mu$ by applying Lemma~\ref{lem:completeCMCFromCompleteMinimal} to the minimal immersion~$f\smin$ along the curvature line $y=y_0$ and rotation angle~$\varphi$. In particular, the immersed CMC-H cylinder~$f\scmc$ is complete and is again foliated by spherical $x$-curvature lines. Moreover, by Lemma~\ref{lem:momentPairProperties}, $f\scmc$ has vanishing force and torque because the minimal immersion~$f\smin$ does. This completes the first part of the proof.

\medskip

For the second part of the proof, suppose for purposes of contradiction that the associate deformation of $f\scmc$ exists. Then its $\pi$-associate $f\scmc^\pi$ exists as an immersed cylinder and must also have an associate deformation. Thus, $f^\pi\scmc$ must have vanishing force~\cite[Theorem 1.1]{SmythTinaglia}. 

By (\ref{eq_nonzero_Sinus}) and (\ref{eq_nonzero_mu_m}), the constant~$m:= \frac{\sin(\mr \theta\smin + 2\varphi)}{\sin \mr\theta\smin}$ is well defined and not zero. Hence, we can apply Lemma~\ref{lem:bjoerlingForCMCPiAssociateANDMinimal} to construct a minimal annulus $f\smin^\pi$ with spherical $x$-curvature lines such that $(f^\pi\smin, f^\pi\scmc)$ forms a second \Mpair{} with ratio $\frac{\mu}{m}$ and common curvature line for $y=y_0$. In particular, by Lemma~\ref{lem:momentPairProperties}, the force vector of $f^\pi\scmc$ is a nonzero multiple of the force vector of $f^\pi\smin$. Hence, since the force of~$f\scmc^\pi$ vanishes, the force of~$f\smin^\pi$ around each nontrivial cylindrical cycle vanishes as well.

Moreover, by the construction in Lemma~\ref{lem:bjoerlingForCMCPiAssociateANDMinimal}, the conformal factors of $f\smin$ and $f\smin^\pi$ coincide along $y=y_0$ and this common function~$\mr \omega$ satisfies the same elliptic curve equation~\eqref{eq:ellipticCurve}. Therefore, the elliptic curve of $f\smin^\pi$ is nondegenerate with the same rhombic lattice~$\Lambda$ as $f\smin$. Indeed, $f\smin^\pi$ arises in the classification given in Lemma~\ref{lem:expl_minimal}, up to Euclidean motion and reparametrization, neither of which alters the elliptic curve governing the spherical $x$-curvature lines (see~Theorem~\ref{thm:sphericalCMCWenteMetric}).

Since $f\smin$ and $f\smin^\pi$ both have vanishing force around each nontrivial cylindrical cycle, Lemma~\ref{lem:ellipticCurveMinimal} yields
\begin{equation}\label{eq_bothParametersA}
a\smin = 12 \frac{\eta_1}{\omega_1} = a\smin^\pi,
\end{equation}
where $\omega_1$ denotes the smallest positive real half-period of the common lattice~$\Lambda$ and $\eta_1=\zeta(\omega_1)$. 

On the other hand, although the coefficients of the common elliptic curve equation along $y = y_0$ agree for~$f\smin$ and~$f^\pi\smin$, the individual parameters from which these coefficients are built do not all coincide. Indeed, by Corollary~\ref{cor_TableParametersBothMomentPairs} and the fact that $\mu Q\smin \mr\alpha\smin \sin \varphi \neq 0$ by the above choices, we conclude that $a\smin \neq a\smin^\pi$. This contradicts~(\ref{eq_bothParametersA}) and shows that $f\scmc^\pi$ does not have vanishing force. Hence, $f\scmc$ does not admit an associate deformation. \qed

\begin{remark}
\label{rem:spaceOfExamples}
This \Mpair{} construction depends on three parameters: the nonzero real L\'opez--Ros parameter~$\lambda$, see Remark~\ref{rem:LopezRosParameter}; the choice $y=y_0$ of a generic spherical curvature line with constant-angle normals on the minimal immersion $f\smin$, see Remark~\ref{rem_findGenericCurve}; and the choice of constant rotation angle~$\varphi$, see Lemma~\ref{lem:completeCMCFromCompleteMinimal}. Each admissible choice yields a nonzero constant mean  curvature cylinder with vanishing force and torque that is foliated by one family of spherical curvature lines.
\end{remark}

%
%
\subsection{Proof of Theorem~\ref{thm:mainTheorem2}} 
The second part of the proof of Theorem~\ref{thm:MainTheorem} studies the $\pi$-associate of a complete CMC-H cylinder with vanishing force and torque, when it is defined on the cylinder. Even though our proof of Theorem~\ref{thm:MainTheorem} does not need it, out of independent interest, we now show that this situation can occur. 

This can be achieved by varying the rotation angle~$\varphi$ in the \Mpair{} construction, which allows one to control the geometry so that the $\pi$-associate is defined on the cylinder. For the rotation angles discussed below, the $\pi$-associate is in general only defined on a finite cover of the cylinder obtained from the \Mpair{}. Numerical experiments indicate that, for a careful choice of the common spherical curvature line $y = y_0$, it can already exist at the minimal period; an example is shown in Figure~\ref{fig_completeCMC_Intro}.

\smallskip

Let $f\smin$ be a periodically punctured minimal cylinder with vanishing force and torque as in Theorem~\ref{thm:MinimalAnnuliWithVanishingForce}, with rhombic lattice~$\Lambda$, parameter~$\rho$ and period $2\ell\omega_1$. As in the proof of Theorem~\ref{thm:MainTheorem}, we fix a curvature line $y = y_0$ that is, after a translation, a generic spherical curve with constant-angle normals. For each rotation angle~$\varphi$ with
\begin{equation}\label{eq_anglePiConditions}
    \sin \varphi \neq 0, \quad \sin(\mr \theta\smin + \varphi) \neq 0 \quad \text{and} \quad \sin(\mr \theta\smin + 2 \varphi) \neq 0,
\end{equation}
we obtain a \Mpair{} $(f\smin, f\scmc(\varphi))$ and we denote by $f^\pi\scmc(\varphi)$ the $\pi$-associate of~$f\scmc(\varphi)$ defined on the universal cover.

The proof of Lemma~\ref{lem:bjoerlingForCMCPiAssociateANDMinimal} only uses data along the curve $y = y_0$ and does not use that this curve is periodic. Hence it also yields, on the universal cover, a minimal immersion $f^\pi\smin(\varphi)$ foliated by spherical $x$-curvature lines that shares the curvature line $y = y_0$ with $f^\pi\scmc(\varphi)$ and whose unit normals along this curve satisfy $\mr n^\pi\scmc + H\scmc \mr f^\pi\scmc = \frac{\mu}{m} \mr n^\pi\smin$. Consequently, the immersion $f^\pi\scmc(\varphi)$ is periodic in~$x$ if and only if $f^\pi\smin(\varphi)$ is periodic with the same period. Thus, periodicity of the $\pi$-associate $f^\pi\scmc(\varphi)$ is controlled by the minimal immersion~$f^\pi\smin(\varphi)$.

As in the proof of Theorem~\ref{thm:MainTheorem}, $f^\pi\smin(\varphi)$ arises in the classification of Lemma~\ref{lem:expl_minimal} with the same lattice~$\Lambda$ and a parameter $\rho^\pi(\varphi) \in i\mathbb{R}\setminus\frac12\Lambda$. Moreover, the constant in its elliptic curve equation is $a^\pi\smin(\varphi) = -12\wp(\rho^\pi(\varphi))$ by~(\ref{eq_explicitConstanta}) in the proof of Lemma~\ref{lem:ellipticCurveMinimal}. 

By Corollary~\ref{cor_TableParametersBothMomentPairs} and the value of the ratio $\mu=\frac{\sin(\mr\theta\smin + \varphi)}{\sin \mr \theta\smin}$, we have
\begin{equation}\label{eq_closingApi}
    a^\pi\smin (\varphi) = a\smin - 6 \mu Q\smin \mr \alpha\smin \sin \varphi = a\smin - 3 Q\smin \mr\alpha\smin \frac{\cos\mr\theta\smin - \cos(\mr\theta\smin + 2\varphi)}{ \sin\mr\theta\smin}.
\end{equation}
Since, for a fixed curve $y=y_0$ on $f\smin$, the quantities $a\smin, Q\smin, \mr \alpha\smin$ and $\mr \theta\smin$ are independent of $\varphi$, the smooth function $a^\pi\smin (\varphi)$ is not constant. 

By the monodromy formula~\eqref{eq_monodromy}, the minimal immersion $f^\pi\smin(\varphi)$ is periodic with period $2\tilde{\ell}\omega_1$, $\tilde{\ell} \in \mathbb{N}$, if 
\begin{equation}\label{eq_closingConditionA}
    \eta_1\rho^\pi(\varphi) - \omega_1\zeta(\rho^\pi(\varphi)) = \frac{\tilde{k}}{2\tilde{\ell}}\, i\pi
\end{equation}
for some integer~$\tilde{k}$; the third component of~\eqref{eq_monodromy} is purely imaginary and hence imposes no condition. 

Note that~(\ref{eq_closingConditionA}) depends only on $a^\pi\smin(\varphi)$. Indeed, the identity $a^\pi\smin(\varphi) = -12\wp(\rho^\pi(\varphi))$ determines $\rho^\pi(\varphi)$ only up to sign and lattice periods. However, since $\zeta$ is odd and by the Legendre relation, these change the left-hand side of~(\ref{eq_closingConditionA}) only by a sign and by integer multiples of~$i\pi$.

We may therefore replace $\rho^\pi(\varphi)$ by the unique solution of $a^\pi\smin(\varphi) = -12\wp(\rho)$ in a fixed interval of $i\mathbb{R}\setminus\frac12\Lambda$, which is a real-analytic, nonconstant function of~$\varphi$ because $\wp' \neq 0$ there. Moreover, $\rho \mapsto \eta_1\rho - \omega_1 \zeta(\rho)$ is real-analytic along $i\mathbb{R}$ with derivative $\eta_1+\omega_1\wp(\rho)$, which is not identically zero. Hence the left-hand side of~(\ref{eq_closingConditionA}) is a continuous, nonconstant function of $\varphi$ and takes all values in a nondegenerate interval of~$i\mathbb{R}$ as $\varphi$ varies. As the rational numbers are dense in the reals, (\ref{eq_closingConditionA}) holds for infinitely many values of~$\varphi$.

For such~$\varphi$, both $f\scmc(\varphi)$ and $f^\pi\scmc(\varphi)$ are periodic with period $2\ell\tilde{\ell}\omega_1$. The corresponding finite cover of the cylinder $f\scmc(\varphi)$ is still complete with vanishing force and torque, and its $\pi$-associate $f^\pi\scmc(\varphi)$ is defined on it. By the second part of the proof of Theorem~\ref{thm:MainTheorem}, applied to this finite cover, this $\pi$-associate has nonzero force.

Thus, we have shown Theorem~\ref{thm:mainTheorem2}. \qed

%
%
\section{Appendix}\label{sec:appendix}
Throughout the subsequent calculations, we make repeated use of several standard identities involving elliptic functions. In particular, recall that $\frac{\sigma'}{\sigma}= \zeta$, 
\begin{equation}\label{eq:sigma4}
   \sigma(-z)=-\sigma(z) \quad \text{and} \quad  \sigma(2z)=-\wp'(z)\sigma^4(z).
\end{equation}
Furthermore, as pointed out in~\cite[(6.7.3)]{lawden_elliptic}, 
\begin{equation}\label{eq:sum_zeta}
    \zeta(a) + \zeta(b) + \zeta(c) + \zeta(d) = \frac{\sigma(a+b)\sigma(a+c)\sigma(a+d)}{\sigma(a)\sigma(b)\sigma(c)\sigma(d)}
\end{equation}
for any $a,b,c,d \in \mathbb{C}$ satisfying $a+b+c+d=0$.

\subsection*{Details for the proof of Lemma~\ref{lem:expl_minimal}.}\phantomsection\label{details_1}

By direct computation we show that $d\Psi$ is indeed of the form~(\ref{eqn:weierstrassPhi}). To this end, we first compute the derivative of $\gamma$, using (\ref{eq:sum_zeta}) and (\ref{eq:sigma4}):
\begin{align*}
    \frac{1}{\lambda}\gamma'(z) &= \frac{\sigma(z-\rho)}{\sigma(z+\rho)} \big( 2\zeta(\rho) + \zeta(z-\rho) + \zeta(-z-\rho) \big) e^{2\zeta(\rho)z} 
            \\[6pt]&=  \frac{\sigma(z-\rho)}{\sigma(z+\rho)} \bigg( \frac{\sigma^2(z) \sigma(-2\rho)}{\sigma(z-\rho)\sigma^2(\rho)\sigma(-z-\rho)} \bigg) e^{2\zeta(\rho)z} 
            = -\frac{\wp'(\rho)\sigma^2(\rho)\sigma^2(z)}{\sigma^2(z+\rho)}e^{2\zeta(\rho)z}.    
\end{align*}
As a consequence, we obtain
\begin{align*}
    \lambda A_1'(z) &= \phantom{-} \frac{\sigma(z+2\rho)}{\wp'(\rho)\sigma(2\rho)\sigma(z)} \bigg\{\zeta(z+2\rho) - 2\zeta(\rho) - \zeta(z) \bigg\} e^{-2 \zeta(\rho)z}
    \\[6pt]&= - \frac{\sigma(z+2\rho)}{\wp'(\rho)\sigma(2\rho)\sigma(z)} \bigg\{ \frac{\sigma^2(z+\rho) \sigma(2 \rho)}{\sigma(z+2\rho)\sigma^2(\rho)\sigma(z)} \bigg\} e^{-2 \zeta(\rho)z}
    = \frac{\lambda}{\gamma'}
\end{align*}
and, by a similar computation,
\begin{equation*}
    \frac{1}{\lambda} A_2'(z) = \frac{\sigma^2(z-\rho)}{\wp'(\rho)\sigma^2(\rho)\sigma^2(z)} e^{2\zeta(\rho)z} = -\frac{\gamma^2(z)}{\lambda\gamma'(z)}.
\end{equation*}
Further, the identity $\frac{\sigma(a+b)\sigma(a-b)}{\sigma^2(a)\sigma^2(b)} = \wp(b) - \wp(a)$ shows that
\begin{equation}\label{eq_logDerGamma}
    \frac{\gamma(z)}{\gamma'(z)}=\frac{\wp(z)-\wp(\rho)}{\wp'(\rho)} = B'(z).
\end{equation}
Hence $A'_1=\frac{1}{\gamma'}$, $A'_2=-\frac{\gamma^2}{\gamma'}$ and $B'=\frac{\gamma}{\gamma'}$, so that $d\Psi = -\frac{Q}{2}(A'_1+A'_2, i(A'_1-A'_2), \ 2B')dz = \Phi$.
%
%
\subsection*{Details for the proof of Proposition~\ref{prop:PeriodicNullCurve}.}\phantomsection\label{details_2}
From the monodromy formula
\begin{equation*}
    \sigma(z+2\ell\omega_1) = (-1)^\ell e^{2\ell\eta_1(z+\ell\omega_1)}\sigma(z),
\end{equation*}
we obtain the following identities for $A_1$ and $A_2$:
    \begin{align*}
        A_1(z+2\ell\omega_1) = A_1(z) e^{4\ell\Theta} \quad \text{and} \quad A_2(z+2\ell\omega_1) = A_2(z) e^{-4\ell\Theta}.
    \end{align*}
    This gives the expressions for the first two coordinates of~$\mathcal{M}$.

    Next, because of the identity $\zeta(z + 2 \ell\omega_1) = \zeta(z) + 2 \ell\eta_1$, for the constant~$\chi_3$ in the third coordinate of~$\mathcal{M}$ we obtain
 \begin{align*}
    -2(B(z+ 2\ell\omega_1) - B(z)) &= -\frac{2}{\wp'(\rho)} \Big( -\zeta(z+2\ell\omega_1) - (z+2\ell\omega_1)\wp(\rho) + \zeta(z) + z\wp(\rho) \Big) = \frac{4\ell(\eta_1 + \omega_1 \wp(\rho))}{\wp'(\rho)}.
 \end{align*}
%
%
\subsection*{Details for the proof of Lemma~\ref{lem:ellipticCurveMinimal}.}\phantomsection\label{details_3}
\ \\\underline{Elliptic equation for the function~$C(z)$.}  
 Let
    \begin{equation*}
    C(z):= \frac{\wp(z)-\wp(\rho)}{\wp'(\rho)},
    \end{equation*}
    where $\wp(\rho) \in \mathbb{R}$ and $\wp'(\rho) \in i\mathbb{R}$.
    Using the standard identity (\ref{equ_P3}), we obtain
\begin{equation}
\begin{aligned}\label{eq_C_polynomial}
      (C')^2(z) &= \frac{(\wp')^2(z)}{\wp'(\rho)^2} \\
      &= \frac{1}{\wp'(\rho)^2} \{ 4 \wp(z)^3 - g_2 \wp(z) - g_3 \} \\
      &= \frac{1}{\wp'(\rho)^2} \{ 4(C(z)\wp'(\rho) + \wp(\rho))^3 - g_2 (C(z)\wp'(\rho)+\wp(\rho)) - g_3 \} \\
      &= a_3 i C^3(z) + 12 \wp(\rho) C^2(z) +  a_1 iC(z) + a_0
\end{aligned}
\end{equation}
with real constant coefficients 
\begin{align*}
   a_3:= -4i\wp'(\rho), \quad a_1:= \frac{12\wp(\rho)^2 - g_2}{i\wp'(\rho)} \quad \text{and} \quad
   a_0:= \frac{P_3(\wp(\rho))}{\wp'(\rho)^2} = 1.
\end{align*}
\\\underline{The metric factor along $y=0$.} Since $\overline{\sigma(x-\rho)} = \sigma(\overline{x-\rho}) = \sigma(x+\rho)$ and $\zeta(\rho) \in i\mathbb{R}$, we obtain
  \begin{equation*}
      |\gamma(x)| = |\lambda| |e^{2x \zeta(\rho)}| = |\lambda| |e^{2x \Ree{\zeta(\rho)}}| = |\lambda|.
  \end{equation*}
Furthermore, since $\wp(\rho) \in \mathbb{R}$ and $\wp'(\rho) \in i\mathbb{R}$, it follows that $C(x)$ is purely imaginary. Thus, along the real axis the metric factor~(\ref{eq_metricFactorC}) is given by
\begin{equation}\label{eq_metricReal}
      e^{\omega(x)} = \frac{|Q|}{2} (|\lambda|^{-1}+|\lambda|) |C(x)|,
\end{equation}
where $x \in \mathbb{R}$ so that $(x,0) \in M$.
\\\underline{The first derivatives along $y=0$.} Recall that a holomorphic function~$F$ satisfies
\begin{equation}\label{eq_logDerivatives}
    (\log|F|)_x = \Ree (F'F^{-1}) \quad \text{and} \quad (\log|F|)_y = -\Imm (F'F^{-1}),
\end{equation}
where $F$ does not vanish. We apply this to $F=C$ and $F=\gamma$. Since, along the real axis, 
\begin{align*}
\frac{C'(x)}{C(x)} = \frac{\wp'(x)}{\wp(x)-\wp(\rho)}
\end{align*}
is real and $\frac{\gamma'(x)}{\gamma(x)} = \frac{1}{C(x)}$ is purely imaginary, (\ref{eq_logDerivatives}) gives
\begin{equation}\label{eq_logDerivativesReal}
    (\log|C|)_x = C'(x)C(x)^{-1}, \quad (\log|C|)_y = 0, \quad (\log|\gamma|)_x = 0 \quad \text{and} \quad (\log|\gamma|)_y = -\Imm C(x)^{-1}.
\end{equation}
Thus, using $|\gamma(x)| = |\lambda|$, we obtain
\begin{equation}
\begin{aligned}\label{eq_firstDerivativesRealx}
    \omega_x(x) &= \Big( (\log |C|)_x + (\log\big(|\gamma|^{-1} + |\gamma|\big))_x \Big) (x) \\
    &=  \Big( (\log |C|)_x + \frac{|\gamma|-|\gamma|^{-1}}{|\gamma|+|\gamma|^{-1}} (\log|\gamma|)_x \Big) (x)  = C'(x)C(x)^{-1} 
\end{aligned}
\end{equation}
and, similarly,
\begin{equation}\label{eq_firstDerivativesRealy}
   \omega_y(x) = -\frac{\lambda^2-1}{\lambda^2+1}\, \Imm C(x)^{-1}.
\end{equation}
\underline{Proof of (\ref{eq_xDerivativesReal}).} By (\ref{eq_firstDerivativesRealx}) and the elliptic equation~(\ref{eq_C_polynomial}), we have
\begin{equation*}
    \omega_x^2 = C'^2 C^{-2} = a_3 i C + 12 \wp(\rho) + a_1 i C^{-1} + C^{-2}.
\end{equation*}
Moreover, differentiating (\ref{eq_C_polynomial}) gives $2C'' = 3a_3 i C^2 + 24\wp(\rho) C + a_1 i$ and therefore, along $y=0$,
\begin{align*}
    2\omega_{xx} &= 2C'' C^{-1} - 2C'^2C^{-2} = a_3 i C - a_1 i C^{-1} - 2C^{-2}, \\
    2\omega_{xxx} &= \big( a_3 i C + a_1 i C^{-1} + 4C^{-2} \big) \omega_x .
\end{align*}
\\\underline{Proof of (\ref{eq_yDerivativeReal}).} Since $Q^2 e^{-2\omega(x)} = -\frac{4\lambda^2}{(\lambda^2+1)^2} C(x)^{-2}$ by~(\ref{eq_metricReal}), we obtain
\begin{equation*}
    3\omega_y^2 + 3Q^2 e^{-2\omega} = -3 \frac{(\lambda^2-1)^2 + 4\lambda^2}{(\lambda^2+1)^2} C^{-2} = -3 C^{-2} \quad \text{along } y=0.
\end{equation*}
%
%
\bibliographystyle{alpha}
\bibliography{bibliography}

\noindent\\[16pt]\begin{minipage}{16cm}
\textbf{Tim Hoffmann}, \href{mailto:tim.hoffmann@ma.tum.de}{tim.hoffmann@ma.tum.de}
\\
Technische Universit\"at M\"unchen, TUM School of Computation, Information and Technology, Department of Mathematics, 85748 Garching, Germany.
\end{minipage}
\\[12pt]\begin{minipage}{16cm}
\textbf{Andrew O. Sageman-Furnas}, \href{mailto:asagema@ncsu.edu}{asagema@ncsu.edu}
\\Department of Mathematics, North Carolina State University, Raleigh, NC 27695, USA.
\end{minipage}
\\[12pt]\begin{minipage}{16cm}
\textbf{Gudrun Szewieczek}, \href{mailto:gudrun.szewieczek@uibk.ac.at}{gudrun.szewieczek@uibk.ac.at}
\\Department of Basic Sciences in Engineering, 
University of Innsbruck, 6020 Innsbruck, Austria.
\end{minipage}
\end{document}